\documentclass[11pt]{article}

\usepackage[margin=1in]{geometry}
\usepackage{amsmath,amssymb,amsfonts,amsthm,mathtools}
\usepackage{bm}
\usepackage{booktabs}
\usepackage{graphicx}
\usepackage{placeins}
\usepackage{float}
\usepackage{longtable}
\usepackage{pdflscape}
\usepackage{array}
\usepackage{tabularx}
\usepackage{enumitem}
\usepackage{microtype}
\usepackage[sort&compress,numbers]{natbib}
\usepackage{xcolor}
\usepackage{hyperref}
\hypersetup{hidelinks,
  pdftitle={Manifold Fitting by Log-Density Ridges under Gaussian Noise},
  pdfauthor={Wanli Qiao and Zhigang Yao},
  pdfkeywords={manifold estimation, log-density ridges, kernel density estimation, mean curvature, Hausdorff distance, minimax risk}}
\theoremstyle{plain}
\newtheorem{theorem}{Theorem}[section]
\newtheorem{proposition}[theorem]{Proposition}
\newtheorem{lemma}[theorem]{Lemma}
\newtheorem{corollary}[theorem]{Corollary}
\theoremstyle{definition}

\theoremstyle{remark}
\newtheorem{remark}[theorem]{Remark}
\newcommand{\VolM}{\operatorname{Vol}_{M}}
\newcommand{\II}{\operatorname{II}}
\newcommand{\bbR}{\mathbb{R}}
\newcommand{\Pp}{\mathbb{P}}
\newcommand{\E}{\mathbb{E}}
\newcommand{\dist}{\operatorname{dist}}

\theoremstyle{remark}
\newtheorem*{expositionremark}{Remark}
\numberwithin{equation}{section}
\numberwithin{figure}{section}
\numberwithin{table}{section}

\providecommand{\R}{\mathbb R}
\providecommand{\Prob}{\mathbb P}
\providecommand{\F}{\mathfrak F}
\providecommand{\vol}{\operatorname{Vol}}
\providecommand{\reach}{\operatorname{reach}}
\providecommand{\KL}{\operatorname{KL}}

\providecommand{\dH}{d_{\mathrm H}}
\providecommand{\tube}[1]{\mathcal T_{#1}(M)}
\providecommand{\ridge}{\operatorname{Ridge}}
\providecommand{\ome}{\omega_{h,\sigma}}
\providecommand{\Ppop}{P_\perp^\tau}
\providecommand{\Gpop}{\mathcal G_\tau}
\providecommand{\Ghat}{\widehat{\mathcal G}_{h,\tau}}

\newcommand{\thick}{\omega_{h,\sigma}}
\newcommand{\ellpop}{\ell_{h,\sigma}}
\newcommand{\ellhat}{\widehat\ell_h}
\newcommand{\fpop}{f_{h,\sigma}}
\newcommand{\fhat}{\widehat f_h}
\newcommand{\Rpop}{\mathcal R_\tau}
\newcommand{\Rhat}{\widehat{\mathcal R}_h}
\newcommand{\HDR}{\mathcal H_{h,\sigma,\alpha}}

\newcommand{\OP}{O_{\mathbb P}}
\newcommand{\oP}{o_{\mathbb P}}
\newcommand{\Hh}{\mathbf H}
\newcommand{\bhat}{\widehat b_h}
\newcommand{\Pperp}{P_\perp^\tau}
\newcommand{\Phat}{\widehat P_\perp}

\title{Manifold Fitting by Log-Density Ridges under Gaussian Noise}
\author{Wanli Qiao\\[-0.1ex]
{\small George Mason University, Fairfax, Virginia, USA}
\and
Zhigang Yao\\[-0.1ex]
{\small National University of Singapore, Singapore}}
\date{}

\begin{document}
\maketitle

\begin{abstract}
{We estimate a compact $d$-dimensional $C^2$ manifold without
boundary from $n$ observations corrupted by isotropic Gaussian noise
whose variance tends to zero.  {We assume that the sampling density
on the manifold is continuous and strictly positive.}  We use the $d$-dimensional
log-density ridge of a Gaussian kernel density estimator.  {The nearby
population ridge forms a normal graph over the manifold.}  Its leading
displacement is proportional to the mean curvature vector.

The empirical ridge may contain points far from the manifold.
We propose two density cutoffs to identify the nearby ridge without
knowing the manifold's location.  The fixed-mass cutoff is a quantile
of the estimated density values at the observations.  The relative-density
cutoff is a fraction of the maximum estimated density.  Under their
respective conditions, both rules select exactly the nearby empirical
ridge with probability tending to one.

The convergence rate depends on the intrinsic dimension $d$.
When the noise standard deviation is of order $(\log n/n)^{1/(d+2)}$,
we establish the minimax rate $(\log n/n)^{2/(d+2)}$ for expected
Hausdorff loss over a class with uniform bounds on reach and sampling
density.  {Our ridge estimator attains this rate with the
relative-density cutoff.}}

\end{abstract}

\section{Introduction}
\label{sec:introduction}

\subsection{Manifold recovery from noisy observations}

A common problem in geometric statistics is to recover a
lower-dimensional structure from noisy observations.
Filamentary and surface-like patterns arise, for example, in astronomy
\cite{chen2015cosmic} and image analysis \cite{eberly1996ridges}.
The goal is to recover the shape and spatial organization of the
underlying signal rather than merely describe the observed points.
This is challenging because noise obscures the structure, while
nonuniform sampling leaves some regions more sparsely represented
than others.

We study this problem for a compact $d$-dimensional {$C^2$} manifold $M$
{without boundary,} embedded in $\mathbb R^D$, where $d<D$.  The observations satisfy
\begin{equation}
 Y_i=X_i+\sigma_n Z_i,\qquad i=1,\ldots,n,
 \qquad Z_i\stackrel{\mathrm{iid}}{\sim}N(0,I_D),
 \label{eq:intro-model}
\end{equation}
where the $X_i$ are independent draws from a strictly positive,
continuous sampling density on $M$ and are independent of the Gaussian
errors.  Both $M$ and its sampling density are unknown.  We consider
$\sigma_n\to0$ and seek to recover the entire manifold.
{Even if every point of an estimate lies close to $M$, the
estimate may miss a sparsely sampled region.  We therefore measure
error by the Hausdorff distance, the greatest distance from a point
of either set to the other set.}

Gaussian noise makes the observed distribution full-dimensional, but
its density can still reflect the geometry of $M$.  {For example, if $M$
is a curve in the plane, the density may peak across the curve while
varying along it.}

{A density ridge generalizes the notion of a local mode.
At a mode, the density is locally maximal in every direction.  At a
point on a $d$-dimensional ridge, we require this only in} the $D-d$
directions of strongest downward curvature, as determined by the Hessian.
Such ridges have been used to describe curves and surfaces in point clouds
\cite{ozertem2011locally,gpvw14}.

{To estimate $M$, we apply this idea to} the logarithm
of a Gaussian kernel density estimator {(KDE)} with bandwidth $h_n>0$.
{Since the resulting $d$-dimensional ridge may contain points
far from $M$, we retain only those ridge points} where the KDE is at
or above a threshold chosen from the data.  {Section~\ref{sec:model} gives the
formal definitions, and Section~\ref{sec:discussion} explains the
role of the logarithm.}

\subsection{Main findings}

{We call} the log-density ridge of the expected
Gaussian KDE {the population ridge.  For sufficiently
small $h_n$ and $\sigma_n$, the portion of this ridge in a shrinking
neighborhood of $M$} forms a unique normal graph over $M$.
{For each $p\in M$, exactly one ridge point in this
neighborhood has $p$ as its nearest point on $M$.  The Hausdorff
distance between this graph and $M$} is $O(h_n^2+\sigma_n^2)$.
{The leading displacement} is proportional to the mean curvature vector,
even under nonuniform sampling.

Estimating the density introduces a second source of error.
{Suppose that $h_n\to0$,}
$h_n/\sigma_n$ is {bounded away from zero,} and
$nh_n^d/\log n\to\infty$.  {With probability tending
to one,} the nearby empirical ridge is also a normal graph
{over $M$.  }{We pair points on the two graphs that have
the same nearest point on $M$.  The maximum distance between paired
points} is
$O_{\mathbb P}\{h_n\sqrt{\log n/(nh_n^d)}\}$.

{We develop two rules for choosing the density threshold.}
{The} fixed-mass rule uses an empirical quantile of
KDE values at the observations.  {When $h_n/\sigma_n$
converges to a finite positive limit, we give an explicit sufficient
condition on the quantile level.  The relative-density rule sets the
threshold at a prescribed fraction of the maximum KDE value.  By
letting this fraction tend to zero at a suitable rate, we also
allow $h_n/\sigma_n\to\infty$} without requiring a known bound on the
variation of the latent sampling density.  Both rules use the same
observations to fit the KDE and determine the cutoff.  {Neither
requires prior knowledge of the location of $M$.}

{Under the conditions for each rule, the selected ridge $\widehat M$
coincides with the entire nearby empirical ridge with probability
tending to one.  Its Hausdorff distance from $M$ satisfies}
\begin{equation}
 d_{\mathrm H}(\widehat M,M)
 =O_{\mathbb P}\!\left\{
 h_n^2+\sigma_n^2+
 h_n\sqrt{\frac{\log n}{nh_n^d}}
 \right\}.
 \label{eq:main-rate-intro}
\end{equation}
{The first two terms in \eqref{eq:main-rate-intro} reflect
kernel smoothing and observation noise, respectively.  The last term
accounts for sampling variability and involves the intrinsic
dimension $d$ through $nh_n^d$.  The ambient dimension $D$ may enter
the constants implicit in the $O_{\mathbb P}$ bound.}
{In particular, if $h_n\asymp\sigma_n$ and
$n\sigma_n^{d+2}\gtrsim\log n$, the bound in \eqref{eq:main-rate-intro}
reduces to $O_{\mathbb P}(\sigma_n^2)$.}

{In the critical-noise regime
{$\sigma_n\asymp(\log n/n)^{1/(d+2)}$, we establish the minimax rate}
$(\log n/n)^{2/(d+2)}$ for expected Hausdorff loss over the class of
$C^2$ manifolds and continuous, strictly positive sampling densities
specified in Section~\ref{subsec:minimax-critical}.  {Our estimator
attains this rate when we apply the relative-density cutoff to the
empirical ridge.}  To our knowledge, this is the first sharp minimax
result for manifold estimation in this Gaussian noise regime.}

\subsection{Relation to existing work}
\label{subsec:related}

Principal curves and density ridges describe low-dimensional structure
in multivariate data \cite{hastie1989principal,ozertem2011locally}.
{The literature on density ridges covers} filament geometry and ridge
estimation \cite{genovese2012filament,chen2015asymptotic,qiao2016theoretical},
confidence regions {\cite{chen2015asymptotic,qiao2021asymptotic,qiao2025filamentary}}, and
ridge-finding algorithms {\cite{ozertem2011locally,qiao2025algorithms,qiao2026stable,
zhang2023linear,zhang2026product}}.

\citet{gpvw14} showed that {a portion of the density ridge
approximates the underlying manifold under Gaussian noise.  Their
surrogate theorem restricts the ridge to a neighborhood of the
unknown manifold.  They also studied} log-density ridges and developed
the SuRF procedure, which {uses a density threshold to
choose starting points for} subspace-constrained mean shift (SCMS)
\cite{ozertem2011locally}.  {We apply the threshold to
the ridge itself.}  {We give separate conditions for the
fixed-mass and relative-density rules.  In each case, the selected
set coincides with the entire nearby empirical log-density ridge
with probability tending to one.}

For a {fixed} smooth ambient density, \citet{gpvw14} obtain the rate
$O_{\mathbb P}\{(\log n/n)^{2/(D+8)}\}$ {for estimating
its ridge.  Under Gaussian noise, they bound the Hausdorff
distance between $M$ and the nearby ridge of the observed density by
$O\{\sigma_n^2\log(1/\sigma_n)\}$.  The fixed-density rate leaves
open how the estimation error depends on $\sigma_n$ as the noise
vanishes.  We study both errors as $h_n$ and $\sigma_n$ tend to
zero.  The population log-density ridge} near $M$ forms a unique normal graph with
$O(h_n^2+\sigma_n^2)$ approximation error under $C^2$ geometry and a
continuous, positive latent sampling density.  The selected empirical
ridge has the rate in \eqref{eq:main-rate-intro}, {where
the intrinsic dimension $d$ determines the power of $h_n$ in the
sampling error term.}

Our KDE cutoffs {are related to work on} density contours,
plug-in level-set estimation, and geometric uncertainty
\cite{polonik1995mass,tsybakov1997level,cadre2006level,
rigollet2009level,mammen2013level,qiao2019levelsets,qiao2021surface}.
In that literature, the level set, its boundary, or a functional of it
is often the object of inference.  Here the level set selects the part of the {log-density} ridge used to estimate
$M$.  {When $h_n/\sigma_n$ converges to a positive finite
limit, we identify the critical quantile level below which the
fixed-mass rule retains the entire nearby ridge at the population
level.}  The relative-density rule also
covers bandwidths much larger than the noise scale and requires no
known lower bound on the {ratio of the minimum to the
maximum sampling density on $M$.}

{Earlier work on reconstruction
from noisy samples includes recovering the homology of a manifold
\cite{niyogi2011topological} and reconstructing surfaces
\cite{dey2006provable}.  For a compact set, \citet{chazal2009sampling}
give conditions under which a union of balls centered at the sample
points has the homotopy type of a small neighborhood of the set.}
Other manifold estimation approaches include singular deconvolution
\cite{genovese2012singular}, local tangent-space and geometric methods
\cite{aamari2018tangential,aamari2019nonasymptotic,aizenbud2025local,
puchkin2022structure}, and kernel-based or fitted-manifold constructions
\cite{mohammed2017manifold,fefferman2018putative,fefferman2023large,
yao2023manifold,li2026curvature}.
For a broader survey of manifold-fitting methods and applications, see
\citet{yao2026review}.

Under Gaussian noise,
\citet{fefferman2023large} give Hausdorff and reach guarantees for a
fitted manifold {when the sampling density on $M$ is
strictly positive and Lipschitz continuous.}
\citet{yao2025manifold} recover a smooth zero set using estimated normal
spaces and study its approximation and geometric regularity.
Reach guarantees also appear in \citet{li2026curvature} and the
{construction of \citet{yao2023manifold}
that starts from a preliminary manifold.}
Our normal-graph results establish manifold structure and Hausdorff
recovery, but do not give a quantitative lower bound on the fitted
manifold's reach.

{Under uniform sampling on a $C^2$ manifold,}
\citet{yao2023manifold} {obtain a Hausdorff error of order
$\sigma_n^2\log(1/\sigma_n)$ with a sample size of order
$\sigma_n^{-(d+3)}$.  For uniform sampling on a $C^3$ manifold,}
\citet{li2026curvature} {obtain a Hausdorff error of order
$\sigma_n^2$ with a sample size of order $\sigma_n^{-(3d+5)}$.
With $h_n\asymp\sigma_n$, our estimator achieves
$O_{\mathbb P}(\sigma_n^2)$ Hausdorff error when
$n\gtrsim\sigma_n^{-(d+2)}\log(1/\sigma_n)$, assuming a $C^2$ manifold
and a continuous, strictly positive sampling density that may be
nonuniform.  These are sufficient sample sizes.}  \citet{li2026curvature}
also establish an {$O(\sigma_n^3)$} remainder in the
curvature expansion and an exponential failure-probability bound.

{The local fitting maps in
\cite{yao2023manifold,li2026curvature} are estimated from the data.
To define a global fit, \citet{li2026curvature} take the image of a
tubular neighborhood of $M$.  One construction in
\citet{yao2023manifold} takes the image of a preliminary manifold
in such a neighborhood.}
Our selected ridge is specified by the observed KDE, a data-based
cutoff, and a prescribed bandwidth, without a supplied tube or
initial manifold.

\citet{xia2026stsp} develop successive tangent-space projection (STSP),
{characterize its population fixed points near $M$, and
establish local convergence and finite-sample localization results.}
{\citet{zhu2026gbc} combine
estimates at different smoothing scales to cancel the leading
curvature bias.}  \citet{chen2026riemannian} use
derivatives of Gaussian-blurred manifold densities to estimate tangent
spaces, intrinsic dimension, and {the second fundamental form.}

Related minimax theory covers manifold estimation under different
sampling and noise assumptions
\cite{genovese2012minimax,genovese2012singular,
aamari2019nonasymptotic,puchkin2022structure}, including adaptive
procedures \cite{divol2021adaptive}.
{For the model class in Section~\ref{subsec:minimax-critical}
satisfying the stated richness condition, the estimator based on the
relative-density rule} attains the minimax rate
$(\log n/n)^{2/(d+2)}$ {for expected Hausdorff loss when}
$\sigma_n\asymp(\log n/n)^{1/(d+2)}$.

\subsection{Organization}

Section~\ref{sec:model} {presents the model and defines
the log-density ridge and the two estimators.}
Sections~\ref{sec:population} and~\ref{sec:bandwidth} study the
population and empirical ridges {near $M$, respectively.
Section~\ref{sec:selection} shows when each selection rule recovers
the entire nearby empirical ridge.}
Section~\ref{sec:bandwidth-choice} examines bandwidth choice and
{establishes the minimax rate in the critical-noise regime.}
Section~\ref{sec:numerical-experiments} {reports numerical
experiments on a circle and a sphere,} and Section~\ref{sec:discussion}
{discusses how the sampling density affects ridge location and selection.}
The appendices provide proofs of the main results.

\section{Model, geometric vocabulary, and estimators}
\label{sec:model}

{We construct both estimators by intersecting the
$d$-dimensional ridge of the log KDE with a superlevel set of the KDE.
The two estimators differ only in how the level is chosen.\par}

\subsection[Statistical model and assumptions]{Statistical {model} and assumptions}
\label{subsec:standing-model}

Fix integers $1\le d<D$.  Let $M\subset\mathbb R^D$ be a compact
$C^2$ embedded manifold of dimension $d$, without boundary, and
write $q=D-d$ for its codimension.  {We allow $M$ to have
more than one connected component.}  For each $n$, we observe
$Y_i=X_i+\sigma_n Z_i$, $1\le i\le n$, where {$X_i\sim P_X$,
$Z_i\sim N(0,I_D)$, and the $2n$ random vectors
$X_1,\ldots,X_n,Z_1,\ldots,Z_n$ are mutually independent.  The
distribution $P_X$ is supported on $M$.}  We write $Y=X+\sigma_n Z$
for a generic observation, where $X\sim P_X$ and $Z\sim N(0,I_D)$
are independent.

{The reach of $M$ is the supremum of the radii $r>0$ for
which every point at distance less than $r$ from $M$ has a unique
nearest point on $M$.}  We assume that
\begin{equation}
 \operatorname{reach}(M)\ge\kappa>0,
 \label{eq:reach}
\end{equation}
and that $P_X$ has a density $p_X$ with respect to the $d$-dimensional
volume measure induced on $M$, satisfying
\begin{equation}
 p_X\in C^0(M),\qquad
 0<p_-:=\min_Mp_X\le p_X(p)\le p_+:=\max_Mp_X<\infty{,\qquad p\in M.}
 \label{eq:assumptions-main}
\end{equation}
The sampling density is continuous and strictly positive, but need
not be differentiable or uniform.  The \emph{density-contrast ratio}
$p_-/p_+\in(0,1]$ {equals one if and only if sampling is
uniform.}  A known contrast bound means a known positive lower bound
on this ratio.

We consider {positive} deterministic sequences $\sigma_n\to0$ and $h_n\to0$,
where $h_n$ is the kernel bandwidth.  {For brevity, we write} $\sigma=\sigma_n$, $h=h_n$, and
$\tau=(h^2+\sigma^2)^{1/2}$.  {Here $\tau$ is the
combined scale of the Gaussian noise and kernel smoothing.}

Unless stated otherwise, {we keep $(M,p_X)$ fixed as
$n\to\infty$.  Section~\ref{subsec:minimax-critical} and
Appendix~\ref{app:minimax-reconstructed} give results that hold
uniformly over a class of such pairs.}

For the empirical ridge and relative-density selection results, we
assume
\begin{equation}
 \frac h\sigma\ge r_0,
 \qquad
 \delta_n:=\sqrt{\frac{\log n}{nh^d}}\longrightarrow0{,}
 \label{eq:one-sided-main}
\end{equation}
{where $r_0>0$ is fixed and the first inequality holds
for all sufficiently large $n$.}  The fixed-mass selection result
additionally assumes $h/\sigma\to r\in(0,\infty)$.

{We treat the intrinsic dimension $d$ as known.}  The
KDE-based estimators defined below do not require $M$, a neighborhood
of it, or $p_X$ as inputs.

\subsection{Geometric notation}

{To compare a ridge with $M$, we pair each ridge point
near $M$ with its nearest point on $M$.}

For $p\in M$, let $T_pM$ denote the tangent space and $N_pM$ its
orthogonal complement.  Write $P_{T_pM}$ and $P_{N_pM}$ for the
corresponding orthogonal projections.  The {$q$-dimensional}
affine space $p+N_pM$ is the \emph{normal fiber} through $p$.

The set of pairs $(p,\nu)$ with $p\in M$ and $\nu\in N_pM$ is the
\emph{normal bundle}.  Since $M$ is $C^2$, this bundle is $C^1$.  A
\emph{normal section} is a map $b$ on $M$ satisfying $b(p)\in N_pM$
{for every $p\in M$.  Its} \emph{normal graph} is
$\{p+b(p):p\in M\}$.

For $s>0$, write
\[
 \mathcal T_s(M)=\{x:\operatorname{dist}(x,M)\le s\}
\]
for the radius-$s$ tube around $M$.  By the reach assumption, when
$0<s<\kappa$, every $x\in\mathcal T_s(M)$ has a unique nearest point
$\pi_M(x)\in M$, and $x=p+\nu$ with $p=\pi_M(x)$ and $\nu\in N_pM$.
We call $(p,\nu)$ the \emph{tubular coordinates} of $x$.

{Theorem~\ref{thm:population-main} shows that for
sufficiently small $\tau$, the population log-density ridge in
$\mathcal T_\tau(M)$ is a normal graph over $M$.  For each $p\in M$,
let $x$ be the unique ridge point in this tube with $\pi_M(x)=p$.
The normal section $b_\tau$ on $M$ assigns to $p$ the displacement
$b_\tau(p)=x-p\in N_pM$.}

The second fundamental form
{$\mathrm{II}_p:T_pM\times T_pM\to N_pM$}
describes the quadratic departure of $M$ from its tangent plane.
To fix the sign convention, hold $p$ fixed and write a nearby
$z\in M$ in tangential coordinates $v=P_{T_pM}(z-p)$.  Then
\begin{equation}
 z=p+v+\frac12\mathrm{II}_p(v,v)+o(\|v\|^2),
 \qquad v\in T_pM,\quad v\to0.
 \label{eq:II-sign-main}
\end{equation}
The mean-curvature vector is the trace
\begin{equation}
 \mathbf H(p)=\sum_{j=1}^d\mathrm{II}_p(e_j,e_j),
 \label{eq:mean-curvature-main}
\end{equation}
for any orthonormal basis $e_1,\ldots,e_d$ of $T_pM$, without division
by $d$.  For the unit sphere with outward normal $p$, this convention
gives $\mathbf H(p)=-dp$.

For nonempty sets $A,B\subset\mathbb R^D$, define {the directed
and symmetric Hausdorff distances by}
\[
 d(A\mid B)=\sup_{a\in A}\inf_{b\in B}\|a-b\|,
 \qquad
 d_{\mathrm H}(A,B)=\max\{d(A\mid B),d(B\mid A)\}.
\]
We use the extended-value convention
$d_{\mathrm H}(\varnothing,B)=d_{\mathrm H}(B,\varnothing)=\infty$ for
nonempty $B$, and $d_{\mathrm H}(\varnothing,\varnothing)=0$.

\begin{figure}[H]
\centering
\includegraphics[width=0.98\textwidth]{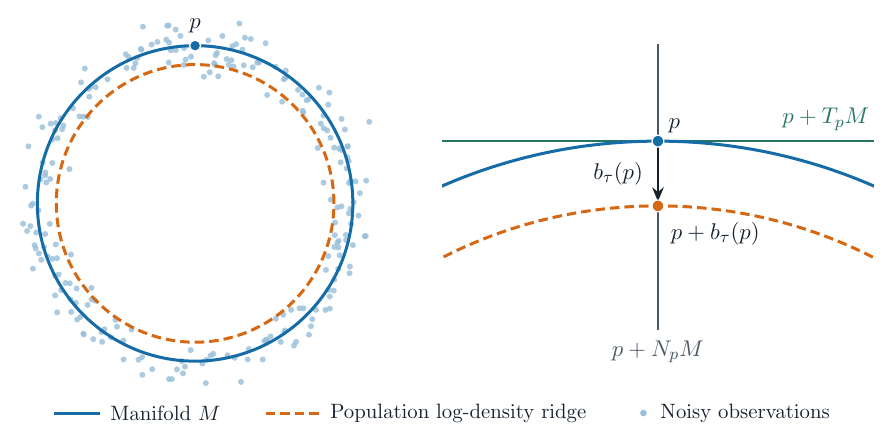}
\caption{{The dots on the left are simulated observations
obtained by adding Gaussian noise to points sampled uniformly on the
circle $M$.  The enlarged view on the right shows the normal displacement
$b_\tau(p)$ from $p$ to the point $p+b_\tau(p)$ on the population
log-density ridge.  The displacement is exaggerated for clarity.}}
\label{fig:geometry-schematic}
\end{figure}

\begin{samepage}
{For sufficiently small $\tau$, the Hausdorff distance
between $M$ and the part of the population log-density ridge in
$\mathcal T_\tau(M)$ is $\sup_{p\in M}\|b_\tau(p)\|$.
Indeed, the distance from $p+b_\tau(p)$ to $M$ is $\|b_\tau(p)\|$,
and the distance from $p$ to this part of the ridge is at most
$\|b_\tau(p)\|$.  In Figure~\ref{fig:geometry-schematic},
$b_\tau(p)$ points toward the center of the circle and its length
is the difference between the two radii.}
\par\end{samepage}

\subsection{Gaussian KDE and log-density ridge}

{For bandwidth $h>0$, the Gaussian kernel on $\mathbb R^D$
and the corresponding KDE are}
\[
 \widetilde K_h(u)=(2\pi h^2)^{-D/2}
 \exp\{-\|u\|^2/(2h^2)\},
 \qquad
 \widetilde f_h(x)=\frac1n\sum_{i=1}^n\widetilde K_h(x-Y_i){.}
\]
{Throughout the paper we use the \emph{rescaled KDE}}
\begin{equation}
 \widehat f_h(x)
 =(2\pi h^2)^{q/2}\widetilde f_h(x)
 =\frac1n\sum_{i=1}^nK_h(x-Y_i),
 \qquad
 K_h(u)=\frac{e^{-\|u\|^2/(2h^2)}}{(2\pi)^{d/2}h^d}.
 \label{eq:kde-main}
\end{equation}
{The normalization of $K_h$ uses the intrinsic dimension
$d$.  Since $\log\widehat f_h$ and $\log\widetilde f_h$ differ by a
constant, they have the same gradient, Hessian, and ridge.}

{Let $\mathbb E_Y$ denote expectation over $Y_1,\ldots,Y_n$
under the model in Section~\ref{subsec:standing-model}.  Write}
\[
 f_{h,\sigma}(x):=\mathbb E_Y\{\widehat f_h(x)\},\qquad
 \ell_{h,\sigma}(x):=\log f_{h,\sigma}(x),\qquad
 \widehat\ell_h(x):=\log\widehat f_h(x).
\]
{The \emph{expected KDE} $f_{h,\sigma}$ is $(2\pi h^2)^{q/2}$
times the convolution of the distribution of $Y$ with $\widetilde K_h$.
The Gaussian kernel is strictly positive, so both logarithms are
well defined.}

{For $g\in C^2(\mathbb R^D)$, let
$\lambda_1^g(x)\ge\cdots\ge\lambda_D^g(x)$ be the eigenvalues
of $\nabla^2g(x)$.  If \mbox{$\lambda_d^g(x)>\lambda_{d+1}^g(x)$}, let
$P_\perp^g(x)$ be the orthogonal projector onto the subspace spanned
by the eigenvectors corresponding to the $q$ smallest eigenvalues.
We define the $d$-dimensional ridge of $g$ by}
\begin{equation}
 \ridge(g)=
 \{x:{\lambda_d^g(x)>\lambda_{d+1}^g(x)},\quad
 P_\perp^g(x)\nabla g(x)=0,\quad {\lambda_{d+1}^g(x)<0}\}.
 \label{eq:ridge-main}
\end{equation}
{At a ridge point, $g$ has a strict local maximum
along every direction in this subspace.}

We include the strict inequality $\lambda_d^g(x)>\lambda_{d+1}^g(x)$
in \eqref{eq:ridge-main} so that $P_\perp^g(x)$ is uniquely determined
at each ridge point.  Ties within either group of eigenvalues are allowed.
In some formulations, eigengap conditions are imposed separately from
the ridge definition (see, e.g.,
\cite{chen2015asymptotic,gpvw14,qiao2021asymptotic,qiao2025filamentary}).
For $g=\ell_{h,\sigma}$, Proposition~\ref{prop:population-gap-main}
gives a uniform gap near $M$ for small $\tau$.

{Since the ridge dimension $d$ is fixed, we omit it from
the notation.  For a positive $C^2$ function $f$,
$\ridge(f)$ uses the eigenvalues and projector of
$\nabla^2f$, and $\ridge(\log f)$ uses those of
$\nabla^2\log f$.
We call $\ridge(\ell_{h,\sigma})$ the \emph{population
ridge} and $\ridge(\widehat\ell_h)$ the \emph{empirical
ridge}.}

\subsection{Two data-based selection rules}

{The empirical ridge may extend far from $M$, and even one
distant ridge point can make the Hausdorff error large.  We would like
to retain only the ridge points in $\mathcal T_\tau(M)$, but we cannot
locate this tube without knowing $M$.  Since the observations concentrate
near $M$, we retain each ridge point $x$ for which $\widehat f_h(x)$ is
at or above a threshold chosen from the data.}

{For a fixed $\alpha\in(0,1)$, the \emph{fixed-mass rule}
chooses the largest threshold for which the KDE superlevel set contains
at least a fraction $1-\alpha$ of the observations.  Set}
${\widehat V_i}=\widehat f_h(Y_i)$ {for $i=1,\ldots,n$,
and let ${\widehat V_{(1)}}\le\cdots\le{\widehat V_{(n)}}$ denote the
ordered values.}
With $k_{n,\alpha}=\lfloor n\alpha\rfloor+1$, define
$\widehat c_{h,\alpha}={\widehat V_{(k_{n,\alpha})}}$ and
\begin{equation}
 \widehat{\mathcal H}_{h,\alpha}
 =\{x:\widehat f_h(x)\ge\widehat c_{h,\alpha}\},\qquad
 \widehat M_\alpha^{{\mathrm F}}
 =\ridge(\widehat\ell_h)\cap
 \widehat{\mathcal H}_{h,\alpha}.
 \label{eq:HDR-estimator-main}
\end{equation}
{The set $\widehat{\mathcal H}_{h,\alpha}$ includes every
observation whose KDE value equals the cutoff.  At most
$\lfloor n\alpha\rfloor$ of the values ${\widehat V_i}$ are strictly
below $\widehat c_{h,\alpha}$.  Any higher cutoff would exclude at
least $\lfloor n\alpha\rfloor+1$ observations.
The population cutoff is the lower $\alpha$-quantile of
$f_{h,\sigma}(Y)$.  Write}
\[
 c_{h,\sigma,\alpha}
 =\inf\{t:\mathbb P(f_{h,\sigma}(Y)\le t)\ge\alpha\},
 \qquad
 \mathcal H_{h,\sigma,\alpha}
 =\{x:f_{h,\sigma}(x)\ge c_{h,\sigma,\alpha}\}.
\]

{For $0<\gamma<1$, the \emph{relative-density rule}
sets the cutoff at a fraction $\gamma$ of the maximum of
$\widehat f_h$ over $\mathbb R^D$.  Define}
\begin{equation}
 \widehat{\mathcal L}_{h,\gamma}
 =\left\{x:\widehat f_h(x)\ge
 \gamma\sup_{y\in\mathbb R^D}\widehat f_h(y)\right\},\qquad
 \widehat M_\gamma=
 \ridge(\widehat\ell_h)\cap
 \widehat{\mathcal L}_{h,\gamma}.
 \label{eq:relative-estimator-main}
\end{equation}
{Both rules use the same sample to fit the KDE and set the
cutoff.  The rescaling in \eqref{eq:kde-main} multiplies each cutoff
by the same factor as the KDE, leaving both estimates unchanged.}

{For each rule, Section~\ref{sec:selection} gives conditions on the
bandwidth, noise level, and cutoff under which the resulting estimate
$\widehat M$ satisfies
\[
 \widehat M=\ridge(\widehat\ell_h)\cap\mathcal T_\tau(M)
 \qquad\text{with probability tending to one.}
\]}

\section{Geometry of the smoothed log-density ridge}
\label{sec:population}

We show that, for sufficiently small $\tau$, the population ridge
meets the normal fiber through each $p\in M$ at exactly one point
within distance $\tau$ of $p$.  The leading term of its displacement
$b_\tau(p)$ from $p$ is $\tau^2\mathbf H(p)/2$, where $\mathbf H(p)$
is the mean-curvature vector in \eqref{eq:mean-curvature-main}.

\subsection{Gaussian posterior identities}

The convolution of the noise distribution with the Gaussian kernel
$\widetilde K_h$ is the $N(0,\tau^2 I_D)$ density, where
$\tau^2=h^2+\sigma^2$.  Since $D=d+q$, the rescaling in
\eqref{eq:kde-main} gives
\begin{equation}
 {(2\pi h^2)^{q/2}(2\pi\tau^2)^{-D/2}
 =\omega_{h,\sigma}(2\pi\tau^2)^{-d/2},\qquad}
 \omega_{h,\sigma}=\left(\frac h\tau\right)^q.
 \label{eq:thickness-main}
\end{equation}
The {expected} KDE therefore has the representation
\begin{equation}
 f_{h,\sigma}(x)
 =\omega_{h,\sigma}\int_M(2\pi\tau^2)^{-d/2}
 e^{-\|x-z\|^2/(2\tau^2)}p_X(z)\,d\operatorname{Vol}_M(z).
 \label{eq:convolution-main}
\end{equation}
Since $\omega_{h,\sigma}$ does not depend on $x$, the spatial derivatives
of $\ell_{h,\sigma}$, and hence its ridge, depend on $h$ and $\sigma$
only through $\tau$.

{To express the gradient and Hessian of $\ell_{h,\sigma}$,
consider the conditional distribution of $X$ given $X+\tau Z=x$,
where $Z\sim N(0,I_D)$ is independent of $X$.  By Bayes' formula, this
distribution is}
\begin{equation}
 \Pi_{\tau,x}(dz)=
 \frac{e^{-\|x-z\|^2/(2\tau^2)}p_X(z)\,d\operatorname{Vol}_M(z)}
 {\int_Me^{-\|x-w\|^2/(2\tau^2)}p_X(w)\,d\operatorname{Vol}_M(w)}{.}
 \label{eq:posterior-main}
\end{equation}
{Denote} its mean and covariance by
\begin{equation}
 m_\tau(x)=\int_M z\,\Pi_{\tau,x}(dz),\qquad
 \Sigma_\tau(x)=\int_M\{z-m_\tau(x)\}\{z-m_\tau(x)\}^{\mathsf T}
 \Pi_{\tau,x}(dz).
 \label{eq:posterior-moments-main}
\end{equation}

\begin{proposition}[Gaussian posterior identities]
\label{prop:posterior-main}
For every $x{\in\mathbb R^D}$,
\begin{align}
 \nabla\ell_{h,\sigma}(x)&=\frac{m_\tau(x)-x}{\tau^2},
 \label{eq:posterior-gradient-main}\\
 \nabla^2\ell_{h,\sigma}(x)&=-\frac{I_D}{\tau^2}
 +\frac{\Sigma_\tau(x)}{\tau^4}.
 \label{eq:posterior-hessian-main}
\end{align}
\end{proposition}

The proof in Appendix~\ref{app:posterior} differentiates only the
Gaussian kernel, so $p_X$ need not be differentiable.
By \eqref{eq:posterior-gradient-main}, the gradient at $x$, when nonzero,
points toward the posterior mean $m_\tau(x)$.

To interpret \eqref{eq:posterior-hessian-main}, consider $x=p+\nu$ with
$p\in M$ and $\nu\in N_pM$.  Near $M$, the posterior variance is much
smaller in normal directions than in tangent directions.  In the
decomposition $\mathbb R^D=T_pM\oplus N_pM$,
Proposition~\ref{lr:prop:weak-moments} gives
\begin{equation}
 \Sigma_\tau(p+\nu)=
 \begin{pmatrix}
  \tau^2 I_{T_pM}+o(\tau^2) & o(\tau^3)\\
  o(\tau^3) & O(\tau^4)
 \end{pmatrix}.
 \label{eq:posterior-blocks-main}
\end{equation}
Here $I_V$ denotes the identity on a subspace $V$, so $I_{T_pM}$ is
$P_{T_pM}$ restricted to $T_pM$.  For fixed $\varrho>0$, the bounds hold
in operator norm as $\tau\to0$, uniformly over $p\in M$ and
$\|\nu\|\le\varrho\tau$.

Thus the leading term of the covariance on $\mathbb R^D$ is
$\tau^2P_{T_pM}$.  Substituting into \eqref{eq:posterior-hessian-main} gives
\[
 \tau^2\nabla^2\ell_{h,\sigma}(p+\nu)
 =-I_D+P_{T_pM}+o(1)=-P_{N_pM}+o(1).
\]
The matrix $-P_{N_pM}$ has eigenvalue $0$ on $T_pM$ and $-1$ on $N_pM$.
Weyl's inequality then gives the eigengap stated in
Proposition~\ref{prop:population-gap-main} below (see the proof of
Proposition~\ref{lr:prop:weak-spectral}).

\subsection[The population ridge near M]{The population ridge near $M$}

{Since the population ridge depends on $h$ and $\sigma$ only
through $\tau$, we impose no restriction on $h/\sigma$ here.  Write
$\lambda_1(x)\ge\cdots\ge\lambda_D(x)$ for the eigenvalues of
$\nabla^2\ell_{h,\sigma}(x)$.}

\begin{proposition}[Normal eigengap]
\label{prop:population-gap-main}
Assume the conditions on $M$ and $p_X$ in
Section~\ref{subsec:standing-model}.  For each fixed $\varrho>0$,
there exist $c>0$ and $\tau_0>0$ such that for all $0<\tau<\tau_0$
and $x\in\mathcal T_{\varrho\tau}(M)$,
\[
 \lambda_d(x)-\lambda_{d+1}(x)\ge c\tau^{-2},
 \qquad
 \lambda_{d+1}(x)\le-c\tau^{-2}.
\]
\end{proposition}

Both eigenvalue conditions in \eqref{eq:ridge-main} hold throughout
the tube.  To locate the population ridge, we therefore solve $P_\perp^{\ell_{h,\sigma}}(x)\nabla\ell_{h,\sigma}(x)=0$
along each normal fiber of $M$.

\begin{theorem}[Smoothed log-density ridge as a normal graph]
\label{thm:population-main}
Assume the conditions on $M$ and $p_X$ in
Section~\ref{subsec:standing-model}.  For each fixed $\varrho>0$
and all sufficiently small $\tau$, each closed normal disk
\[
 \{p+\nu:\nu\in N_pM,\ \|\nu\|\le\varrho\tau\},\qquad p\in M,
\]
contains exactly one population ridge point $p+b_\tau(p)$, with
$\|b_\tau(p)\|<\varrho\tau$.  Thus
\begin{equation}
 \ridge(\ell_{h,\sigma})\cap\mathcal T_{\varrho\tau}(M)
 =\mathcal R_\tau:=\{p+b_\tau(p):p\in M\}.
 \label{eq:pop-graph-main}
\end{equation}
{For any two fixed values of $\varrho$, the sections $b_\tau$
agree for all sufficiently small $\tau$.  As $\tau\downarrow0$,}
\begin{equation}
 \sup_{p\in M}\left\|\frac{b_\tau(p)}{\tau^2}
 -\frac12\mathbf H(p)\right\|\longrightarrow0,
 \qquad
 d_{\mathrm H}(\mathcal R_\tau,M)=O(\tau^2).
 \label{eq:weak-bias-main}
\end{equation}
\end{theorem}

The mean-curvature vector appears in \eqref{eq:weak-bias-main} because
the average of a quadratic form under a standard Gaussian distribution
is its trace.  At the ridge point $x=p+b_\tau(p)$, the rescaled tangent
coordinate $v/\tau$ in \eqref{eq:II-sign-main} is asymptotically standard
Gaussian on $T_pM$ under $\Pi_{\tau,x}$ (Lemma~\ref{lr:lem:posterior-law}).
Averaging the quadratic term in \eqref{eq:II-sign-main} therefore gives
$\frac{\tau^2}{2}\sum_{j=1}^d\mathrm{II}_p(e_j,e_j)
=\frac{\tau^2}{2}\mathbf H(p)$ to leading order, for any orthonormal
basis $e_1,\ldots,e_d$ of $T_pM$.  This is the leading term of both
$P_{N_pM}\{m_\tau(x)-p\}$ and $b_\tau(p)$
(Propositions~\ref{lr:prop:weak-moments} and~\ref{lr:prop:weak-restoring}).

\begin{remark}[Geometric regularity of the smoothed ridge]
{For each sufficiently small $\tau$, the map
$b_\tau:M\to\mathbb R^D$ is $C^1$.  Consequently,}
$\mathcal R_\tau$ is a $C^1$ embedded manifold, and the nearest-point
projection $\pi_M:\mathcal R_\tau\to M$ is a $C^1$ diffeomorphism
{with inverse $p\mapsto p+b_\tau(p)$.  Since $p$ is the
nearest point on $M$ to $p+b_\tau(p)$, we have
$d_{\mathrm H}(\mathcal R_\tau,M)=\sup_{p\in M}\|b_\tau(p)\|$.
The population ridge may have other components outside the tube.}
\end{remark}

\emph{Proof sketch for Theorem~\ref{thm:population-main}.}
For small $\tau$, $\varrho\tau<\kappa$, so each point in the tube
has unique normal coordinates $x=p+\nu$.  By \eqref{lr:eq:weak-projector},
$\|P_\perp^{\ell_{h,\sigma}}(x)-P_{N_pM}\|<1$ throughout the tube.
Thus $P_{N_pM}$ is one-to-one on the range of
$P_\perp^{\ell_{h,\sigma}}(x)$.  Projecting the ridge equation onto
$N_pM$ and using \eqref{eq:posterior-gradient-main}, we obtain the
equivalent equation $F_\tau(p,\nu)=0$, where
\[
 F_\tau(p,\nu):=P_{N_pM}P_\perp^{\ell_{h,\sigma}}(x)
 \{m_\tau(x)-x\}.
\]
Proposition~\ref{lr:prop:weak-restoring} gives, uniformly over $p\in M$
and $\nu\in N_pM$ with $\|\nu\|\le\varrho\tau$,
\[
 F_\tau(p,\nu)=-\nu+\frac{\tau^2}{2}\mathbf H(p)+o(\tau^2),
 \qquad D_\nu F_\tau(p,\nu)=-I_{N_pM}+O(\tau^2).
\]
Here $D_\nu$ denotes differentiation along the normal fiber with $p$
fixed.  The first estimate shows that $\nu\mapsto\nu+F_\tau(p,\nu)$
maps the closed disk of radius $\varrho\tau$ in $N_pM$ into a ball of
radius $O(\tau^2)$ about the origin.  The second bounds its Lipschitz
constant by $O(\tau^2)$.  For small $\tau$ this map is a contraction
of the disk into itself.  Its unique fixed point $b_\tau(p)$ is the
unique zero of $F_\tau(p,\cdot)$ in the disk.  This proves
\eqref{eq:pop-graph-main}, and substitution into the first estimate
gives \eqref{eq:weak-bias-main}.  Appendix~\ref{app:sec:spectral-geometry}
gives the full proof, including the $C^1$ regularity assertion.

\section[The empirical ridge near M]{The empirical ridge near $M$}
\label{sec:bandwidth}

We compare the empirical and population ridges in the shrinking tube
$\mathcal T_{\varrho\tau}(M)$ for fixed $\varrho>0$.  Section~\ref{sec:selection}
shows how to select the nearby empirical ridge without knowing $M$.

\subsection[Fluctuations of the KDE and its derivatives]{Fluctuations of the KDE and its derivatives}

To see how the intrinsic dimension $d$ enters the variance, note that
$K_h(u)^2=(4\pi)^{-d/2}h^{-d}K_{h/\sqrt 2}(u)$.
Thus $\mathbb E\{K_h(x-Y)^2\}=(4\pi)^{-d/2}h^{-d}f_{h/\sqrt 2,\sigma}(x)$.
More generally, let $D^\beta$ denote the partial derivative corresponding
to a multi-index $\beta$.  For $j=|\beta|\le4$,
Lemma~\ref{bw:lem:second-moment} gives
\begin{equation}
 \sup_{{x\in\mathbb R^D}}{\mathbb E}|D^\beta K_h(x-Y)|^2
 \le C h^{-d-2j}\left(\frac h\tau\right)^q.
 \label{eq:variance-factor-main}
\end{equation}
Write $\omega_{h,\sigma}=(h/\tau)^q$.  By \eqref{lr:eq:weak-density},
$f_{h,\sigma}(x)\asymp\omega_{h,\sigma}$ uniformly on
$\mathcal T_{\varrho\tau}(M)$.  Since the KDE averages $n$ independent
kernel values, \eqref{eq:variance-factor-main} with $j=0$ gives
\begin{equation}
 \frac{\operatorname{Var}\{\widehat f_h(x)\}}
      {{f_{h,\sigma}(x)^2}}
 \ \le\ \frac{C}{nh^d\omega_{h,\sigma}}
 =\frac{C\tau^q}{nh^D},
 \qquad {x\in\mathcal T_{\varrho\tau}(M).}
 \label{eq:Neff-main}
\end{equation}
The factor $1/\omega_{h,\sigma}=(\tau/h)^q$ in \eqref{eq:Neff-main}
diverges if $h/\sigma\to0$.
Under \eqref{eq:one-sided-main}, $h/\sigma\ge r_0>0$, so $\tau\asymp h$
and $\omega_{h,\sigma}\asymp1$.  Both the relative variance in \eqref{eq:Neff-main}
and the variance of $h^jD^\beta\widehat f_h(x)$ are therefore
$O\{(nh^d)^{-1}\}$ by \eqref{eq:variance-factor-main}.
The constants may depend on $D$.

To obtain uniform bounds for $0\le j\le3$,
Lemma~\ref{audit:lem:common-event} applies Bernstein's inequality on
a grid and uses derivatives of order $j+1$ to control the error between
grid points.  A union bound over the grid accounts for the $\log n$
in $\delta_n=\{\log n/(nh^d)\}^{1/2}$.  Since $f_{h,\sigma}$ is
bounded away from zero on the tube, uniform convergence gives the same
property for $\widehat f_h$ with probability tending to one.
Writing $D^j$ for the $j$th derivative, we obtain from
\eqref{bw:eq:fixed-log-jet}
\[
 \max_{1\le j\le3}\ \sup_{x\in\mathcal T_{\varrho\tau}(M)}
 h^j\|D^j\widehat\ell_h(x)-D^j\ell_{h,\sigma}(x)\|
 =\OP(\delta_n).
\]

\subsection[The empirical ridge as a normal graph]{The empirical ridge as a normal graph}

\begin{theorem}[{Empirical ridge recovery near $M$}]
\label{thm:empirical-graph-main}
Assume the model and geometric conditions of
Section~\ref{subsec:standing-model} and the bandwidth condition
\eqref{eq:one-sided-main}.  Fix $\varrho>0$ and let
$\widehat{\mathcal R}_h:=\ridge(\widehat\ell_h)\cap\mathcal T_{\varrho\tau}(M)$.
There are events $\mathcal E_n$ with $\mathbb P(\mathcal E_n)\to1$ on
which each closed normal disk
$\{p+\nu:\nu\in N_pM,\ \|\nu\|\le\varrho\tau\}$, $p\in M$,
contains exactly one empirical ridge point $p+\widehat b_h(p)$.
On $\mathcal E_n$, $\widehat b_h$ is a $C^1$ normal section and
\begin{equation}
 \widehat{\mathcal R}_h
 =\{p+\widehat b_h(p):p\in M\}.
 \label{eq:empirical-graph-main}
\end{equation}
{Set $\widehat b_h=b_\tau$ on $\mathcal E_n^c$.  Then}
\begin{align}
 \sup_{p\in M}\|\widehat b_h(p)-b_\tau(p)\|
 &=\OP(h\delta_n),
 \label{eq:section-rate-main}\\
 d_{\mathrm H}(\widehat{\mathcal R}_h,M)
 &=\OP\{h^2+\sigma^2+h\delta_n\}.
 \label{eq:one-sided-rate-main}
\end{align}
\end{theorem}

The convention on $\mathcal E_n^c$ makes the supremum in
\eqref{eq:section-rate-main} well defined on every sample.
In \eqref{eq:one-sided-rate-main} we always use the actual intersection
of the empirical ridge with the tube and assign loss $+\infty$ if it
is empty.  For any two fixed values of $\varrho$, uniqueness in the
larger disk implies that the two graphs agree whenever both recovery
events hold.

\emph{Proof sketch for Theorem~\ref{thm:empirical-graph-main}.}
Fix $u>0$.  For large $n$, let $\mathcal E_n$ be the event
$\mathcal E_n(u)$ in Lemma~\ref{audit:lem:common-event}.  On this event,
\eqref{bw:eq:fixed-log-jet} and $\tau\asymp h$ give
$\tau^2\|\nabla^2\widehat\ell_h-\nabla^2\ell_{h,\sigma}\|=O(\delta_n)$
uniformly on the tube.  By Proposition~\ref{prop:population-gap-main},
this perturbation preserves both the eigengap and the negativity of the
$q$ smallest eigenvalues for all sufficiently large $n$.

For $x=p+\nu$ in tubular coordinates, define the empirical counterpart
of $F_\tau$ by
\[
 \widehat F_n(p,\nu):=
 \tau^2P_{N_pM}P_\perp^{\widehat\ell_h}(x)\nabla\widehat\ell_h(x).
\]
By \eqref{lr:eq:weak-projector} and \eqref{bw:eq:fixed-projector-perturbation},
$\|P_\perp^{\widehat\ell_h}(x)-P_{N_pM}\|<1$ throughout the tube.  As
in the proof of Theorem~\ref{thm:population-main}, $\widehat F_n(p,\nu)=0$
is therefore equivalent to the empirical ridge equation.

The gradient error is $O(h^{-1}\delta_n)$ by \eqref{bw:eq:fixed-log-jet},
so its contribution to $\widehat F_n-F_\tau$ is $O(h\delta_n)$ after
multiplication by $\tau^2$.  The projector error is $O(\delta_n)$
by \eqref{bw:eq:fixed-projector-perturbation} and acts on a vector
$\tau^2\nabla\ell_{h,\sigma}(x)$ of norm $O(h)$.  Its contribution is also $O(h\delta_n)$.  Lemma~\ref{bw:lem:field-perturbation} also uses the
third derivatives of the log densities to control the derivatives of
the projectors.  Together these estimates give, uniformly over $p\in M$
and $\nu\in N_pM$ with $\|\nu\|\le\varrho\tau$,
\[
 \|\widehat F_n(p,\nu)-F_\tau(p,\nu)\|\le Ch\delta_n,\qquad
 \|D_\nu\widehat F_n(p,\nu)-D_\nu F_\tau(p,\nu)\|\le C\delta_n.
\]
Combining these bounds with Proposition~\ref{lr:prop:weak-restoring}, we see that the map
$\nu\mapsto\nu+\widehat F_n(p,\nu)$ has Lipschitz constant
$O(\tau^2+\delta_n)$ and takes values of norm
$O(\tau^2+h\delta_n)=o(\tau)$.  For large $n$ it is a contraction
of the closed disk of radius $\varrho\tau$ into itself.  Its unique
fixed point $\widehat b_h(p)$ gives \eqref{eq:empirical-graph-main}.
Since $D_\nu\widehat F_n$ is invertible, the implicit function theorem
gives the $C^1$ regularity of $\widehat b_h$.

Once the Lipschitz constant is at most $1/2$, comparison with the
population fixed point gives
\[
 \|\widehat b_h(p)-b_\tau(p)\|
 \le 2\|\widehat F_n(p,b_\tau(p))\|\le 2Ch\delta_n,
\]
where the last inequality uses $F_\tau(p,b_\tau(p))=0$.  This proves
\eqref{eq:section-rate-main}.  Pairing ridge points over the same $p$
bounds $d_{\mathrm H}(\widehat{\mathcal R}_h,\mathcal R_\tau)$ by the
supremum in \eqref{eq:section-rate-main} on $\mathcal E_n$.  The triangle
inequality and \eqref{eq:weak-bias-main} now give \eqref{eq:one-sided-rate-main}.  Appendix~\ref{app:empirical-proof} gives the full proof.

\section{Data-based selection of the empirical ridge}
\label{sec:selection}

With $\varrho=1$, Theorem~\ref{thm:empirical-graph-main} describes
the empirical ridge $\widehat{\mathcal R}_h$ in $\mathcal T_\tau(M)$.
Since $M$ is unknown, we cannot use this tube to select the ridge.
We now show when the cutoffs in \eqref{eq:HDR-estimator-main} and
\eqref{eq:relative-estimator-main} retain every point of
$\widehat{\mathcal R}_h$ and exclude all other empirical ridge points.

\subsection[Fixed-mass selection]{Fixed-mass selection}
\label{sec:fixed-hdr}

Suppose $h/\sigma\to r\in(0,\infty)$.  Increasing $\alpha$ in
\eqref{eq:HDR-estimator-main} allows a higher cutoff, which may
exclude ridge points near sparsely sampled parts of $M$.  To determine
how large $\alpha$ can be, we first compare the population cutoff
$c_{h,\sigma,\alpha}$ with the minimum of $f_{h,\sigma}$ on
$\mathcal R_\tau$.

For $s=\operatorname{dist}(x,M)=O(\tau)$, \eqref{lr:eq:weak-density}
gives $f_{h,\sigma}(x)/\omega_{h,\sigma}
=p_X(\pi_M(x))\exp\{-s^2/(2\tau^2)\}+o(1)$.
At $Y=X+\sigma Z$, we have
$\operatorname{dist}(Y,M)^2=\sigma^2 W+\oP(\sigma^2)$, where
$W=\|P_{N_XM}Z\|^2$ (see the proof of
Proposition~\ref{prop:fixed-mass-boundary-main} in Appendix~\ref{lr:sec:fixed-hdr}).
The conditional law of $W$ given $X$ is $\chi_q^2$, so $W$ is independent
of $X$.  By continuity of $p_X$ and $\sigma^2/\tau^2\to1/(1+r^2)$,
the limiting distribution of $f_{h,\sigma}(Y)/\omega_{h,\sigma}$ is that of
\begin{equation}
 S_r=p_X(X)\exp\left\{-\frac{W}{2(1+r^2)}\right\}.
 \label{eq:Sa-main}
\end{equation}
On $\mathcal R_\tau$, $s=O(\tau^2)$ by \eqref{eq:weak-bias-main},
so the exponential factor tends uniformly to one.

\begin{proposition}[{Population cutoff and critical quantile level}]
\label{prop:fixed-mass-boundary-main}
Assume the model and geometric conditions of
Section~\ref{subsec:standing-model} and
$h/\sigma\to r\in(0,\infty)$.  {The distribution function
of $S_r$ is continuous and strictly increasing on $(0,p_+)$.  For
fixed $0<\alpha<1$, let $\vartheta_r(\alpha)$ be its lower
$\alpha$-quantile.  Then}
\begin{equation}
 \frac{f_{h,\sigma}(Y)}{\omega_{h,\sigma}}\Longrightarrow S_r,
 \qquad
 {\frac{c_{h,\sigma,\alpha}}{\omega_{h,\sigma}}
 \longrightarrow\vartheta_r(\alpha),}
 \qquad
 \inf_{x\in\mathcal R_\tau}
 \frac{f_{h,\sigma}(x)}{\omega_{h,\sigma}}=p_-+o(1).
 \label{eq:score-graph-main}
\end{equation}
{Write $\overline F_{\chi_q^2}(t)=\mathbb P(\chi_q^2>t)$.
Then $\vartheta_r(\alpha)<p_-$ if and only if $\alpha<\alpha_*(r)$, where}
\begin{equation}
 \alpha_*(r):=\mathbb P(S_r<p_-)
 =\mathbb E\left[\overline F_{\chi_q^2}
 \left\{2(1+r^2)\log\frac{p_X(X)}{p_-}\right\}\right].
 \label{eq:alpha-star-main}
\end{equation}
\end{proposition}

Conditioning on $X$ in \eqref{eq:Sa-main} gives \eqref{eq:alpha-star-main}.
For $\alpha<\alpha_*(r)$ the population cutoff eventually lies below
the minimum of $f_{h,\sigma}$ on $\mathcal R_\tau$.  For $\alpha>\alpha_*(r)$
it eventually excludes ridge points near a minimum of $p_X$.
When $\alpha=\alpha_*(r)$ the comparison is inconclusive.
Under uniform sampling, $S_r<p_-$ almost surely, so $\alpha_*(r)=1$.

\begin{theorem}[{Recovery by the fixed-mass rule}]
\label{thm:fixed-hdr-main}
Assume the model and geometric conditions of
Section~\ref{subsec:standing-model}, \eqref{eq:one-sided-main}, and
$h/\sigma\to r\in(0,\infty)$.  Let
$0<\alpha<\alpha_*(r)$ be fixed.  Then, with probability tending to one,
\[
 \widehat M_\alpha^{{\mathrm F}}
 {=\widehat{\mathcal R}_h}
 =\{p+\widehat b_h(p):p\in M\},
\]
where $\widehat b_h$ is the normal section of
Theorem~\ref{thm:empirical-graph-main}.  Moreover,
\begin{equation}
 d_{\mathrm H}(\widehat M_\alpha^{{\mathrm F}},M)
 =\OP\{h^2+\sigma^2+h\delta_n\}.
 \label{eq:HDR-rate-main}
\end{equation}
\end{theorem}

\emph{Proof sketch for Theorem~\ref{thm:fixed-hdr-main}.}
Using the same observations to fit the KDE and set the cutoff makes
the values $\widehat f_h(Y_i)$ dependent.  For
$k_{n,\alpha}=\lfloor n\alpha\rfloor+1$, compare their
$k_{n,\alpha}$th order statistic $\widehat c_{h,\alpha}$ with the
same order statistic $\widetilde c_{n,\alpha}$ of the independent
values $f_{h,\sigma}(Y_i)$.  Sorting cannot increase
the largest absolute difference between corresponding entries, so
\begin{equation}
 |\widehat c_{h,\alpha}-\widetilde c_{n,\alpha}|
 \le\sup_{{x\in\mathbb R^D}}|\widehat f_h(x)-f_{h,\sigma}(x)|.
 \label{eq:quantile-perturb-main}
\end{equation}
For each fixed $0<\alpha<1$, the Dvoretzky--Kiefer--Wolfowitz
inequality and \eqref{eq:score-graph-main} imply that
$\widetilde c_{n,\alpha}/\omega_{h,\sigma}$ converges in probability to
$\vartheta_r(\alpha)$.  By Lemma~\ref{audit:lem:common-event},
the right side of \eqref{eq:quantile-perturb-main} is
$\oP(\omega_{h,\sigma})$.  Also, \eqref{eq:weak-bias-main} and
\eqref{eq:section-rate-main} give $\sup_{p\in M}\|\widehat b_h(p)\|=\oP(\tau)$.
Applying \eqref{lr:eq:weak-density} on the empirical graph and using
the same uniform KDE bound, we obtain
\[
 \frac{\widehat c_{h,\alpha}}{\omega_{h,\sigma}}
 \xrightarrow{\mathbb P}\vartheta_r(\alpha),\qquad
 \inf_{p\in M}\frac{\widehat f_h(p+\widehat b_h(p))}{\omega_{h,\sigma}}
 \xrightarrow{\mathbb P}p_-.
\]
Consequently, with probability tending to one, the cutoff retains
the entire empirical graph if $\alpha<\alpha_*(r)$ and excludes part
of it if $\alpha>\alpha_*(r)$.

To exclude other ridge points, note that $\vartheta_r(\alpha)>0$.
The Gaussian bound \eqref{audit:eq:global-envelope} and
Lemma~\ref{audit:lem:common-event} therefore imply that
$\widehat{\mathcal H}_{h,\alpha}\subset\mathcal T_{C_\alpha\tau}(M)$
with probability tending to one for some fixed $C_\alpha>1$.
By Theorem~\ref{thm:empirical-graph-main}, the larger tube contains
the same empirical ridge with probability tending to one.  This proves
the set equality for $\alpha<\alpha_*(r)$, and
\eqref{eq:one-sided-rate-main} gives \eqref{eq:HDR-rate-main}.
Appendix~\ref{lr:sec:fixed-hdr} gives the full proof.

\emph{Choice of $\alpha$.}  If $p_-/p_+\ge\rho_0>0$ and
$r\le\bar r$, monotonicity of the chi-square survival function in
\eqref{eq:alpha-star-main} gives
\[
 \alpha_*(r)\ge
 \overline F_{\chi_q^2}\!\left\{2(1+{\bar r}^2)\log(1/\rho_0)\right\}.
\]
Any positive $\alpha$ strictly below this bound satisfies the condition
in Theorem~\ref{thm:fixed-hdr-main}.  For fixed $r$, $\alpha_*(r)$ can
be arbitrarily small as $p_X$ varies (Lemma~\ref{bw:lem:fixed-mass-no-universal}).
Thus no fixed $\alpha>0$ guarantees retention of the entire nearby ridge for
all continuous positive sampling densities.

If a consistent estimator $\widehat\alpha_*(r)\in(0,1]$ were available,
we could take $\widehat\alpha_n=\widehat\alpha_*(r)/2$.
With probability tending to one, $\widehat\alpha_n$ would lie between
two fixed levels in $(0,\alpha_*(r))$.  The cutoff is nondecreasing in $\alpha$, so
the selected sets are nested.  By Theorem~\ref{thm:fixed-hdr-main},
both levels select the same graph with probability tending to one,
and hence so does $\widehat\alpha_n$.

For fixed $p_X$, dominated convergence in \eqref{eq:alpha-star-main}
gives, as $r\to\infty$,
\begin{equation}
 \alpha_*(r)\longrightarrow \mathbb P\{p_X(X)=p_-\}.
 \label{eq:HDR-degeneration-main}
\end{equation}
The limit is zero when the set of minimizers of $p_X$ has
zero $d$-dimensional volume.  Even under uniform sampling, the gap
$p_- - \vartheta_r(\alpha)$ tends to zero
(Proposition~\ref{bw:prop:HDR-degenerate}).  The vanishing relative-density level in
Section~5.2 allows $h/\sigma\to\infty$ without a known lower bound
on $p_-/p_+$.

\subsection{Relative-density selection}

On the event in Theorem~\ref{thm:empirical-graph-main},
\eqref{eq:relative-estimator-main} retains the entire graph precisely
when $\gamma$ is at most the ratio of the minimum KDE value on the graph
to the global maximum.  Under \eqref{eq:one-sided-main}, even when
$h/\sigma\to\infty$,
\[
 \frac{\min_{p\in M}\widehat f_h(p+\widehat b_h(p))}
      {\sup_{x\in\mathbb R^D}\widehat f_h(x)}
 \xrightarrow{\mathbb P}\frac{p_-}{p_+}.
\]
After division by $\omega_{h,\sigma}$, the numerator converges in
probability to $p_-$ as in Section~\ref{sec:fixed-hdr}.
The denominator divided by $\omega_{h,\sigma}$ converges in probability
to $p_+$ by Lemmas~\ref{audit:lem:global-envelope}
and~\ref{audit:lem:common-event}.

For fixed $0<\gamma<1$, the rule therefore retains the entire graph
if $\gamma<p_-/p_+$ and excludes part of it if $\gamma>p_-/p_+$,
with probability tending to one.  The limit is inconclusive at equality.
By \eqref{audit:eq:global-envelope} and Lemma~\ref{audit:lem:common-event},
the superlevel set lies in $\mathcal T_{C_\gamma\tau}(M)$ for some
fixed $C_\gamma>1$ with probability tending to one.
Theorem~\ref{thm:empirical-graph-main} rules out other ridge points
in this tube.

\begin{corollary}[{A fixed relative level}]
\label{cor:fixed-relative-main}
Assume the model and geometric conditions of
Section~\ref{subsec:standing-model} and \eqref{eq:one-sided-main}.
For every fixed $\gamma$ satisfying
\begin{equation}
 0<\gamma<p_-/p_+,
 \label{eq:fixed-gamma-main}
\end{equation}
{we have, with probability tending to one,}
\[
 \widehat M_\gamma{=\widehat{\mathcal R}_h}
 =\{p+\widehat b_h(p):p\in M\}.
\]
{Moreover,} $d_{\mathrm H}(\widehat M_\gamma,M)
=\OP\{h^2+\sigma^2+h\delta_n\}.$
\end{corollary}

If $p_-/p_+\ge\rho_0>0$ is known, any $0<\gamma<\rho_0$ suffices.
Otherwise, taking $\gamma_n\to0$ ensures that $\gamma_n<p_-/p_+$
eventually for each fixed $p_X$.  Lowering the cutoff can also admit
points far from $M$, where the log-density derivatives are harder to estimate.

For a deterministic sequence $0<\gamma_n<1$, put
$e_n=\delta_n+\delta_n^2$ as in Lemma~\ref{audit:lem:common-event} and define
\begin{equation}
 L_n=\sqrt{\log(1/\gamma_n)},\qquad
 \zeta_n=e_n/\gamma_n.
 \label{eq:zeta-L-main}
\end{equation}
{The Gaussian factor $\exp\{-s^2/(2\tau^2)\}$ equals
$\gamma_n$ at distance $s=\sqrt{2}\,\tau L_n$ from $M$.
The ratio $\zeta_n$ compares the error rate $e_n$ for the normalized
KDE with the level $\gamma_n$.  We call $(\gamma_n)$ \emph{admissible} if}
\begin{equation}
 \gamma_n\to0,\qquad
 \zeta_n(1+L_n^3)\to0,\qquad
 \tau L_n\to0.
 \label{eq:auto-properties-main}
\end{equation}
The second condition controls the error in the scaled projected
gradient on the superlevel set.  The third ensures that this set lies
in a shrinking tube.  For fixed $C_1,C_2>0$, an admissible choice is
\begin{equation}
 \gamma_n(C_1,C_2)
 =\min\!\left\{\frac12,
  \max\!\left(C_1\sqrt{e_n},
  C_2\exp\{-h^{-1/2}\}\right)\right\}.
 \label{eq:auto-gamma-main}
\end{equation}
Both terms in the maximum tend to zero, so the cap at $1/2$ is
eventually inactive.  The first term then gives
$\zeta_n=O(\sqrt{e_n})$ and $L_n^2=O(\log(1/e_n))$, and the second
gives $\tau L_n=O(h^{3/4})$ under \eqref{eq:one-sided-main}
(Lemma~\ref{bw:def:auto-level}).  With $C_1=C_2=1$, the level
depends only on $(n,h,d)$.

\begin{theorem}[Relative-density selection without a contrast bound]
\label{thm:auto-main}
Assume the model and geometric conditions of
Section~\ref{subsec:standing-model} and \eqref{eq:one-sided-main}.
{%
Let $0<\gamma_n<1$ be a deterministic sequence satisfying
\eqref{eq:auto-properties-main}.}  Then, with probability tending to one,
\begin{equation}
 \widehat M_{\gamma_n}{=\widehat{\mathcal R}_h}
 =\{p+\widehat b_h(p):p\in M\},
 \label{eq:auto-equality-main}
\end{equation}
and
\begin{equation}
 d_{\mathrm H}(\widehat M_{\gamma_n},M)
 =\OP\{h^2+\sigma^2+h\delta_n\}.
 \label{eq:auto-rate-main}
\end{equation}
\end{theorem}

{%
\emph{Proof sketch for Theorem~\ref{thm:auto-main}.}
Fix $0<\gamma_0<p_-/p_+$.  Eventually $\gamma_n<\gamma_0$, so
$\widehat M_{\gamma_n}\supseteq\widehat M_{\gamma_0}$.
By Corollary~\ref{cor:fixed-relative-main}, the entire graph is
therefore retained with probability tending to one.

To exclude other ridge points, work on the event in
Lemma~\ref{audit:lem:common-event}.  On this event,
$\sup_x\widehat f_h(x)/\omega_{h,\sigma}=p_++o(1)$, and the uniform
KDE error is $o(\omega_{h,\sigma}\gamma_n)$ since $e_n=o(\gamma_n)$.
Thus $f_{h,\sigma}(x)\ge c\omega_{h,\sigma}\gamma_n$
throughout $\widehat{\mathcal L}_{h,\gamma_n}$ for some fixed $c>0$.
By \eqref{audit:eq:global-envelope}, each such $x$ has tubular
coordinates $x=p+\nu$ with $\|\nu\|\le C\tau L_n=o(1)$.
This tube is wider than $\mathcal T_\tau(M)$ since $L_n\to\infty$.
For the fields in Sections~3.2 and~4.2,
Lemmas~\ref{bw:lem:expanding-pop} and~\ref{bw:lem:relative-logjet}
give, uniformly on the superlevel set,
\[
 F_\tau(p,\nu)=-\nu+O(\tau^2),\qquad
 \|\widehat F_n(p,\nu)-F_\tau(p,\nu)\|
 \le Ch\zeta_n(1+L_n^3)=o(h).
\]
The cubic term comes from multiplying the projector error
$O(\zeta_n(1+L_n^2))$ by the scaled gradient
$\tau^2\nabla\ell_{h,\sigma}(x)=O(h(1+L_n))$.
At a selected ridge point, $\widehat F_n(p,\nu)=0$, so
$\nu=O(\tau^2)+o(h)=o(\tau)$.  Thus every selected ridge point
lies in $\mathcal T_\tau(M)$ for large $n$.  This proves
\eqref{eq:auto-equality-main}, and \eqref{eq:one-sided-rate-main}
gives \eqref{eq:auto-rate-main}.  See Appendix~\ref{app:relative-proof}
for details.

\begin{expositionremark}[Maximum over the observations]
To avoid maximizing $\widehat f_h$ over $\mathbb R^D$, one may replace
the supremum in \eqref{eq:relative-estimator-main} by
$\max_i\widehat f_h(Y_i)$.  Let $m$ maximize $\widehat f_h$.
By \eqref{eq:kde-main}, $\Delta\widehat f_h(m)\le0$ implies
$\sum_i K_h(m-Y_i)(\|Y_i-m\|^2-Dh^2)\le0$, so
$\|Y_j-m\|\le\sqrt D\,h$ for some $j$.  The function
$x\mapsto\widehat\ell_h(x)+\|x\|^2/(2h^2)$ is convex since it is
the logarithm of a sum of exponentials of affine functions.
Its tangent plane at $m$, where $\nabla\widehat\ell_h(m)=0$, gives
\[
 \max_i\widehat f_h(Y_i)\ge\widehat f_h(Y_j)
 \ge e^{-\|Y_j-m\|^2/(2h^2)}\widehat f_h(m)
 \ge e^{-D/2}\widehat f_h(m).
\]
The modified estimate therefore contains $\widehat M_\gamma$ and
is contained in $\widehat M_{e^{-D/2}\gamma}$.
Multiplying the level by $e^{-D/2}$ preserves
\eqref{eq:fixed-gamma-main} and \eqref{eq:auto-properties-main}.
Applying Corollary~\ref{cor:fixed-relative-main} or Theorem~\ref{thm:auto-main}
at both levels shows that the original and modified estimates
coincide with probability tending to one.
\end{expositionremark}}

\section[Bandwidth choice and minimax risk]{Bandwidth choice and {minimax risk}}
\label{sec:bandwidth-choice}

Write $s_n=(\log n)/n$ and $t_n=s_n^{1/(d+2)}$.  When $h\asymp\sigma\asymp t_n$,
all three terms in \eqref{eq:auto-rate-main} are of order $t_n^2$.
In this critical-noise regime, the relative-density rule attains
the minimax rate for expected Hausdorff loss without using $\sigma$.

\subsection[Bandwidth choice]{Bandwidth choice}

To choose $h$, we rewrite the bound in \eqref{eq:auto-rate-main} as
\begin{equation}
 \sigma^2+h^2+s_n^{1/2}h^{1-d/2}
 {{}=\sigma^2+h^2\left\{1+\left(\frac{t_n}{h}\right)^{(d+2)/2}\right\}.}
 \label{eq:rate-envelope-main}
\end{equation}
{The sampling term $h\delta_n=s_n^{1/2}h^{1-d/2}$ equals the smoothing
term $h^2$ at $h=t_n$.  When $\sigma>t_n$, taking $h$ of order $\sigma$
keeps $h/\sigma$ bounded away from zero.}  Write $a\vee b=\max\{a,b\}$.

\begin{corollary}[{Hausdorff error for the relative-density rule}]
\label{cor:optimized-main}
Assume the model and geometric conditions of
Section~\ref{subsec:standing-model}.  Choose a deterministic bandwidth
$h=h_n$ so that $h/\sigma\ge r_0$ and
\begin{equation}
 h\asymp \sigma\vee {t_n}.
 \label{eq:h-opt-main}
\end{equation}
For any deterministic sequence $(\gamma_n)$ satisfying
\eqref{eq:auto-properties-main} with this bandwidth,
\begin{equation}
 d_{\mathrm H}(\widehat M_{\gamma_n},M)
 =\OP{(\sigma^2+t_n^2).}
 \label{eq:optimized-rate-main}
\end{equation}
{The same bound holds for any fixed $0<\gamma<p_-/p_+$.}
\end{corollary}

Since $h\gtrsim t_n$, we have $\delta_n=O(t_n)$ and hence
$h\delta_n=O(h^2)$.  Substituting $h^2\asymp\sigma^2+t_n^2$ in
\eqref{eq:auto-rate-main} gives \eqref{eq:optimized-rate-main}
(see Appendix~\ref{app:sec:bandwidth-consequences}).

For $d\ge3$, the sampling term decreases with $h$, and
\eqref{eq:h-opt-main} minimizes \eqref{eq:rate-envelope-main} up to
a constant factor subject to \eqref{eq:one-sided-main}.  For $d=2$,
the sampling term equals $\sqrt{s_n}$ for every $h$, so any smaller
bandwidth satisfying \eqref{eq:one-sided-main} gives the same rate.

For $d=1$, both $h^2$ and $\sqrt{s_n h}$ increase with $h$.
If $\sigma=o(t_n)$, take $h=(r_0\sigma)\vee(s_n\ell_n)$ with
$\ell_n\to\infty$ and $s_n\ell_n^{3/2}\to0$.  Then
$\delta_n\le\ell_n^{-1/2}\to0$ and $h=o(t_n)$, so
\eqref{eq:rate-envelope-main} is $o(t_n^2)$.
If $\sigma=o(s_n\ell_n)$, the error is $\OP(s_n\sqrt{\ell_n})$
(Proposition~\ref{bw:prop:dimension-opt}).

\subsection{Minimax optimality in the critical-noise regime}
\label{subsec:minimax-critical}

Corollary~\ref{cor:optimized-main} gives a bound in probability for each
fixed $(M,p_X)$.  {We now study expected Hausdorff loss uniformly over
a class of models.}  For fixed $R_*,\kappa>0$ and $0<p_*<p^*<\infty$,
let $\F=\F(d,D,R_*,\kappa,p_*,p^*)$ consist of the pairs $(M,p_X)$
{from Section~\ref{subsec:standing-model} satisfying}
\begin{equation}
 M\subset\overline B(0,R_*),\quad \operatorname{reach}(M)\ge\kappa,
 \quad {p_X\in C^0(M),\quad p_*\le p_X\le p^*},\quad \int_M p_X\,d\VolM=1.
 \label{eq:class}
\end{equation}
{The density bounds are common to the class.}  For fixed $c_\sigma,C_\sigma$, consider noise levels satisfying
\begin{equation}
 {c_\sigma t_n\le\sigma\le C_\sigma t_n,}\qquad
 0<c_\sigma\le C_\sigma<\infty.
 \label{eq:critical}
\end{equation}
{Let $S^d_{R_s}$ be the $d$-dimensional sphere of radius
$R_s$ centered at the origin.  For the lower bound we assume that
there exists $R_s$ such that}
\begin{equation}
 10\kappa<R_s<R_*,\qquad
 p_*<\{\operatorname{Vol}_d(S^d_{R_s})\}^{-1}<p^*.
 \label{eq:slack}
\end{equation}

The strict inequalities allow small perturbations of the sphere and
its uniform density within $\F$.

Under \eqref{eq:critical}, $h=bt_n$ with fixed $b>0$ satisfies
\eqref{eq:h-opt-main} and \eqref{eq:one-sided-main}, since
$h/\sigma\ge b/C_\sigma$ and $\delta_n=b^{-d/2}t_n$.
Both $h$ and the relative level $\gamma_n=\gamma_n(1,1)$
in \eqref{eq:auto-gamma-main} depend only on $(n,d,b)$.

{Since $d_{\mathrm H}(\varnothing,M)=\infty$, an estimate
that is empty with positive probability would have infinite expected
loss.  For the minimax analysis, we therefore define}
\begin{equation}
 {\widehat M_n=
 \begin{cases}
 \widehat M_{\gamma_n}, & \widehat M_{\gamma_n}\ne\varnothing,\\
 \{0\}, & \widehat M_{\gamma_n}=\varnothing.
 \end{cases}}
 \label{eq:completion}
\end{equation}

{Define the minimax expected Hausdorff risk by}
\begin{equation}
 \mathcal R_n(\sigma;\F)
 =\inf_{\widetilde M}\sup_{(M,p_X)\in\F}
   \mathbb E_{M,p_X,\sigma}d_{\mathrm H}(\widetilde M,M),
 \label{eq:minimax}
\end{equation}
{where the infimum is over all Borel measurable maps
$\widetilde M=\widetilde M(Y_1,\ldots,Y_n)$ from $(\mathbb R^D)^n$ to the space of nonempty compact
subsets of $\mathbb R^D$ equipped with the Hausdorff metric.
These estimators may use $\sigma$ and the parameters defining $\F$.
Their outputs need not be manifolds.}

\begin{theorem}[{Minimax expected Hausdorff risk}]\label{thm:minimax}
Let $\F$ be as in \eqref{eq:class} and suppose \eqref{eq:slack} holds.
For the estimator \eqref{eq:completion} with $h=bt_n$, $b>0$ fixed,
and $\gamma_n=\gamma_n(1,1)$, there exist $0<c<C<\infty$ and $n_0$
such that, for all $n\ge n_0$ and all $\sigma$ satisfying
\eqref{eq:critical},
\begin{equation}
 c t_n^2\le \mathcal R_n(\sigma;\F)
 \le \sup_{(M,p_X)\in\F}
 \mathbb E_{M,p_X,\sigma}d_{\mathrm H}(\widehat M_n,M)
 \le C t_n^2.
 \label{eq:main}
\end{equation}
The constants $c,C,n_0$ depend only on $d,D,R_*,\kappa,p_*,p^*$,
$c_\sigma,C_\sigma$ and $b$.  The same upper bound holds for $h=\sigma$
with $\gamma_n(1,1)$ computed at that bandwidth.  Neither upper bound
requires \eqref{eq:slack}.
\end{theorem}

{\color{black}
\begin{remark}[Uniform sampling]\label{rem:uniform-sampling}
The minimax rate in Theorem~\ref{thm:minimax} remains unchanged if we
restrict $\F$ to uniform sampling on each manifold.  The upper bound
applies directly to this subclass.  We prove the lower bound at the
end of Appendix~\ref{sec:lower}.
\end{remark}
}

\emph{Proof sketch for Theorem~\ref{thm:minimax}.}
Because of the strict inequalities in \eqref{eq:ridge-main},
$\widehat M_n$ need not be closed.  By Lemma~\ref{lem:meas}, its closure is a
measurable nonempty compact set with the same Hausdorff loss on every
sample.  Using it in \eqref{eq:minimax} gives the middle inequality in \eqref{eq:main}.

{The class $\F$ imposes no common modulus of continuity on $p_X$ or
the second fundamental form, so the expansion \eqref{eq:weak-bias-main}
for a fixed model does not give a uniform remainder bound.}  Proposition~\ref{prop:popgraph} uses the reach and density bounds to
obtain $\sup_{p\in M}\|b_\tau(p)\|\le C\tau^2$ uniformly over $\F$.

Let $H_n=d_{\mathrm H}(\widehat M_n,M)$.  By Theorem~\ref{thm:uniform},
with probability at least $1-Cn^{-2}$, $\widehat M_n$ is the entire
nearby empirical ridge and $H_n\le C(\tau^2+he_n)\le Ct_n^2$.
Here $\tau\asymp t_n$ and $e_n=\delta_n+\delta_n^2=O(t_n)$.
Denote this event by $\mathcal E_n$.  Lemma~\ref{lem:meas} gives
$\mathbb E H_n^2\le C$, so Cauchy--Schwarz yields
\[
 \mathbb E[H_n\mathbf 1_{\mathcal E_n^c}]
 \le (\mathbb E H_n^2)^{1/2}\mathbb P(\mathcal E_n^c)^{1/2}
 \le Cn^{-1}=o(t_n^2).
\]
Thus $\mathbb E H_n\le Ct_n^2$ uniformly over $\F$ and the noise
levels in \eqref{eq:critical}.

For the lower bound, place a smooth outward bump of height
$\varepsilon t_n^2$ on one of $m\asymp t_n^{-d}$ well-separated caps
of radius $t_n$ on $S^d_{R_s}$.  Transporting the uniform law under
each deformation gives models in $\F$ {with smooth sampling densities
and manifolds separated by} at least $\varepsilon t_n^2$ in Hausdorff distance.  Let $Q_j$ and
$Q_0$ be the laws of one noisy observation under alternative $j$ and
the original sphere, respectively.  Each cap has probability $O(t_n^d)$,
and the bump shifts the conditional Gaussian mean by at most
$\varepsilon t_n^2$.  By \eqref{eq:KL} and \eqref{eq:critical},
\[
 \KL(Q_j^{\otimes n}\Vert Q_0^{\otimes n})
 \le C\frac{n t_n^d(\varepsilon t_n^2)^2}{\sigma^2}
 \le C\varepsilon^2\log n.
\]
Since $\log m\asymp\log n$, Fano's inequality gives a positive lower
bound on the average probability of error in identifying the bump
location for sufficiently small fixed $\varepsilon>0$.  A Hausdorff
error below $\varepsilon t_n^2/2$ would identify the correct location
by minimum distance.  This proves the lower bound even when $\sigma$
is known.  See Appendix~\ref{app:minimax-reconstructed} for details.

\section{Numerical experiments}\label{sec:numerical-experiments}

We compare the mean Hausdorff error of the relative-density estimator
with the rate $t_n^2$ in Theorem~\ref{thm:minimax}.  On a nonuniformly
sampled circle we examine how the two selection rules handle the
less densely sampled arc.  On a uniformly sampled sphere we compare
the observed error with the displacement of the population ridge.

\begin{figure}[H]
 \centering
 \includegraphics[width=.86\linewidth]{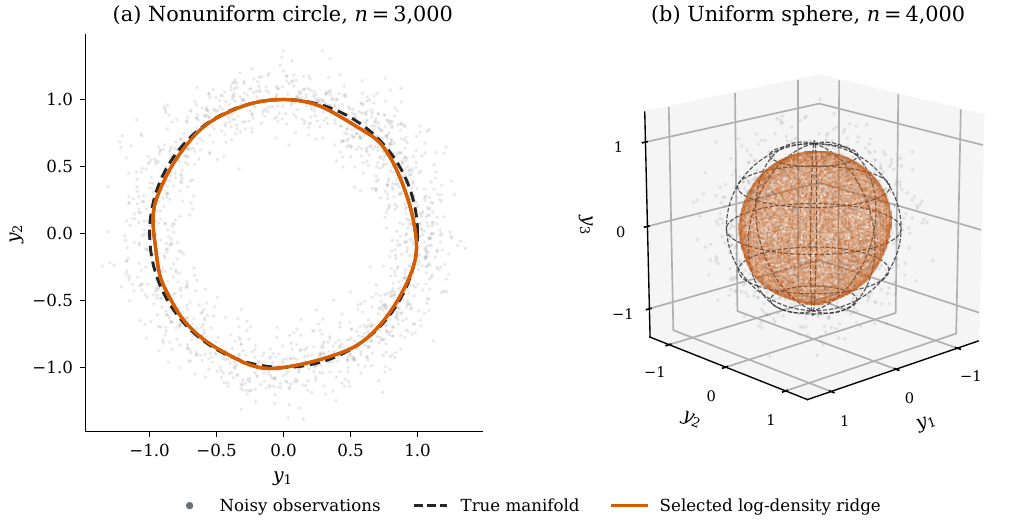}
 \caption{{Selected ridge (orange), true manifold (dashed) and
 noisy observations (gray).  Both estimates use all observations.
 We show 1,500 of 3,000 observations for the circle and 800 of 4,000
 observations and a subset of the fitted triangles for the sphere.}}
 \label{fig:numerical-examples}
\end{figure}

For the circle, we draw $X=(\cos\Theta,\sin\Theta)$ on
$\mathbb S^1\subset\mathbb R^2$, with angular density
$p_\Theta(\theta)=(1+0.25\cos\theta)/(2\pi)$, $0\leq\theta<2\pi$.
For the sphere, we draw $X$ uniformly on
$\mathbb S^2\subset\mathbb R^3$. {%
At each sample size in Table~\ref{tab:numerical-hausdorff}, we generate
200 independent samples from the model in Section~\ref{subsec:standing-model},
with}
\[
 {Y_i=X_i+\sigma Z_i,\qquad
 \sigma=t_n,\qquad h=b t_n,\qquad
 t_n=\left(\frac{\log n}{n}\right)^{1/(d+2)}.}
\]
We take $(d,b)=(1,1)$ for the circle and $(2,1.25)$ for the sphere.
In both models we use the relative-density rule \eqref{eq:relative-estimator-main}
with $\gamma_n=\gamma_n(1,1)$ from \eqref{eq:auto-gamma-main}.
Figure~\ref{fig:numerical-examples} shows the first replication at
the smallest sample size for each model.

\subsection[Computing the selected ridge]{Computing the selected ridge}

Since both manifolds have codimension one, we can trace the empirical
ridge by solving a scalar equation.  Where the smallest eigenvalue of
$\nabla^2\widehat\ell_h(x)$ is simple and negative, let $v(x)$ be a
corresponding unit eigenvector.  By \eqref{eq:ridge-main}, $x$ is on
the ridge if and only if
\[
 g(x):=v(x)^\top\nabla\widehat\ell_h(x)=0.
\]
Reversing the sign of $v(x)$ leaves this equation unchanged.  To avoid
spurious sign changes in $g$, we align eigenvectors at neighboring grid
points before locating zero crossings.

We compute the KDE and its first two derivatives by Fourier convolution
on a Cartesian grid extending beyond the data, with cubic interpolation
between nodes.  To approximate the maximum in \eqref{eq:relative-estimator-main},
we refine the highest grid peaks by local optimization.

For the circle, we use a grid with spacing $h/12$. Each grid
square is divided into two triangles. We locate zero crossings on
triangle edges by bisection and join them to form a polygonal curve.
{We bisect each segment and move its midpoint along the
estimated normal direction to solve $g(x)=0$.}

For the sphere, we use a grid with spacing $h/6$. Each cube is
divided into six tetrahedra, and edge crossings are connected to form
triangular faces. We correct the vertices along the estimated normal
direction {as above}, then subdivide each
face twice and correct the newly introduced vertices. {We
retain the parts of the curve or mesh that satisfy the density cutoff
and the eigenvalue conditions.}

{%
To search for additional ridge components, we run subspace-constrained
mean shift (SCMS) \citep{ozertem2011locally} from all observations
and additional grid points.} At each iteration,
we recompute $v$ and update the location by $h^2g(x)v(x)$, with the
step length capped at $0.55h$ for the sphere. {The stopping
tolerance for $|h^2g(x)|$ is $(2/3)\times10^{-7}t_n^2$ for the circle
and $2.5\times10^{-6}t_n^2$ for the sphere.  We separately examined the 13 circle trajectories
and four sphere trajectories that reached the initial iteration
limits of 160 and 320, respectively.}

{For each cutoff, we check the distance from each converged
SCMS point satisfying the ridge and density conditions to the selected
curve or mesh.  We add the point if this distance exceeds $0.1\Delta$
for the circle or $\max\{0.08\Delta,0.012t_n^2\}$ for the sphere, where
$\Delta$ is the grid spacing.  No converged point met this distance criterion.}

\subsection[Hausdorff error]{Hausdorff error}

{Let $A_n$ be the numerical approximation to the selected ridge.
We call $d(A_n\mid M)$ the \emph{fit error} and $d(M\mid A_n)$ the
\emph{coverage error}.  In this section, $H_n=d_{\mathrm H}(A_n,M)$
is the larger of these two errors and $\overline H_n$ is its mean
over the 200 replications.}

Since $M$ is a unit circle or sphere, the distance from a point $x$
to $M$ equals $|\|x\|-1|$. We compute the fit error over entire
segments or triangles, including interior points where the radius
can be smallest. {For the circle, we bisect angular intervals to
bound the coverage error.  On an interval of length $\eta$ with
endpoint distances $u,v$, the maximum distance to $A_n$ lies between
$\max(u,v)$ and $(u+v+\eta)/2$ by 1-Lipschitz continuity.
We report the lower bound when the two global bounds differ by at
most $10^{-4}t_n^2$.

All 800 sphere meshes were closed and enclosed the origin.
For every $u\in\mathbb S^2$, some $ru$ with $r>0$ therefore lies on
the mesh.  Since $\operatorname{dist}(u,A_n)\le|r-1|\le d(A_n\mid M)$,
the fit error equals $H_n$ for these meshes.}

As $n$ increases, $\overline H_n/t_n^2$ stays between $2.231$ and $2.299$
for the circle and falls from $3.902$ to $3.546$ for the sphere
(Table~\ref{tab:numerical-hausdorff}).

\begin{table}[!htbp]
\centering\small
\caption{{Hausdorff error for the relative-density rule.
The last three columns give the mean, sample standard deviation (SD)
and normalized mean across 200 replications at each sample size.}}
\label{tab:numerical-hausdorff}
\begin{tabular}{lrrrr}
\toprule
Model & $n$ & $\overline H_n$ & SD & $\overline H_n/t_n^2$ \\
\midrule
Circle & $3{,}000$ & 0.04292 & 0.00608 & 2.231 \\
 & $6{,}000$ & 0.02915 & 0.00437 & 2.275 \\
 & $12{,}000$ & 0.01918 & 0.00241 & 2.259 \\
 & $24{,}000$ & 0.01290 & 0.00156 & 2.299 \\
 & $48{,}000$ & 0.00826 & 0.00100 & 2.236 \\
\addlinespace[3pt]
Sphere & $4{,}000$ & 0.17767 & 0.00998 & 3.902 \\
 & $8{,}000$ & 0.12478 & 0.00565 & 3.723 \\
 & $16{,}000$ & 0.08871 & 0.00399 & 3.607 \\
 & $32{,}000$ & 0.06385 & 0.00228 & 3.546 \\
\bottomrule
\end{tabular}
\end{table}

\begin{figure}[!htbp]
 \centering
 \includegraphics[width=.94\linewidth]{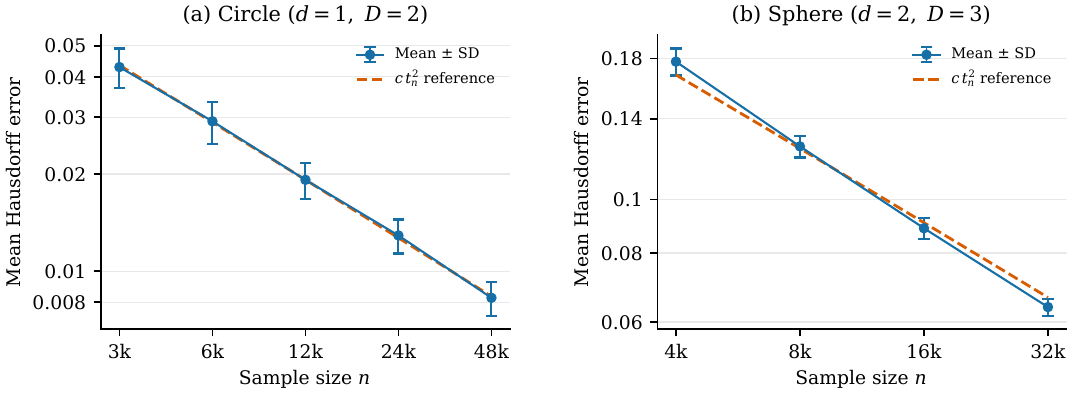}
 \caption{{Mean Hausdorff error versus sample size on
logarithmic axes.  Bars extend one sample standard deviation above and
below each mean.  The dashed curves show $c\,t_n^2$, with $c=2.260$
for the circle and $c=3.692$ for the sphere.  In each panel, $\log c$
is the average of $\log(\overline H_n/t_n^2)$ over the sample sizes.}}
\label{fig:numerical-rates}
\end{figure}
\FloatBarrier

For the sample sizes in Figure~\ref{fig:numerical-rates}, regressing
$\log\overline H_n$ on $\log(t_n^2)$ with an intercept gives slopes
of $0.996$ for the circle and $1.103$ for the sphere.  Resampling the
200 errors with replacement within each sample size and refitting
the regression 5,000 times gives 95\% bootstrap percentile intervals
of $(0.982,1.010)$ and $(1.093,1.112)$, respectively.  These intervals
measure Monte Carlo uncertainty over the sample sizes studied.
A slope above one for the sphere is consistent with
Theorem~\ref{thm:minimax}, which gives the asymptotic order of the
worst-case expected loss over $\F$.

\paragraph{Numerical accuracy.}
{We repeated the reconstruction for 30 prespecified samples
at each size on finer grids with different origins, using spacings
$h/24$ for the circle and $h/8$ for the sphere.  In units of $t_n^2$,
the largest upper bounds on the change in Hausdorff error were
$0.00022$ and $0.00055$, respectively.  The corresponding upper bounds
on the Hausdorff distance between the two reconstructions were
$0.00198$ and $0.00500$.  At selected vertices and interior points
of the relative-density estimates, we also solved $g(x)=0$ along the
estimated normal by direct Gaussian summation.  The largest corrections
were about $0.00142t_n^2$ for the circle and $0.00185t_n^2$ for the sphere,
small compared with the errors in Table~\ref{tab:numerical-hausdorff}.}

\subsection[Ridge selection on the circle]{Ridge selection on the circle}

For the circle, $h/\sigma=1$ and $q=1$.  Evaluating
\eqref{eq:alpha-star-main} numerically gives $\alpha_*(1)\simeq0.3447$.
Section~\ref{sec:fixed-hdr} thus predicts that, with probability tending
to one, the fixed-mass rule retains the entire nearby ridge at
$\alpha=0.20$ and omits part of it at $\alpha=0.50$.

We compare these two choices with the relative-density rule on the same
200 samples at each of $n=3{,}000$, $12{,}000$ and $48{,}000$.  For
each sample we fit the KDE once, trace the ridge down to the lowest of
the three cutoffs, and apply each cutoff to the same candidate curve.
For \eqref{eq:HDR-estimator-main}, we refine the KDE values near the
required order statistic by direct Gaussian summation.

We call a direction covered if the ray from the origin in that direction
intersects the estimated curve.  We count a curve as covering all
directions when the largest angular gap is at most $10^{-10}$ radians.
We also record the fraction of the lower-density semicircle
($\cos\theta<0$) covered by the curve.

\begin{figure}[!t]
\centering
\includegraphics[width=.96\linewidth]{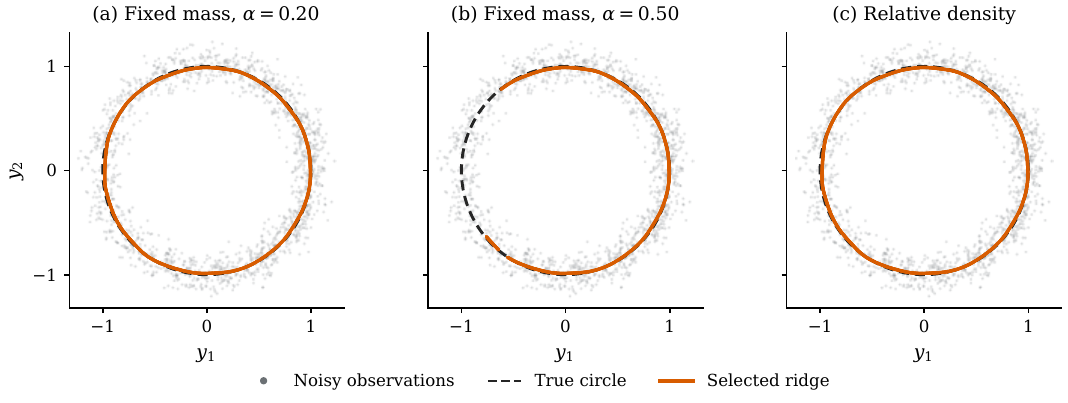}
\caption{{Two fixed-mass estimates and the relative-density
estimate for the same sample of size $12{,}000$.  Each panel shows
the same 1,500 observations.  At $\alpha=0.50$, the cutoff excludes
the arc around $(-1,0)$, where the sampling density is lowest.}}
\label{fig:numerical-selectors}
\end{figure}
\FloatBarrier

Table~\ref{tab:numerical-selectors} summarizes the angular coverage
and the two directed errors.  At $n=12{,}000$ and $\alpha=0.20$, the
average fraction covered rounds to $1.000$ even though two curves
have small gaps.

\begin{table}[!htbp]
\centering\small
\caption{{Ridge selection on the circle.  Full counts the
curves covering all directions out of 200 replications.  The remaining
columns give the mean fraction of the lower-density semicircle covered
and the two mean directed Hausdorff errors.  Relative denotes
$\gamma_n=\gamma_n(1,1)$.}}
\label{tab:numerical-selectors}
\begin{tabular}{rlrrrr}
\toprule
$n$ & Rule & Full & {Low-density arc} & {Fit error} & {Coverage error} \\
\midrule
$3{,}000$ & $\alpha=0.20$ & 193 & 0.999 & 0.0429 & 0.0440 \\
 & $\alpha=0.50$ & 0 & 0.433 & 0.0409 & 0.7359 \\
 & Relative & 200 & 1.000 & 0.0429 & 0.0429 \\
\addlinespace[3pt]
$12{,}000$ & $\alpha=0.20$ & 198 & 1.000 & 0.0192 & 0.0192 \\
 & $\alpha=0.50$ & 0 & 0.424 & 0.0180 & 0.7904 \\
 & Relative & 200 & 1.000 & 0.0192 & 0.0192 \\
\addlinespace[3pt]
$48{,}000$ & $\alpha=0.20$ & 200 & 1.000 & 0.0083 & 0.0083 \\
 & $\alpha=0.50$ & 0 & 0.415 & 0.0078 & 0.8611 \\
 & Relative & 200 & 1.000 & 0.0083 & 0.0083 \\
\bottomrule
\end{tabular}
\end{table}

The relative-density rule covered every direction in all 600 samples.
The fixed-mass rule did so in 591 samples at $\alpha=0.20$ and in none
at $\alpha=0.50$.  Recomputing the endpoints of the retained arcs by
direct Gaussian summation left these classifications unchanged.
Figure~\ref{fig:numerical-selectors} illustrates why the two directed
errors differ so much at $\alpha=0.50$.  The retained arcs lie close
to the circle, but a gap remains near $(-1,0)$.  As $n$ increased
from 3,000 to 48,000, the mean fit error fell from $0.0409$ to
$0.0078$, while the mean coverage error rose from $0.7359$ to $0.8611$.
\FloatBarrier

\subsection[Population displacement on the sphere]{Population displacement on the sphere}

To interpret the slope of $1.103$ for the sphere, we first examine
the population ridge.  For $r=\|x\|>0$, $x^\top X/r$ is uniform on
$[-1,1]$, so integrating the Gaussian kernel gives
\[
 f_{h,\sigma}(x)\ \propto\
 \exp\!\left\{-\frac{r^2+1}{2\tau^2}\right\}
 \frac{\sinh(r/\tau^2)}{r/\tau^2},\qquad \tau^2=2.5625\,t_n^2.
\]
The nearby population ridge $\mathcal R_\tau$ is a concentric sphere.
Setting the radial derivative of $\ell_{h,\sigma}$ to zero gives
$r_\tau=\coth(r_\tau/\tau^2)-\tau^2/r_\tau$ for its radius $r_\tau$.
At the root near one, the radial second derivative is negative and
the tangential eigenvalues vanish.  Since $\coth(r_\tau/\tau^2)$ tends
to one exponentially fast, the population displacement
$B_n=1-r_\tau$ satisfies $B_n(1-B_n)=\tau^2+O(e^{-1/\tau^2})$.
Expanding at $B_n=0$ gives $B_n=\tau^2+\tau^4+O(\tau^6)$.
Thus $B_n/t_n^2$ approaches $2.5625$ from above.

Across the four sample sizes, $B_n/t_n^2$ decreases from $2.962$ to
$2.693$, while $\overline H_n/B_n$ ranges only from $1.312$ to $1.317$.
The slope of $\log B_n$ against $\log(t_n^2)$ is $1.102$, so the departure
of the fitted slope from one is already apparent at the population level.

The distance $S_n=d_{\mathrm H}(A_n,\mathcal R_\tau)$ from the
numerical estimate to the population ridge includes both sampling
and numerical errors.  The mean of $S_n/t_n^2$ decreases from $1.073$
to $0.943$.  The triangle inequality gives $|H_n-B_n|\le S_n$, so
$B_n$ and $S_n$ need not add up to $H_n$.

\FloatBarrier

\section{Discussion}
\label{sec:discussion}

In the circle experiment, one side of the circle is sampled more
densely than the other.  Yet to leading order the population ridge
is displaced inward by the same amount all around the circle.
More generally, the leading displacement of the population ridge
depends only on the mean curvature vector of the manifold and the combined
effect of observation noise and kernel smoothing.

To see why we take logarithms, consider the approximately Gaussian
profile of the expected KDE along a normal direction at $p\in M$.
For bounded $u\in N_pM$, \eqref{lr:eq:weak-density} gives, uniformly in $p$,
\[
 \ell_{h,\sigma}(p+\tau u)
 =\log\{\omega_{h,\sigma}p_X(p)\}-\tfrac12\|u\|^2+o(1).
\]
To leading order, changing $p_X(p)$ shifts the parabola up or down
without changing its curvature.  For any positive continuous sampling
density, the log density curves much more sharply in normal than in
tangent directions, even where sampling is sparse.

The variation in height matters when we select ridge points.
In Figure~\ref{fig:numerical-selectors}, raising the cutoff in the
fixed-mass rule removes an arc from the less densely sampled side
of the circle.  The retained arcs still lie close to the circle,
but points on the circle near the middle of the gap are far from
the estimate.  This gap accounts for the large Hausdorff error.
On the same sample, the relative-density rule retains a curve that
covers every direction.

The cutoff must be low enough to retain the ridge in sparsely sampled
regions and high enough to exclude ridge points far from the manifold.
Under their respective conditions, both rules select exactly the
nearby empirical ridge with probability tending to one.  For the
fixed-mass rule, the range of admissible levels depends on the
sampling density.  The relative-density rule sets the cutoff at a
fraction of the maximum KDE value.  By letting this fraction decrease
at a suitable rate as the sample size grows, we can choose the cutoff
without knowing how much the sampling density varies over the manifold.

In the critical-noise regime, we can choose both the bandwidth and
this fraction using only the sample size and the intrinsic dimension.
Under the assumptions of our \hyperref[thm:minimax]{minimax theorem},
the resulting estimator attains the optimal rate for expected
Hausdorff loss.  The matching lower bound holds even for estimators
that know the noise level.

{The minimax rate in Theorem~\ref{thm:minimax} remains unchanged for
measurable sampling densities satisfying the bounds in \eqref{eq:class}
almost everywhere.  We use continuity to identify the leading curvature
term in \eqref{eq:weak-bias-main}.  For the risk bound, we need only
the order of the displacement.  The bounds on the displacement and
the empirical error in Appendix~\ref{app:minimax-reconstructed} depend
on the sampling density only through its upper and lower bounds.
The lower bound on the risk already holds for smooth sampling densities.}

\section*{Acknowledgments}
Part of this work was carried out during the conference
``Interactions of Statistics and Geometry III'' in Bonn.
The Hausdorff Research Institute for Mathematics (HIM) organized
the conference as part of its Dual Trimester Program
``Geometric Statistics: theory, application, and computation.''
The conference was funded by the Deutsche Forschungsgemeinschaft
(DFG, German Research Foundation) under Germany's Excellence
Strategy~-- EXC-2047/2~-- 390685813.
\par

\appendix
\section*{Appendices}
Appendix~\ref{lr:sec:model-tiers} collects notation.
Appendices~\ref{app:uniform-geometry}--\ref{app:sec:expanding-population}
give geometric and concentration bounds.
Appendix~\ref{app:empirical-proof} proves Theorem~\ref{thm:empirical-graph-main},
and Appendices~\ref{lr:sec:fixed-hdr}--\ref{app:relative-proof} analyze
the two selection rules.  Appendix~\ref{app:sec:bandwidth-consequences}
studies bandwidth choice, and Appendix~\ref{app:minimax-reconstructed}
proves Theorem~\ref{thm:minimax}.

\section{Notation and conventions for the proofs}
\label{lr:sec:model-tiers}
We use the model of Section~\ref{subsec:standing-model} with the reach
and density assumptions \eqref{eq:reach}--\eqref{eq:assumptions-main}.
Unless stated otherwise, we keep $(M,p_X)$ fixed in
Appendices~\ref{lr:sec:model-tiers}--\ref{app:sec:bandwidth-consequences}.
The mean curvature expansion in \eqref{eq:weak-bias-main}
holds uniformly over $p\in M$, but its remainder may depend on
$(M,p_X)$.  Proposition~\ref{prop:popgraph}
gives $\sup_{p\in M}\|b_\tau(p)\|\le C\tau^2$ for $0<\tau\le\tau_0$,
where $C$ and $\tau_0$ are uniform over the class $\F$ in \eqref{eq:class}.

With $h=h_n$ and $\sigma=\sigma_n$, we use the notation
\[
 q=D-d,\qquad \tau^2=h^2+\sigma^2,\qquad
 \omega_{h,\sigma}=(h/\tau)^q,
 \qquad p_-:=\min_Mp_X,\quad p_+:=\max_Mp_X.
\]
{We write $T_p=T_pM$ and $N_p=N_pM$, or simply $T$ and
$N$ when $p$ is fixed.  For a subspace $V\subseteq\mathbb R^D$, $P_V$
is the orthogonal projection from $\mathbb R^D$ onto $V$ and $I_V$
is the identity on $V$.  We use the Euclidean norm for vectors and
the operator norm for linear and multilinear maps.}

The rescaled Gaussian KDE and its expectation are
\begin{align}
 \fhat(x)&={\frac{1}{n(2\pi h^2)^{d/2}}\sum_{i=1}^n}
 e^{-\|x-Y_i\|^2/(2h^2)},
 \label{lr:eq:kde}\\
 \fpop(x)&=\omega_{h,\sigma}\int_M(2\pi\tau^2)^{-d/2}
 e^{-\|x-z\|^2/(2\tau^2)}p_X(z)\,d\VolM(z).
 \label{lr:eq:population-density}
\end{align}
Write $\ellpop=\log\fpop$ and $\ellhat=\log\fhat$.  For $g=\ellpop$
and $g=\ellhat$, we denote the projector $P_\perp^g$ in
\eqref{eq:ridge-main} by $\Pperp$ and $\Phat$, respectively.
Each projector is defined
at points $x$ where $\lambda_d^g(x)>\lambda_{d+1}^g(x)$.
In the proofs we use the scaled projected gradients
\begin{equation}
 \mathcal G_\tau(x)=\tau^2\Pperp(x)\nabla\ellpop(x),\qquad
 \widehat{\mathcal G}_{h,\tau}(x)
 =\tau^2\Phat(x)\nabla\ellhat(x).
 \label{eq:scaled-fields-appendix}
\end{equation}
Multiplication by $\tau^2>0$ preserves the zeros of each projected
gradient.  For the population field, \eqref{eq:posterior-gradient-main}
gives $\mathcal G_\tau(x)=\Pperp(x)\{m_\tau(x)-x\}$.  Here $m_\tau(x)$
and $\Sigma_\tau(x)$ denote the mean and covariance of the posterior
distribution $\Pi_{\tau,x}$ in \eqref{eq:posterior-main}.

Along the normal fiber $x=p+\nu$, the ranges of $\Pperp(x)$ and
$\Phat(x)$ may vary with $\nu\in N_p$.  In
Sections~\ref{sec:population} and~\ref{sec:bandwidth} we therefore
project both fields onto the fixed space $N_p$, obtaining
\[
 F_\tau(p,\nu)=P_{N_p}\mathcal G_\tau(x),\qquad
 \widehat F_n(p,\nu)=P_{N_p}\widehat{\mathcal G}_{h,\tau}(x).
\]

Fix $\varrho>0$.  For sufficiently small $\tau$, the population ridge
in $\mathcal T_{\varrho\tau}(M)$ is $\Rpop=\{p+b_\tau(p):p\in M\}$
by Theorem~\ref{thm:population-main}.  The empirical ridge in this tube,
$\Rhat=\ridge(\ellhat)\cap\mathcal T_{\varrho\tau}(M)$, is the normal
graph of $\bhat$ on the event $\mathcal E_n$ of
Theorem~\ref{thm:empirical-graph-main}, with $\mathbb P(\mathcal E_n)\to1$.
In Section~\ref{sec:selection} we take $\varrho=1$.  Neither selection
rule uses the tube.

\section{Uniform geometry under \texorpdfstring{$C^2$}{C2} regularity}
\label{app:uniform-geometry}

The posterior bounds in Appendices~\ref{app:posterior} and~\ref{app:sec:expanding-population}
rely on local coordinates near each $p\in M$ and a distance bound
valid on all of $M$.

\begin{lemma}[{Uniform local graphs over tangent spaces}]
\label{lr:lem:c2-chart}
{There exist $0<r_2<r_1$ such that every $p\in M$
has a neighborhood in $M$ containing $M\cap B(p,r_2)$ and parametrized by
\[
 z=p+v+g_p(v),\qquad v\in T_p,\quad \|v\|<r_1,\quad g_p(v)\in N_p.
\]
The maps $g_p$ are $C^2$.  For some common modulus
$\omega_M(r)\downarrow0$ as $r\downarrow0$, we have}
\begin{align}
g_p(v)&=\frac12\II_p(v,v)+r_p(v),
&\|r_p(v)\|&\le \omega_M(\|v\|)\|v\|^2,
\label{lr:eq:c2-g}\\
D_vg_p(v)&=\II_p(v,\cdot)+r_p^{(1)}(v),
&\|r_p^{(1)}(v)\|&\le \omega_M(\|v\|)\|v\|.
\label{lr:eq:c2-dg}
\end{align}
{The volume element satisfies, uniformly in $p$,}
\begin{equation}
d\VolM(z)=J_p(v)\,dv,\qquad
J_p(v)={\det\{I_{T_p}+Dg_p(v)^*Dg_p(v)\}^{1/2}}=1+O(\|v\|^2).
\label{lr:eq:c2-J}
\end{equation}
\end{lemma}

\begin{proof}
Fix $p_0\in M$.  In a local $C^1$ orthonormal tangent frame,
the map $z\mapsto P_{T_p}(z-p)$ has derivative $I_{T_p}$ at $z=p$.
The inverse function theorem with parameter $p$ gives neighborhoods
$U_0,W$ of $p_0$ in $M$ and $r>0$ such that, for $p\in U_0$ and
$v\in T_p$ with $\|v\|<r$, there is a unique $z\in W$ with $P_{T_p}(z-p)=v$.
Write $z=p+v+g_p(v)$.  Choose a neighborhood $U$ of $p_0$ with
$\overline U\subset U_0\cap W$.  By compactness, some $0<\delta<r$
satisfies $M\cap B(p,\delta)\subset W$ for all $p\in U$.
The graph contains this intersection since $\|P_{T_p}(z-p)\|\le\|z-p\|$.

In a $C^2$ chart $z=\phi(w)$, the first two $w$-derivatives of
$P_{T_p}(\phi(w)-p)$ are jointly continuous in $(p,w)$.  Differentiating
the inverse in $v$ therefore gives joint continuity of $D^2g_p(v)$
in $(p,v)$.  Take a finite cover by these smaller neighborhoods and choose
common radii $0<r_2<r_1$ with $r_1<r$ and $r_2<\delta$ in every
chart.  Uniform continuity on $\overline U\times\{\|v\|\le r_1\}$
in each frame gives $\|D^2g_p(v)-D^2g_p(0)\|\le\omega_M(\|v\|)$.
Since $g_p(0)=0$, $Dg_p(0)=0$ and $D^2g_p(0)=\II_p$ by
\eqref{eq:II-sign-main}, integration along $[0,v]$ gives
\eqref{lr:eq:c2-dg} and then \eqref{lr:eq:c2-g}.
The graph Jacobian in \eqref{lr:eq:c2-J} is $1+O(\|v\|^2)$
because $Dg_p(v)=O(\|v\|)$.
\end{proof}

On the graph, \eqref{lr:eq:c2-g} gives $\|g_p(v)\|\le C\|v\|^2$.
Fix $\varrho>0$ and let $x=p+\nu$, where $\nu\in N_p$ and
$\|\nu\|\le\varrho\tau$.  For small $\tau$, orthogonality gives
\begin{equation}
 \|x-z\|^2-\|\nu\|^2
 =\|v\|^2-2\langle\nu,g_p(v)\rangle+\|g_p(v)\|^2
 \ge \tfrac12\|v\|^2.
 \label{lr:eq:quadratic-localization}
\end{equation}
The reach bound controls the distance to every $z\in M$, even when
$\|\nu\|/\tau$ is unbounded.

\begin{lemma}[{Distance bounds and posterior moments}]
\label{audit:lem:reach-domination}
For $p,z\in M$,
\begin{equation}
 \|P_{N_p}(z-p)\|\le\frac{\|z-p\|^2}{2\kappa}.
 \label{audit:eq:reach-chord}
\end{equation}
Consequently, for $x=p+\nu$, $\nu\in N_p$, $s=\|\nu\|<\kappa$,
\begin{equation}
 {s^2+(1-s/\kappa)\|z-p\|^2\le\|x-z\|^2
 \le s^2+(1+s/\kappa)\|z-p\|^2.}
 \label{audit:eq:factored-distance}
\end{equation}
Let $I_\tau(x)$ be the denominator in \eqref{eq:posterior-main}
and let $U\sim\Pi_{\tau,x}$.
Uniformly over $p\in M$ and $\nu\in N_p$ with $s\le\kappa/4$,
for all small $\tau$,
\begin{equation}
 c\tau^d e^{-s^2/(2\tau^2)}\le {I_\tau(x)}
 \le C\tau^d e^{-s^2/(2\tau^2)},
 \label{audit:eq:uniform-normalizer}
\end{equation}
{and for every fixed nonnegative integer $m$ and all $a\ge0$,}
\begin{equation}
 {\mathbb E_{\Pi_{\tau,x}}\!\left[
 \|U-p\|^m\mathbf 1_{\{\|U-p\|\ge a\}}\right]
 \le C_m\tau^m e^{-3a^2/(16\tau^2)}.}
 \label{audit:eq:chord-moments}
\end{equation}
\end{lemma}

\begin{proof}
{Since the components of $M$ are open in $M$ and $M$ is compact,
there are only finitely many.  If there is more than one, choose a
closest pair of points on distinct components.  Both are nearest
points on $M$ to their midpoint.  Indeed, any point of $M$ closer
to the midpoint would be closer to both endpoints than they are to
each other and would belong to a different component from at least one.
By \eqref{eq:reach}, distinct components are therefore at least
$2\kappa$ apart.  Thus every
point at distance less than $\kappa$ from a component has its unique
nearest point on $M$ in that component.  Each component therefore has
reach at least $\kappa$.}

{For $p,z$ on the same component, \eqref{audit:eq:reach-chord}
follows from} \citet[Lemma~1]{aamari2019nonasymptotic}.
{For points on distinct components, it follows from
$\|P_{N_p}(z-p)\|\le\|z-p\|$ and $\|z-p\|\ge2\kappa$.}  Since
$|\langle\nu,z-p\rangle|\le s\|P_{N_p}(z-p)\|$, expanding
$\|p+\nu-z\|^2$ gives \eqref{audit:eq:factored-distance}.

For $s\le\kappa/4$, the upper bound in \eqref{audit:eq:factored-distance}
gives $\|x-z\|^2\le s^2+C\tau^2$ on the patch $\|v\|\le\tau$
of Lemma~\ref{lr:lem:c2-chart}, since $\|z-p\|\le C\tau$ there.
Integrating over this patch with $J_p\ge1$ and $p_X\ge p_-$ proves
the lower bound in \eqref{audit:eq:uniform-normalizer}.

Finitely many graphs with bounded Jacobians cover $M$.  Orthogonal
projection maps $B(y,t)$ into a $d$-ball of radius $t$ on each
tangent space, so $\VolM(M\cap B(y,t))\le Ct^d$.  Put $r=\|z-p\|$.
Summing over $j\tau\le r<(j+1)\tau$ gives
\[
 \int_M r^m e^{-3r^2/(16\tau^2)}p_X(z)\,d\VolM(z)
 \le Cp_+\tau^{d+m}\sum_{j=0}^\infty (j+1)^{d+m}e^{-3j^2/16}
 \le C_m\tau^{d+m}.
\]
For $r\ge a$, \eqref{audit:eq:factored-distance} gives
$\|x-z\|^2\ge s^2+3(a^2+r^2)/8$.  Taking $a=m=0$ proves the upper
bound in \eqref{audit:eq:uniform-normalizer}.  Dividing by its lower
bound cancels $e^{-s^2/(2\tau^2)}$ and gives \eqref{audit:eq:chord-moments}
for all $a,m$.
\end{proof}

In \eqref{audit:eq:chord-moments}, $a=0$ gives the full moment bound and $a=r_2$
bounds the tail outside the chart.

\section{Posterior asymptotics}

\label{app:posterior}

\begin{proof}[Proof of Proposition~\ref{prop:posterior-main}]
For fixed $\tau>0$, compactness of $M$ and smoothness of the Gaussian
kernel justify differentiation under the integral in
\eqref{eq:convolution-main}.  Dividing the result by $f_{h,\sigma}(x)$ gives
\begin{equation}
 \nabla\ellpop(x)=\frac{1}{\tau^2}\int_M(z-x)\,\Pi_{\tau,x}(dz)
 =\frac{m_\tau(x)-x}{\tau^2}.
 \label{lr:eq:posterior-gradient}
\end{equation}
By \eqref{eq:posterior-main}--\eqref{eq:posterior-moments-main} and the
quotient rule, the Jacobian of the posterior mean is
\[
 Dm_\tau(x)=\frac{1}{\tau^2}\int_M
 (z-m_\tau(x))(z-x)^{\mathsf T}\,\Pi_{\tau,x}(dz)
 =\frac{\Sigma_\tau(x)}{\tau^2},
\]
where the last equality uses $\int_M(z-m_\tau(x))\,\Pi_{\tau,x}(dz)=0$.
Differentiating \eqref{lr:eq:posterior-gradient} now yields
\begin{equation}
 \nabla^2\ellpop(x)=\frac{Dm_\tau(x)-I_D}{\tau^2}
 =-\frac{I_D}{\tau^2}+\frac{\Sigma_\tau(x)}{\tau^4}.
 \label{lr:eq:posterior-hessian}\qedhere
\end{equation}
\end{proof}

Fix $(M,p_X)$.  For $p\in M$ and $x=p+\nu$ with $\nu\in N_p$,
let $U\sim\Pi_{\tau,x}$.  Define the rescaled tangent and normal components of $U-p$ by
\[
 V=\tau^{-1}P_{T_p}(U-p),\qquad W=\tau^{-2}P_{N_p}(U-p).
\]
By \eqref{audit:eq:reach-chord}, $\|W\|\le\|U-p\|^2/(2\kappa\tau^2)$.
Thus \eqref{audit:eq:chord-moments} with $a=0$ gives
$\mathbb E\|V\|^k+\mathbb E\|W\|^k\le C_k$ for each fixed integer $k\ge1$,
uniformly for $\|\nu\|\le\kappa/4$.  To derive the expansions, we
take $\nu=\tau\eta$ with $\|\eta\|\le\varrho$ for fixed $\varrho>0$.

\begin{lemma}[{Gaussian limit in tangent coordinates}]
\label{lr:lem:posterior-law}
Let $\mu_{\tau,p,\eta}$ be the law of $V$ and
$\Phi_p=N(0,I_{T_p})$.  If $U$ belongs to the graph $\mathcal U_p$ of Lemma~\ref{lr:lem:c2-chart}, then
$W=\widetilde G_{\tau,p}(V)$, where
\[
 \widetilde G_{\tau,p}(s)=
 \begin{cases}
  g_p(\tau s)/\tau^2, & \|\tau s\|<r_1,\\
  0, & \text{otherwise}.
 \end{cases}
\]
{For every integer $m\ge0$ and every $1\le r<\infty$, we have as $\tau\downarrow0$}
\begin{align}
 &\int_{T_p}(1+\|s\|^m)\,
   d\lvert\mu_{\tau,p,\eta}-\Phi_p\rvert(s)
 \longrightarrow0,
 \label{lr:eq:weighted-tv}\\
 &\int_{T_p}
 \left\|\widetilde G_{\tau,p}(s)
 -\frac12\II_p(s,s)\right\|^r\,\Phi_p(ds)
 \longrightarrow0,
 \label{lr:eq:weighted-G-convergence}
\end{align}
{uniformly over $p\in M$ and $\eta\in N_p$ with $\|\eta\|\le\varrho$.
Here $|\mu_{\tau,p,\eta}-\Phi_p|$ is the total variation
measure of the difference.}
\end{lemma}

\begin{proof}
Let $A=\tau^{-d}e^{\|\nu\|^2/(2\tau^2)}I_\tau(x)$, with $I_\tau(x)$
as in Lemma~\ref{audit:lem:reach-domination}.  For $\|\tau s\|<r_1$, substituting
$z=p+\tau s+g_p(\tau s)$ in \eqref{eq:posterior-main} gives
$A\,\mathbb P(V\in ds,\,U\in\mathcal U_p)=w(s)\,ds$, where
\[
 {w(s)=}
 \exp\!\left\{-\frac{\|s\|^2}{2}
  +\frac{\langle \nu,g_p(\tau s)\rangle}{\tau^2}
  -\frac{\|g_p(\tau s)\|^2}{2\tau^2}\right\}
 p_X(p+\tau s+g_p(\tau s))J_p(\tau s).
\]
Set $w(s)=0$ for $\|\tau s\|\ge r_1$.  By \eqref{lr:eq:c2-g},
$\|g_p(\tau s)\|\le C\tau^2\|s\|^2$.  Hence \eqref{lr:eq:c2-J}
and uniform continuity of $p_X$ give
$w(s)=p_X(p)e^{-\|s\|^2/2}+o(1)$ uniformly on bounded sets.
By \eqref{audit:eq:factored-distance}, $w(s)\le Ce^{-3\|s\|^2/8}$
for small $\tau$.  Truncation to a ball followed by a Gaussian tail
bound gives convergence in $L^1$ with weight $1+\|s\|^m$.

If $U\notin\mathcal U_p$, then $\|U-p\|\ge r_2$.  By
\eqref{audit:eq:chord-moments} with $a=r_2$,
$\mathbb E[(1+\|V\|^m)\mathbf 1_{\{U\notin\mathcal U_p\}}]$ is
exponentially small.  Since $A$ is bounded by \eqref{audit:eq:uniform-normalizer},
\[
 A=A\,\mathbb P(U\in\mathcal U_p)+o(1)
   =\int_{T_p} w(s)\,ds+o(1)=(2\pi)^{d/2}p_X(p)+o(1).
\]
Since $p_X\ge p_->0$, $w/A$ converges in weighted $L^1$ to the density
of $\Phi_p$.  The bound outside $\mathcal U_p$ then proves
\eqref{lr:eq:weighted-tv} even if that part of the law has no density.
Finally, \eqref{lr:eq:c2-g} gives
$\widetilde G_{\tau,p}(s)=\II_p(s,s)/2+o(1)$ uniformly on bounded sets
and $\|\widetilde G_{\tau,p}(s)\|\le C\|s\|^2$ everywhere.
The same truncation argument gives \eqref{lr:eq:weighted-G-convergence}.
\end{proof}

\begin{proposition}[{Expected KDE and posterior moments}]
\label{lr:prop:weak-moments}
{Fix $\varrho>0$.  As $\tau\downarrow0$,
uniformly over $p\in M$ and $\nu\in N_p$ with $\|\nu\|\le\varrho\tau$,}
\begin{align}
\frac{\fpop(p+\nu)}{\thick}
&=e^{-\|\nu\|^2/(2\tau^2)}p_X(p)\{1+o(1)\},
\label{lr:eq:weak-density}\\
P_{T_p}\{m_\tau(p+\nu)-p\}&=o(\tau),
\label{lr:eq:weak-meanT}\\
P_{N_p}\{m_\tau(p+\nu)-p\}
&=\frac{\tau^2}{2}\Hh(p)+o(\tau^2),
\label{lr:eq:weak-meanN}\\
P_{T_p}\Sigma_\tau(p+\nu)P_{T_p}
&=\tau^2\{{P_{T_p}}+o(1)\},
\label{lr:eq:weak-TT}\\
P_{T_p}\Sigma_\tau(p+\nu)P_{N_p}&=o(\tau^3),
\label{lr:eq:weak-TN}\\
P_{N_p}\Sigma_\tau(p+\nu)P_{N_p}&=O(\tau^4).
\label{lr:eq:weak-NN}
\end{align}
{Write $m_\tau=m_\tau(p+\nu)$.  For nonnegative integers $r,s$
with $r+s\le6$, uniformly over $p\in M$ and $\nu\in N_p$ with
$\|\nu\|\le\kappa/4$, we have}
\begin{equation}
\E_{\Pi_{\tau,p+\nu}}
\left[\|P_{T_p}(U-m_\tau)\|^r
      \|P_{N_p}(U-m_\tau)\|^s\right]
\le C\tau^{r+2s}.
\label{lr:eq:mixed-moment-scale}
\end{equation}
\end{proposition}

\begin{proof}
With $A$ as in the proof of Lemma~\ref{lr:lem:posterior-law},
\eqref{lr:eq:population-density} gives
$\fpop(x)/\thick=(2\pi)^{-d/2}e^{-\|\nu\|^2/(2\tau^2)}A$.
The expansion for $A$ and $p_X\ge p_->0$ give \eqref{lr:eq:weak-density}.

Let $Z_p\sim\Phi_p$.  By \eqref{lr:eq:weighted-tv}, polynomial moments
of $V$ of any fixed degree differ from those of $Z_p$ by $o(1)$.
Thus $\mathbb EV=o(1)$ and $\operatorname{Cov}(V)=I_{T_p}+o(1)$
on $T_p$.  Rescaling and extending the covariance by zero on $N_p$
gives \eqref{lr:eq:weak-meanT} and \eqref{lr:eq:weak-TT}.

Put $Q_p(v)=\II_p(v,v)/2$.  We show that
$\mathbb E\|W-Q_p(V)\|^2=o(1)$.  On $\mathcal U_p$ the squared error is $R(V)$, where
$R(v)=\|\widetilde G_{\tau,p}(v)-Q_p(v)\|^2\le C\|v\|^4$.
By \eqref{lr:eq:weighted-tv} with $m=4$ and
\eqref{lr:eq:weighted-G-convergence} with $r=2$,
$\int R\,d\mu_{\tau,p,\eta}=\int R\,d\Phi_p+o(1)=o(1)$.
Outside $\mathcal U_p$ the squared error is at most $C\|U-p\|^4/\tau^4$,
so \eqref{audit:eq:chord-moments} with $a=r_2$ applies.
By Cauchy--Schwarz and the moment convergence above,
\begin{align*}
 \mathbb EW&=\mathbb E Q_p(Z_p)+o(1)=\tfrac12\Hh(p)+o(1),\\
 \operatorname{Cov}(V,W)&=\operatorname{Cov}\{Z_p,Q_p(Z_p)\}+o(1)=o(1).
\end{align*}
In the first line, the Gaussian expectation is half the trace of
$\II_p$ by \eqref{eq:mean-curvature-main}.  In the second, the
Gaussian covariance vanishes because $Q_p$ is even and $Z_p$ is
symmetric about zero.  Rescaling by $\tau^2$ and $\tau^3$ gives
\eqref{lr:eq:weak-meanN} and \eqref{lr:eq:weak-TN}, respectively.
Since $\mathbb E\|W\|^2=O(1)$, the normal covariance block is
$O(\tau^4)$ as in \eqref{lr:eq:weak-NN}.

For $\|\nu\|\le\kappa/4$, Jensen's inequality shows that the
moment bounds preceding Lemma~\ref{lr:lem:posterior-law} also hold
after centering.  The left side of \eqref{lr:eq:mixed-moment-scale} is
\[
 \tau^{r+2s}\mathbb E[\|V-\mathbb EV\|^r\|W-\mathbb EW\|^s].
\]
Cauchy--Schwarz and the bounds for the moments of orders $2r$ and
$2s$ give \eqref{lr:eq:mixed-moment-scale}.
\end{proof}

\begin{lemma}[{Directional derivatives of the posterior moments}]
\label{lr:lem:vertical-identities}
{For $x,u\in\mathbb R^D$, let $D_u$ denote differentiation
in $x$ along $u$.  With $U\sim\Pi_{\tau,x}$ and $m_\tau=m_\tau(x)$,}
\begin{align}
D_um_\tau(x)&=\tau^{-2}\Sigma_\tau(x)u,
\label{lr:eq:Dm}\\
D_u\Sigma_\tau(x)
&=\tau^{-2}\E_{\Pi_{\tau,x}}
\left[(U-m_\tau)(U-m_\tau)^\top
       \langle U-m_\tau,u\rangle\right].
\label{lr:eq:DSigma}
\end{align}
{At $x=p+\nu$, hold $p$, $P_T=P_{T_p}$ and $P_N=P_{N_p}$ fixed under $D_u$.  Uniformly over $p\in M$, $\nu\in N_p$ with
$\|\nu\|\le\kappa/4$ and unit $u\in N_p$, we have}
\begin{align}
\|D_u(P_T\Sigma_\tau P_T)\|&\le C\tau^2,
&\|D_u(P_T\Sigma_\tau P_N)\|&\le C\tau^3,
&\|D_u(P_N\Sigma_\tau P_N)\|&\le C\tau^4.
\label{lr:eq:vertical-block-bounds}
\end{align}
\end{lemma}

\begin{proof}
The Jacobian in the proof of Proposition~\ref{prop:posterior-main}
gives \eqref{lr:eq:Dm}.  By the quotient rule applied to
\eqref{eq:posterior-main},
\[
 D_u\Pi_{\tau,x}(dz)
 =\tau^{-2}\langle z-m_\tau(x),u\rangle\,\Pi_{\tau,x}(dz).
\]
Compactness of $M$ justifies differentiation under the integral.
In the covariance formula \eqref{eq:posterior-moments-main}, the two
terms from differentiating $m_\tau(x)$ vanish because
$\mathbb E(U-m_\tau)=0$.  Differentiating the measure therefore gives
\eqref{lr:eq:DSigma}.

For a unit normal $u$, $|\langle U-m_\tau,u\rangle|\le\|P_N(U-m_\tau)\|$.
For instance, \eqref{lr:eq:DSigma} and \eqref{lr:eq:mixed-moment-scale}
give
\[
 \|D_u(P_T\Sigma_\tau P_N)\|\le
 \tau^{-2}\mathbb E\!\left[\|P_T(U-m_\tau)\|\,
 \|P_N(U-m_\tau)\|^2\right]\le C\tau^3.
\]
The choices $(r,s)=(2,1)$ and $(0,3)$ in
\eqref{lr:eq:mixed-moment-scale} give the two diagonal bounds in
\eqref{lr:eq:vertical-block-bounds}.
\end{proof}

\section{Spectral geometry and the projected-gradient field}
\label{app:sec:spectral-geometry}
To solve the ridge equation on each normal fiber, we represent the
lower spectral subspace of the Hessian as a graph over $N_p$.
At $x=p+\nu$, $\nu\in N_p$, write the Hessian on $T_p\oplus N_p$ as
\[
\nabla^2\ellpop(x)=
\begin{pmatrix}B_\tau&E_\tau\\E_\tau^*&D_\tau\end{pmatrix}.
\]
{Here $E_\tau:N_p\to T_p$.  We use $D_\nu$ for differentiation
in $\nu$ with $p$ fixed.}

\begin{lemma}[{Graph of the lower spectral subspace}]
\label{lr:lem:block-graph}
{Let $H=\left(\begin{smallmatrix}B&E\\ E^*&D_0\end{smallmatrix}\right)$
be self-adjoint on an orthogonal sum $T\oplus N$ of finite-dimensional spaces.
Suppose $\lambda_{\min}(B)-\lambda_{\max}(D_0)\ge g>0$ and $\|E\|\le g/8$.
The subspace for the $\dim N$ smallest eigenvalues is the graph
$\{(Lv,v):v\in N\}$ of a unique linear map $L:N\to T$ satisfying}
\[
 {BL-LD_0+E-LE^*L=0,\qquad \|L\|\le 2\|E\|/g.}
\]
{If the blocks depend differentiably on a parameter, so does $L$.
Writing a dot for differentiation, we have, for an absolute constant $C$,}
\begin{equation}
{\|\dot L\|\le Cg^{-1}
\{(1+\|L\|^2)\|\dot E\|+\|L\|(\|\dot B\|+\|\dot D_0\|)\}.}
\label{lr:eq:block-derivative}
\end{equation}
{Let $P_L$ be the orthogonal projector onto this graph.
For $w=(w_T,w_N)\in T\oplus N$,}
\begin{equation}
P_NP_L(w_T,w_N)=({I_N}+L^*L)^{-1}(L^*w_T+w_N).
\label{lr:eq:projector-graph-formula}
\end{equation}
\end{lemma}

\begin{proof}
The graph is invariant under $H$ precisely when
$BL+E=L(E^*L+D_0)$.  To solve this equation, set
$\mathcal S(X)=BX-XD_0$.  Since
$\|e^{-tB}Ye^{tD_0}\|\le e^{-gt}\|Y\|$ for $t\ge0$, integration gives
\[
 \mathcal S^{-1}(Y)=\int_0^\infty e^{-tB}Ye^{tD_0}\,dt,
 \qquad \|\mathcal S^{-1}\|\le 1/g.
\]
Put $c=\|E\|$ and $R=2c/g\le1/4$.  The map $L\mapsto-\mathcal S^{-1}(E-LE^*L)$
sends the ball $\|L\|\le R$ into itself since $c(1+R^2)/g\le R$.
Its Lipschitz constant there is at most $2cR/g\le1/16$.
Its unique fixed point defines an invariant graph.

If $(Lv,v)$ is an eigenvector with eigenvalue $\lambda$, then
$(D_0+E^*L)v=\lambda v$.  Taking the inner product with $v$ gives
$\lambda\le\lambda_{\max}(D_0)+cR<\lambda_{\min}(B)$.
By the min--max principle on $T$, at most $\dim N$ eigenvalues of $H$
lie below $\lambda_{\min}(B)$.  The graph therefore coincides with the
lower spectral subspace and uniquely determines $L$.

The derivative of the graph equation in $L$ differs from $\mathcal S$
by an operator of norm at most $2cR\le g/16$, so its inverse has norm
at most $16/(15g)$.  By the implicit function theorem, $L$ is locally smooth in the blocks,
as the strict spectral separation persists.  Differentiating gives
\[
 \mathcal S(\dot L)-\dot L E^*L-LE^*\dot L
 =-\dot B L+L\dot D_0-\dot E+L\dot E^*L.
\]
The inverse bound gives \eqref{lr:eq:block-derivative}.  Finally,
$Jv=(Lv,v)$ gives $P_L=J(J^*J)^{-1}J^*$ with $J^*J=I_N+L^*L$,
which proves \eqref{lr:eq:projector-graph-formula}.
\end{proof}

\begin{proposition}[Eigenspace separation near the manifold]
\label{lr:prop:weak-spectral}
{Fix $\varrho>0$.  As $\tau\downarrow0$, uniformly over
$p\in M$ and $\nu\in N_p$ with $\|\nu\|\le\varrho\tau$,}
\begin{align}
B_\tau&=o(\tau^{-2}),
&E_\tau&=o(\tau^{-1}),
&D_\tau&=-\tau^{-2}{I_{N_p}}+O(1).
\label{lr:eq:weak-hessian-blocks}
\end{align}
For small $\tau$, the eigenvalue bounds in Proposition~\ref{prop:population-gap-main}
hold and the range of $\Pperp(x)$ is the graph of $L_\tau(p,\nu):N_p\to T_p$.
Uniformly on the same tube,
\begin{equation}
\|L_\tau\|=o(\tau),
\qquad \|D_{\nu}L_\tau\|=O(\tau){,}
\label{lr:eq:weak-L}
\end{equation}
\begin{equation}
\|\Pperp-P_{N_p}\|=o(\tau),
\qquad
\|D_\nu(\Pperp-P_{N_p})\|=O(\tau).
\label{lr:eq:weak-projector}
\end{equation}
\end{proposition}

\begin{proof}
Substituting \eqref{lr:eq:weak-TT}--\eqref{lr:eq:weak-NN} into
\eqref{eq:posterior-hessian-main} gives \eqref{lr:eq:weak-hessian-blocks}.
Thus $\tau^2\nabla^2\ellpop(x)=-P_{N_p}+o(1)$.
Weyl's inequality gives $\tau^2\lambda_d(x)=o(1)$ and
$\tau^2\lambda_{d+1}(x)=-1+o(1)$, proving
Proposition~\ref{prop:population-gap-main}.

By \eqref{lr:eq:weak-hessian-blocks}, we can take $g=1/(2\tau^2)$
in Lemma~\ref{lr:lem:block-graph} for small $\tau$.
Hence $\|L_\tau\|\le4\tau^2\|E_\tau\|=o(\tau)$.
For each unit $u\in N_p$, \eqref{eq:posterior-hessian-main} and
\eqref{lr:eq:vertical-block-bounds} give
\[
D_uB_\tau=O(\tau^{-2}),\qquad
D_uE_\tau=O(\tau^{-1}),\qquad D_uD_\tau=O(1).
\]
By \eqref{lr:eq:block-derivative},
$\|D_uL_\tau\|\le C\tau^2(\tau^{-1}+\|L_\tau\|\tau^{-2})=O(\tau)$.
In Lemma~\ref{lr:lem:block-graph}, $P_L=J(J^*J)^{-1}J^*$ equals
$P_{N_p}$ at $L=0$ and has bounded derivative nearby.
Thus \eqref{lr:eq:weak-L} gives \eqref{lr:eq:weak-projector}.
\end{proof}

Projecting $\mathcal G_\tau$ in \eqref{eq:scaled-fields-appendix}
onto $N_p$ gives
\begin{equation}
F_\tau(p,\nu)
=P_{N_p}\mathcal G_\tau(p+\nu)
=P_{N_p}\Pperp(p+\nu)\{m_\tau(p+\nu)-p-\nu\}.
\label{lr:eq:restoring-field}
\end{equation}

\begin{proposition}[Projected-gradient field on normal fibers]
\label{lr:prop:weak-restoring}
{Fix $\varrho>0$.  As $\tau\downarrow0$, uniformly over
$p\in M$ and $\nu\in N_p$ with $\|\nu\|\le\varrho\tau$,}
\begin{align}
F_\tau(p,\nu)
&=-\nu+\frac{\tau^2}{2}\Hh(p)+o(\tau^2),
\label{lr:eq:weak-F}\\
D_{\nu}F_\tau(p,\nu)&=-I_{N_p}+O(\tau^2).
\label{lr:eq:weak-DF}
\end{align}
{For small $\tau$, $p+\nu$ is a population ridge point if and only if
$F_\tau(p,\nu)=0$.}
\end{proposition}

\begin{proof}
On the graph in Proposition~\ref{lr:prop:weak-spectral},
$P_{N_p}(L_\tau v,v)=v$.  Hence $F_\tau=0$ if and only if
$\mathcal G_\tau=0$.  Proposition~\ref{prop:population-gap-main}
gives both eigenvalue conditions in \eqref{eq:ridge-main}.

Write $w=m_\tau(x)-x=(w_T,w_N)$, $L=L_\tau(p,\nu)$ and
$A=(I_{N_p}+L^*L)^{-1}$.  By \eqref{lr:eq:weak-meanT}--\eqref{lr:eq:weak-meanN},
\[
 w_T=o(\tau),\qquad
 w_N=-\nu+\frac{\tau^2}{2}\Hh(p)+o(\tau^2).
\]
By \eqref{lr:eq:weak-L}, $A-I_{N_p}=-AL^*L=o(\tau^2)$ and
$L^*w_T=o(\tau^2)$.  Since $w_N=O(\tau)$,
\eqref{lr:eq:projector-graph-formula} gives
$F_\tau=A(w_N+L^*w_T)=w_N+o(\tau^2)$, proving \eqref{lr:eq:weak-F}.

For unit $u\in N_p$, \eqref{lr:eq:Dm} and
\eqref{lr:eq:weak-TN}--\eqref{lr:eq:weak-NN} give
$D_uw_T=o(\tau)$ and $D_uw_N=-u+O(\tau^2)$.
By \eqref{lr:eq:weak-L}, $D_uL=O(\tau)$, so
$D_uA=-A\{(D_uL)^*L+L^*D_uL\}A=o(\tau^2)$.
Differentiating the exact formula for $F_\tau$ now yields
\[
 D_uF_\tau=(D_uA)(w_N+L^*w_T)
     +A\{D_uw_N+(D_uL)^*w_T+L^*D_uw_T\}
 =-u+O(\tau^2).
\]
This proves \eqref{lr:eq:weak-DF} uniformly over unit normal directions.
\end{proof}

\begin{proof}[Proof of Theorem~\ref{thm:population-main}]
Fix $\varrho>0$ and set $\Psi_{\tau,p}(\nu)=\nu+F_\tau(p,\nu)$.
On the closed disk $\{\nu\in N_p:\|\nu\|\le\varrho\tau\}$,
\eqref{lr:eq:weak-F}--\eqref{lr:eq:weak-DF} and boundedness of $\Hh$ give
$\|\Psi_{\tau,p}(\nu)\|\le C\tau^2$ and $\|D_\nu\Psi_{\tau,p}(\nu)\|\le C\tau^2$
uniformly in $p$ and $\nu$.  For small $\tau$, $C\tau^2<\min\{\varrho\tau,1\}$,
so $\Psi_{\tau,p}$ is a contraction of the disk into its interior.
Its unique fixed point $b_\tau(p)$ is the unique zero of $F_\tau(p,\cdot)$
in the disk.  For two fixed choices of $\varrho$, uniqueness on the
larger disk implies that the two sections agree.

For $\varrho\tau<\kappa$, \eqref{audit:eq:factored-distance}
gives $\pi_M(p+\nu)=p$ on every disk.  Proposition~\ref{lr:prop:weak-restoring} therefore
gives \eqref{eq:pop-graph-main}.  Substituting $\nu=b_\tau(p)$ into
\eqref{lr:eq:weak-F} gives the uniform expansion in \eqref{eq:weak-bias-main}.
Pairing $p$ with $p+b_\tau(p)$ gives
$d_{\mathrm H}(\Rpop,M)=\sup_p\|b_\tau(p)\|\le C\tau^2$.

The spectral gap ensures that $\Pperp$ is smooth in $x$.
In local $C^1$ normal frames, $F_\tau$ is $C^1$ and
$D_\nu F_\tau$ is invertible by \eqref{lr:eq:weak-DF}.  The implicit function theorem
and uniqueness give a $C^1$ section $b_\tau$.
At $(p,0)$ the map $(p,\nu)\mapsto p+\nu$ has invertible differential
$(v,w)\mapsto v+w$.  By compactness and the inverse function theorem,
the inverse $x\mapsto(\pi_M(x),x-\pi_M(x))$ is $C^1$ near $M$.
Thus $p\mapsto p+b_\tau(p)$ is a $C^1$ embedding with inverse $\pi_M$.
\end{proof}

\section[Uniform bounds for the KDE and its derivatives]{Uniform bounds for the KDE and its derivatives}
\label{app:sec:technical-concentration}
Section~\ref{sec:bandwidth} uses uniform bounds on the KDE and its
first three derivatives near $M$ to locate the empirical ridge.
Section~\ref{sec:selection} also uses a bound on the KDE throughout
$\mathbb R^D$ to exclude ridge points far from $M$.
Of the three lemmas below, only Lemma~\ref{audit:lem:common-event}
requires \eqref{eq:one-sided-main}.

\begin{lemma}[{Global bound and extrema of the expected KDE}]
\label{audit:lem:global-envelope}
{For all $x\in\mathbb R^D$,}
\begin{equation}
 \fpop(x)/\thick\le C\exp\{-\dist(x,M)^2/(4\tau^2)\}.
 \label{audit:eq:global-envelope}
\end{equation}
As $\tau\downarrow0$, the extrema of $\fpop/\thick$ on the graph
$\Rpop$ in \eqref{eq:pop-graph-main} satisfy
\[
 {\min_{x\in\Rpop}\frac{\fpop(x)}{\thick}=p_-+o(1),
 \qquad
 \max_{x\in\Rpop}\frac{\fpop(x)}{\thick}=p_++o(1).}
\]
{Over the entire space,
$\max_{x\in\mathbb R^D}\fpop(x)/\thick=p_++o(1)$.}
\end{lemma}

\begin{proof}
Let $s=\dist(x,M)$.  Since $\|x-X\|\ge s$, splitting the Gaussian
exponent in \eqref{lr:eq:population-density} into two equal parts gives
\[
 \frac{\fpop(x)}{\thick}
 \le (2\pi\tau^2)^{-d/2}e^{-s^2/(4\tau^2)}
     \mathbb E\exp\{-\|x-X\|^2/(4\tau^2)\}.
\]
The volume bound in the proof of Lemma~\ref{audit:lem:reach-domination}
and $p_X\le p_+$ give $\mathbb P(\|x-X\|\le r)\le Cr^d$ for all $x$
and $r>0$.  Summing over the annuli
$k\tau\le\|x-X\|<(k+1)\tau$ gives
\[
 \mathbb E\exp\{-\|x-X\|^2/(4\tau^2)\}
 \le C\tau^d\sum_{k=0}^\infty (k+1)^d e^{-k^2/4}\le C'\tau^d.
\]
This proves \eqref{audit:eq:global-envelope}.

By \eqref{eq:weak-bias-main}, $\sup_p\|b_\tau(p)\|=O(\tau^2)$.
Consequently \eqref{lr:eq:weak-density} gives, uniformly in $p\in M$,
\[
 \frac{\fpop(p+b_\tau(p))}{\thick}
 =e^{-\|b_\tau(p)\|^2/(2\tau^2)}p_X(p)\{1+o(1)\}
 =p_X(p)+o(1).
\]
Taking the minimum and maximum over $M$ gives the two assertions on
$\Rpop$.

Choose $\varrho$ so large that $Ce^{-\varrho^2/4}<p_+/2$ in
\eqref{audit:eq:global-envelope}.  Outside $\mathcal T_{\varrho\tau}(M)$,
$\fpop/\thick<p_+/2$.  For small $\tau$, the maximum of $\fpop/\thick$ on $\Rpop$
exceeds $p_+/2$.  By continuity, the global maximum is attained in
the compact tube, where \eqref{lr:eq:weak-density} gives the matching
upper bound $p_++o(1)$.
\end{proof}

\begin{lemma}[{Bounds for Gaussian kernel derivatives}]
\label{bw:lem:second-moment}
{For every multi-index $\beta$ with $j=|\beta|\le4$,
$\|h^jD^\beta K_h\|_\infty\le Ch^{-d}$ and}
\begin{equation}
 \sup_{x\in\bbR^D}
 \E\left|D^\beta K_h(x-Y)\right|^2
 \le
 C h^{-d-2j}\left(\frac h\tau\right)^q.
\label{bw:eq:second-moment}
\end{equation}
{The constant $C$ can be chosen independently of $h$ and $\sigma$.}
\end{lemma}

\begin{proof}
Differentiating the kernel in \eqref{eq:kde-main} gives
$h^jD^\beta K_h(v)=P_\beta(v/h)K_h(v)$ for a polynomial $P_\beta$.
Since both $|P_\beta(w)|$ and $|P_\beta(w)|^2$ are bounded after
multiplication by $e^{-\|w\|^2/2}$, we obtain the supremum bound and
\[
 |D^\beta K_h(v)|^2
 =h^{-2j}|P_\beta(v/h)|^2 K_h(v)^2
 \le C h^{-d-2j}K_h(v).
\]
Taking expectations at $v=x-Y$ gives
\[
 \E|D^\beta K_h(x-Y)|^2
 \le C h^{-d-2j}\fpop(x)
 \le C' h^{-d-2j}\thick,
\]
where the last inequality follows from \eqref{audit:eq:global-envelope}.
Since $\thick=(h/\tau)^q$, this proves \eqref{bw:eq:second-moment}.
\end{proof}

\begin{lemma}[{Uniform concentration of the KDE and its derivatives}]
\label{audit:lem:common-event}
Assume \eqref{eq:one-sided-main} and put $e_n=\delta_n+\delta_n^2$.
Let $B$ be a fixed ball containing a neighborhood of $M$.
For each $u>0$ there are constants $A_u,B_u>0$ such that,
for all sufficiently large $n$, the event $\mathcal E_n(u)$ defined
by the two inequalities below has probability at least $1-B_un^{-u}$.
\begin{align}
 \sup_{x\in\mathbb R^D}|\fhat(x)-\fpop(x)|&\le A_u\thick e_n,
 \label{audit:eq:event-global}\\
 \max_{0\le j\le3}\sup_{x\in B}
 h^j\|D^j\fhat(x)-D^j\fpop(x)\|&\le A_u\thick e_n.
 \label{audit:eq:event-bounded}
\end{align}
{The constants may depend on $(M,p_X)$, $B$, $r_0$ and $u$.
For any deterministic sequence $a_n>0$ tending to zero, the same
event controls the derivatives on $\mathcal T_{a_n}(M)$ for all large $n$.}
\end{lemma}

\begin{proof}
By \eqref{eq:one-sided-main}, $\thick\ge(1+r_0^{-2})^{-q/2}$,
so it suffices to bound both left sides by $C_ue_n$.
We first control the KDE outside a deterministic ball.

Take $R$ with $B\subset B(0,R)$ and $K_u=2\sqrt{u+1}$.  Since
$\mathbb E e^{\|Z_i\|^2/4}=2^{D/2}$, Markov's inequality and a union bound give
\[
 \mathbb P\{\max_{i\le n}\|Z_i\|>K_u\sqrt{\log n}\}
 \le 2^{D/2}n^{1-K_u^2/4}=2^{D/2}n^{-u}.
\]
On the complementary event, $\|Y_i\|\le R+K_u\sigma\sqrt{\log n}$.
For $\|x\|>R_n:=R+(K_u+4)\tau\sqrt{\log n}$, the distances to $M$
and to each $Y_i$ are at least $4\tau\sqrt{\log n}$.
Since $\tau\ge h$, \eqref{eq:kde-main} and \eqref{audit:eq:global-envelope}
give $\fhat(x)\le Ch^{-d}n^{-8}$ and $\fpop(x)\le C\thick n^{-4}$.
Both are $o(e_n)$ because $h^{-d}\le n$ and $e_n\ge n^{-1/2}$ eventually.

On $B(0,R_n)$, let $g_x(y)=h^jD^\beta K_h(x-y)$ for $j=|\beta|\le3$.
By Lemma~\ref{bw:lem:second-moment}, $\|g_x\|_\infty\le Ch^{-d}$ and
$\operatorname{Var}\{g_x(Y)\}\le Ch^{-d}$.
The uniform derivative bounds justify differentiation under the expectation,
so $S_\beta(x):=h^jD^\beta(\fhat-\fpop)(x)$ is the centered sample
average of $g_x(Y_i)$.  For fixed $x$ and $t>0$, Bernstein's inequality gives
\[
 \mathbb P\!\left\{|S_\beta(x)|>
 C\left(\sqrt{\frac{t}{nh^d}}+\frac{t}{nh^d}\right)\right\}
 \le 2e^{-t}.
\]
Cover $B(0,R_n)$ by a grid of mesh $\xi_n=h^{d+1}e_n$ with
$N_n\le C(1+R_n/\xi_n)^D$ points.  Since $R_n=O(\sqrt{\log n})$ and
$\xi_n^{-1}\le n^{3/2+1/d}$, we have $\log N_n=O(\log n)$.
With $t=u\log n+\log N_n$, the threshold is at most $C_ue_n$.
Since $2N_ne^{-t}=2n^{-u}$, a union bound over the grid and the
finitely many multi-indices with $|\beta|\le3$ gives failure
probability $O(n^{-u})$.

For any $x$ in the ball, choose a grid point $x'$ within $\xi_n$.
Lemma~\ref{bw:lem:second-moment} at order $j+1\le4$ gives
\[
 |S_\beta(x)-S_\beta(x')|
 \le2\|g_x-g_{x'}\|_\infty\le Ch^{-d-1}\xi_n=Ce_n.
\]
Since $D$ is fixed, the component bounds give the same order in
operator norm.  Combining the grid and tail bounds proves
\eqref{audit:eq:event-global}--\eqref{audit:eq:event-bounded}.
\end{proof}

\section[Population bounds on shrinking tubes]{Population bounds on shrinking tubes}
\label{app:sec:expanding-population}
In Theorem~\ref{thm:auto-main}, the relative cutoff $\gamma_n$ tends
to zero.  By \eqref{bw:eq:auto-outer}, the corresponding KDE superlevel
set lies in $\mathcal T_{C\tau L_n}(M)$ with probability tending to one.
Under \eqref{eq:auto-properties-main}, $\tau L_n\to0$ but $L_n\to\infty$.
Thus the tube shrinks to $M$ while its radius in units of $\tau$ diverges.
We extend the bounds on posterior moments and the projected gradient
in Appendices~\ref{app:posterior} and~\ref{app:sec:spectral-geometry}
to any tube whose radius tends to zero.

\begin{lemma}[{Posterior moments and the population ridge}]
\label{bw:lem:expanding-pop}
{Let $a_n>0$ be deterministic with $a_n\to0$.
As $n\to\infty$, uniformly over $p\in M$ and $\nu\in N_p$ with
$\|\nu\|\le a_n$, we have}
\begin{align}
 \frac{\fpop(p+\nu)}{\thick}
 &=p_X(p)\exp\{-\|\nu\|^2/(2\tau^2)\}\{1+o(1)\},
\label{bw:eq:exp-density}\\
 P_{T_p}\{m_\tau(p+\nu)-p\}&=o(\tau),
\label{bw:eq:exp-meanT}\\
 P_{N_p}\{m_\tau(p+\nu)-p\}
 &=\frac{\tau^2}{2}\Hh(p)+o(\tau^2){.}
\label{bw:eq:exp-meanN}
\end{align}
The covariance bounds \eqref{lr:eq:weak-TT}--\eqref{lr:eq:weak-NN},
the mixed moment bound \eqref{lr:eq:mixed-moment-scale} and the
normal derivative bounds \eqref{lr:eq:vertical-block-bounds} also hold
uniformly on this tube.  For all large $n$, at $x=p+\nu$,
\[
 \lambda_d(x)-\lambda_{d+1}(x)\ge c\tau^{-2},
 \qquad \lambda_{d+1}(x)\le -c\tau^{-2}.
\]
Uniformly on the same tube, the field $F_\tau$ in
\eqref{lr:eq:restoring-field} satisfies
\begin{align}
 F_\tau(p,\nu)&=-\nu+\frac{\tau^2}{2}\Hh(p)+o(\tau^2),
\label{bw:eq:exp-F}\\
 D_{\nu}F_\tau(p,\nu)&={-I_{N_p}+O(\tau^2).}
\label{bw:eq:exp-DF}
\end{align}
{For all sufficiently large $n$, each closed normal disk
of radius $a_n$ contains at most one population ridge point, and}
\[
 \ridge(\ell_{h,\sigma})\cap\mathcal T_{a_n}(M)
 =\mathcal R_\tau\cap\mathcal T_{a_n}(M)
 {=\{p+b_\tau(p):p\in M,\ \|b_\tau(p)\|\le a_n\}.}
\]
\end{lemma}

\begin{proof}
We extend the estimates at $p$ along the segment $x_t=p+t\nu$,
$0\le t\le1$.  For large $n$, $a_n\le\kappa/4$, so
\eqref{lr:eq:mixed-moment-scale} and \eqref{lr:eq:vertical-block-bounds}
hold along the entire segment.  Keep $T=T_p$ and $N=N_p$ fixed.
For $S,S'\in\{T,N\}$, write
$\Sigma_{SS'}(t)=P_S\Sigma_\tau(x_t)P_{S'}$.  Integrating
\eqref{lr:eq:vertical-block-bounds} gives
\begin{align*}
 \|\Sigma_{TT}(t)-\Sigma_{TT}(0)\|&\le Ca_n\tau^2,\\
 \|\Sigma_{TN}(t)-\Sigma_{TN}(0)\|&\le Ca_n\tau^3,\\
 \|\Sigma_{NN}(t)-\Sigma_{NN}(0)\|&\le Ca_n\tau^4.
\end{align*}
Since $a_n\to0$, these differences are $o(\tau^2)$, $o(\tau^3)$ and
$o(\tau^4)$, respectively.  Hence the covariance bounds
\eqref{lr:eq:weak-TT}--\eqref{lr:eq:weak-NN} at $t=0$ extend to the
entire segment.

Write $m_T(t)=P_T\{m_\tau(x_t)-p\}$ and
$m_N(t)=P_N\{m_\tau(x_t)-p\}$.  By \eqref{lr:eq:Dm},
\[
 m_T'(t)=\tau^{-2}\Sigma_{TN}(t)\nu,\qquad
 m_N'(t)=\tau^{-2}\Sigma_{NN}(t)\nu.
\]
Thus $\|m_T'(t)\|=o(a_n\tau)$ and $\|m_N'(t)\|\le Ca_n\tau^2$.
Integrating from $0$ to $1$ and using
\eqref{lr:eq:weak-meanT}--\eqref{lr:eq:weak-meanN} at $p$ proves
\eqref{bw:eq:exp-meanT}--\eqref{bw:eq:exp-meanN}.

The expected KDE can be exponentially small when $\|\nu\|/\tau$
is large.  To obtain a relative error bound, we integrate the
logarithmic derivative in \eqref{eq:posterior-gradient-main}.
Since $\nu\in N$,
\[
 \log\frac{\fpop(p+\nu)}{\fpop(p)}
 =-\frac{\|\nu\|^2}{2\tau^2}
 +\frac{1}{\tau^2}\int_0^1\langle m_N(t),\nu\rangle\,dt.
\]
Since $\sup_t\|m_N(t)\|\le C\tau^2$, the second term on the right
has absolute value at most $C\|\nu\|\le Ca_n$.  Exponentiating gives
a multiplicative factor $1+O(a_n)$.  Applying \eqref{lr:eq:weak-density}
at $p$ now yields \eqref{bw:eq:exp-density}.

Substituting the covariance bounds into \eqref{eq:posterior-hessian-main}
gives $\tau^2\nabla^2\ellpop(x)=-P_N+o(1)$ uniformly on
$\mathcal T_{a_n}(M)$.  Weyl's inequality gives the stated eigenvalue
bounds.  Since \eqref{lr:eq:vertical-block-bounds} also holds on this
tube, the proof of Proposition~\ref{lr:prop:weak-spectral} gives
\eqref{lr:eq:weak-hessian-blocks}--\eqref{lr:eq:weak-projector}.

As in the proof of Proposition~\ref{lr:prop:weak-restoring}, write
\[
 w_T=m_T(1),\qquad w_N=m_N(1)-\nu,\qquad
 L=L_\tau(p,\nu),\qquad A=(I_N+L^*L)^{-1}.
\]
Now $w_T=o(\tau)$ and $\|w_N\|\le a_n+C\tau^2$ by
\eqref{bw:eq:exp-meanT}--\eqref{bw:eq:exp-meanN}.
Even when $\|w_N\|/\tau$ is large, $\|A-I_N\|\le\|L\|^2=o(\tau^2)$
by \eqref{lr:eq:weak-L}.  Thus \eqref{lr:eq:projector-graph-formula} gives
\[
 F_\tau=A(w_N+L^*w_T),\qquad
 \|F_\tau-w_N\|\le \|L\|^2\|w_N\|+\|L\|\|w_T\|=o(\tau^2).
\]
This proves \eqref{bw:eq:exp-F}.  For a unit vector $u\in N$,
\eqref{lr:eq:Dm} gives $D_uw_T=o(\tau)$ and
$D_uw_N=-u+O(\tau^2)$.  Since $D_uL=O(\tau)$ by \eqref{lr:eq:weak-L},
$D_uA=-A\{(D_uL)^*L+L^*D_uL\}A=o(\tau^2)$.  In the identity
\[
 D_uF_\tau=(D_uA)(w_N+L^*w_T)
    +A\{D_uw_N+(D_uL)^*w_T+L^*D_uw_T\},
\]
the first term is $o(\tau^2)$ since $\|w_N\|=o(1)$.
The second is $-u+O(\tau^2)$, proving \eqref{bw:eq:exp-DF}.

Finally, for any fixed $C_0>0$ and all large $n$,
\eqref{bw:eq:exp-F} gives
\[
 \|F_\tau(p,\nu)\|\ge \|\nu\|-C\tau^2\ge\tfrac12\|\nu\|,
 \qquad C_0\tau\le\|\nu\|\le a_n.
\]
Appendix~\ref{app:relative-proof} uses this bound to rule out additional
empirical ridge points above the cutoff.  Since $F_\tau$ vanishes at
population ridge points, taking $C_0=1$ places all such points in
$\mathcal T_{a_n}(M)$ within distance $\tau$ of $M$.
By Theorem~\ref{thm:population-main}, the only possible point in the
disk at $p$ is $p+b_\tau(p)$, which belongs to the disk exactly when
$\|b_\tau(p)\|\le a_n$.
\end{proof}

\section[Empirical ridge recovery near the manifold]{Empirical ridge recovery near the manifold}
\label{app:empirical-proof}
We prove Theorem~\ref{thm:empirical-graph-main} by comparing the
scaled projected gradients in \eqref{eq:scaled-fields-appendix}.
A bound on their difference controls how far the ridge moves on each
normal disk.  A bound on the derivative of this difference ensures that
the map used in the proof of Theorem~\ref{thm:population-main} remains
a contraction when we replace $\ellpop$ by $\ellhat$.

Assume \eqref{eq:one-sided-main} and fix $\varrho>0$ and $u>0$.
Write $e_n=\delta_n+\delta_n^2$.  Then $\tau\asymp h$, $\thick\asymp1$
and $e_n\to0$.  On $\mathcal T=\mathcal T_{\varrho\tau}(M)$, write
$x=p+\nu$ in tubular coordinates.  We use $D$ for the ambient
derivative and $D_\nu$ for the derivative in $N_p$ with $p$ fixed.

\begin{lemma}[{Perturbation of the projected gradient}]
\label{bw:lem:field-perturbation}
On the event $\mathcal E_n(u)$ of Lemma~\ref{audit:lem:common-event},
for all sufficiently large $n$ and all $x\in\mathcal T$,
\[
 {
 \lambda_d^{\ellhat}(x)-\lambda_{d+1}^{\ellhat}(x)\ge c\tau^{-2},
 \qquad \lambda_{d+1}^{\ellhat}(x)\le -c\tau^{-2}}
\]
{for some $c>0$.  Moreover,}
\begin{align}
\sup_{x\in\mathcal T_{\varrho\tau}(M)}
  \|\widehat{\mathcal G}_{h,\tau}(x)-\mathcal G_\tau(x)\|
 &\le C_{u,\varrho}h e_n,\label{bw:eq:fixed-field-value}\\
\sup_{x\in\mathcal T_{\varrho\tau}(M)}
  \|D(\widehat{\mathcal G}_{h,\tau}-\mathcal G_\tau)(x)\|
 &\le C_{u,\varrho} e_n.\label{bw:eq:fixed-field-derivative}
\end{align}
For the projections $F_\tau$ and $\widehat F_n$ onto $N_p$ defined in
Appendix~\ref{lr:sec:model-tiers}, it follows that
\begin{equation}
\sup_{{\substack{p\in M,\,\nu\in N_p\\\|\nu\|\le\varrho\tau}}}
 \left(\|\widehat F_n-F_\tau\|/h
       +\|D_\nu\widehat F_n-D_\nu F_\tau\|\right)
 \le C_{u,\varrho}e_n.
\label{bw:eq:fixed-fiber-perturbation}
\end{equation}
\end{lemma}

\begin{proof}
Write $f=\fpop$ and $\widehat f=\fhat$.  Since $\thick\asymp1$,
\eqref{lr:eq:weak-density} gives $c\le f\le C$ on $\mathcal T$.
For $1\le j\le3$, differentiating the
Gaussian in \eqref{lr:eq:population-density} gives, for $U\sim\Pi_{\tau,x}$,
\[
 \frac{\tau^j\|D^jf(x)\|}{f(x)}
 \le C_j\left(1+
 \mathbb E_{\Pi_{\tau,x}}\left\|\frac{U-x}{\tau}\right\|^j\right)
 \le C_{j,\varrho}.
\]
Indeed, each scaled derivative of the Gaussian is the Gaussian times
a polynomial of degree $j$ in $(U-x)/\tau$, and the last bound follows
from \eqref{audit:eq:chord-moments} and $\|x-p\|\le\varrho\tau$.

On $\mathcal E_n(u)$, \eqref{audit:eq:event-bounded} gives
$\sup_{\mathcal T}h^j\|D^j\widehat f-D^jf\|\le C_u e_n$ for
$0\le j\le3$.  In particular, $\widehat f\ge c/2$ for large $n$.
By the chain rule, $h^jD^j\log f$ is a smooth function of
$(f,hDf,\ldots,h^jD^jf)$ for $f>0$.  Since $h\le\tau$, these
tuples for $f$ and $\widehat f$ lie in a fixed compact convex set
with first coordinate at least $c/2$.  Thus $h^j\|D^j\ellpop\|\le C$ and the mean value
theorem gives
\begin{equation}
 \sup_{x\in\mathcal T_{\varrho\tau}(M)}
 h^j\|D^j\ellhat(x)-D^j\ellpop(x)\|
 \le C_{u,\varrho}e_n,\qquad j=1,2,3.
 \label{bw:eq:fixed-log-jet}
\end{equation}

Put $\mathsf A(x)=\tau^2\nabla^2\ellpop(x)$ and
$\widehat{\mathsf A}(x)=\tau^2\nabla^2\ellhat(x)$.
From \eqref{bw:eq:fixed-log-jet} and $\tau\asymp h$,
\[
 \|\widehat{\mathsf A}-\mathsf A\|\le C e_n,\quad
 \|D(\widehat{\mathsf A}-\mathsf A)\|\le Ch^{-1}e_n,\quad
 \|D\mathsf A\|\le Ch^{-1}.
\]
By \eqref{lr:eq:weak-hessian-blocks},
$\mathsf A(p+\nu)=-P_{N_p}+o(1)$ uniformly on $\mathcal T$.
Weyl's inequality therefore places the $d$ largest eigenvalues of
both matrices within $o(1)$ of $0$ and the $q$ smallest within $o(1)$
of $-1$.  This proves the two eigenvalue bounds and allows us to use
the same positively oriented circle $\Gamma=\{z:|z+1|=1/3\}$ for
both projectors.

Write $R=(zI-\mathsf A)^{-1}$ and
$\widehat R=(zI-\widehat{\mathsf A})^{-1}$.  Both are uniformly bounded
on $\Gamma$, so the resolvent identity gives
$\widehat R-R=\widehat R(\widehat{\mathsf A}-\mathsf A)R=O(e_n)$.
For a unit vector $v$, denote differentiation in direction $v$ by a dot.
By the spectral decomposition and differentiation under the integral,
\[
 {
 \Pperp=\frac{1}{2\pi i}\oint_\Gamma R\,dz,\qquad
 \dot P_\perp^\tau=\frac{1}{2\pi i}\oint_\Gamma R\dot{\mathsf A}R\,dz.}
\]
{The same formulas hold for $\Phat$ with $\widehat R$
and $\widehat{\mathsf A}$.  The difference of the derivative
integrands is
\[
 \widehat R(\dot{\widehat{\mathsf A}}-\dot{\mathsf A})\widehat R
 +(\widehat R-R)\dot{\mathsf A}\widehat R
 +R\dot{\mathsf A}(\widehat R-R).
\]
Each term is $O(h^{-1}e_n)$ uniformly in $v$, $x$ and $z\in\Gamma$.
Consequently,}
\begin{equation}
 \|\Phat-\Pperp\|\le C e_n,
 \quad \|D\Phat-D\Pperp\|\le Ch^{-1}e_n,
 \quad\|D\Phat\|+\|D\Pperp\|\le Ch^{-1}.
 \label{bw:eq:fixed-projector-perturbation}
\end{equation}

Finally, by \eqref{eq:scaled-fields-appendix},
\[
 \widehat{\mathcal G}_{h,\tau}-\mathcal G_\tau
 =\tau^2(\Phat-\Pperp)\nabla\ellpop
  +\tau^2\Phat\nabla(\ellhat-\ellpop).
\]
Since $\|\nabla\ellpop\|\le C/h$ and $\|\nabla^2\ellpop\|\le C/h^2$,
\eqref{bw:eq:fixed-log-jet} and \eqref{bw:eq:fixed-projector-perturbation}
bound each term by $C\tau^2 e_n/h$.  By the product rule, the same
estimates bound the derivative of each term by $C\tau^2 e_n/h^2$.
This proves \eqref{bw:eq:fixed-field-value}--\eqref{bw:eq:fixed-field-derivative}.
Since $P_{N_p}$ is fixed as $\nu$ varies, projecting onto $N_p$ and
restricting the derivative to $N_p$ gives \eqref{bw:eq:fixed-fiber-perturbation}.
\end{proof}

\begin{proof}[Proof of Theorem~\ref{thm:empirical-graph-main}]
For all sufficiently large $n$, take $\mathcal E_n=\mathcal E_n(u)$
in Lemma~\ref{audit:lem:common-event}, so that
$\mathbb P(\mathcal E_n)\ge1-B_un^{-u}$.  Work on $\mathcal E_n$.

First we show that $x=p+\nu\in\mathcal T$ is an empirical ridge point
if and only if $\widehat F_n(p,\nu)=0$.  The eigenvalue conditions
in \eqref{eq:ridge-main} hold by Lemma~\ref{bw:lem:field-perturbation}.
By \eqref{lr:eq:weak-projector} and \eqref{bw:eq:fixed-projector-perturbation},
$\|\Phat(x)-P_{N_p}\|\le Ce_n+o(\tau)<1$.
If $w$ lies in the range of $\Phat(x)$ and $P_{N_p}w=0$, then
$\|w\|\le\|\Phat(x)-P_{N_p}\|\|w\|$, so $w=0$.
Applying this to $w=\Ghat(x)$ proves the equivalence.

For each $p\in M$, set $\Psi_{n,p}(\nu)=\nu+\widehat F_n(p,\nu)$
on the closed disk $\{\nu\in N_p:\|\nu\|\le\varrho\tau\}$.
By Proposition~\ref{lr:prop:weak-restoring} and
\eqref{bw:eq:fixed-fiber-perturbation}, uniformly over these disks,
\begin{equation}
 {
 \|\Psi_{n,p}(\nu)\|\le C(\tau^2+he_n)=o(\tau),\qquad
 \|D_\nu\Psi_{n,p}(\nu)\|\le C(\tau^2+e_n)=:\eta_n\to0.}
 \label{bw:eq:empirical-fiber-contraction}
\end{equation}
For large $n$, $\Psi_{n,p}$ maps the disk into its interior and has
Lipschitz constant at most $1/2$.  Its unique fixed point $\bhat(p)$
is the unique zero of $\widehat F_n(p,\cdot)$ in the disk.
Since $\varrho\tau<\kappa$, every point of $\mathcal T$ has unique
normal coordinates, proving \eqref{eq:empirical-graph-main}.
The eigengap makes $\Phat$ smooth near each ridge point, so
$\widehat F_n$ is $C^1$ in local $C^1$ normal frames.
By \eqref{bw:eq:empirical-fiber-contraction},
$D_\nu\widehat F_n=D_\nu\Psi_{n,p}-I_{N_p}$ is invertible.
The implicit function theorem and uniqueness give a $C^1$ section $\bhat$.

The population fixed point $b_\tau(p)$ lies in the same disk.
Since $F_\tau(p,b_\tau(p))=0$, the contraction bound gives
\[
 (1-\eta_n)\|\bhat(p)-b_\tau(p)\|
 \le \|\Psi_{n,p}(b_\tau(p))-b_\tau(p)\|
 =\|\widehat F_n(p,b_\tau(p))-F_\tau(p,b_\tau(p))\|.
\]
By \eqref{bw:eq:fixed-fiber-perturbation} and $\eta_n\le1/2$,
$\sup_p\|\bhat(p)-b_\tau(p)\|\le2Che_n$.
Pairing $p+\bhat(p)$ with $p$ and using \eqref{eq:weak-bias-main} gives
\[
 d_{\mathrm H}(\Rhat,M)
 \le \sup_p\|\bhat(p)\|\le C(\tau^2+he_n).
\]
Since $e_n=O(\delta_n)$ and $\mathbb P(\mathcal E_n)\to1$, this proves
\eqref{eq:section-rate-main} and \eqref{eq:one-sided-rate-main}.

It remains to check measurability of both errors.
The event $\mathcal E_n$ is Borel since the suprema in
\eqref{audit:eq:event-global}--\eqref{audit:eq:event-bounded} can be
taken over fixed countable dense sets.  For each $p$, iterating
$\Psi_{n,p}$ from $0$ on $\mathcal E_n$ gives measurable functions of
the sample, by continuity of the KDE derivatives and of the projector
where the gap is positive.  Their limit is $\bhat(p)$.
Setting $\bhat=b_\tau$ on $\mathcal E_n^c$ gives a continuous section
for every sample, so the supremum in \eqref{eq:section-rate-main}
can be taken over a countable dense subset of $M$.

For \eqref{eq:one-sided-rate-main} we use the actual ridge intersection
$\Rhat$ on every sample.  For $k\ge1$, let $C_k$ consist of the points
in $\mathcal T$ satisfying \eqref{eq:ridge-main} for $g=\ellhat$ with
the two strict inequalities replaced by
$\lambda_d^g-\lambda_{d+1}^g\ge1/k$ and $\lambda_{d+1}^g\le-1/k$.
Then $\Rhat=\bigcup_{k\ge1}C_k$.  Each $C_k$ has a closed graph in the
sample and location, since the projector is continuous under this gap
condition.  For any compact $K$, the event $C_k\cap K\ne\varnothing$
is therefore closed.  Exhausting open sets by compact sets shows that
$\{\Rhat\cap O\ne\varnothing\}$ is Borel for every open $O$.
For $\Rhat\ne\varnothing$, the event $d(\Rhat\mid M)>r$ corresponds
to $O=\{x:\dist(x,M)>r\}$, and $\dist(p,\Rhat)<r$ corresponds to
$O=B(p,r)$ for $r>0$.  The supremum of $\dist(p,\Rhat)$ over a
countable dense subset of $M$ equals $d(M\mid\Rhat)$.
Thus both directed distances are measurable when $\Rhat\ne\varnothing$.
The loss is $+\infty$ on the measurable event $\Rhat=\varnothing$.
\end{proof}

\section[Proofs for fixed-mass selection]{Proofs for fixed-mass selection}
\label{lr:sec:fixed-hdr}
For both the population and empirical ridges, we compare the
fixed-mass cutoff with the minimum KDE value on the ridge
after dividing both by $\thick$.  For $S_r$ in \eqref{eq:Sa-main}, write
\begin{equation}
 F_r(t)=\mathbb P(S_r\le t),\qquad
 \vartheta_r(\alpha)=\inf\{t:F_r(t)\ge\alpha\}.
 \label{eq:limiting-quantile-appendix}
\end{equation}
{Let $F_n$ denote the distribution function of
$\fpop(Y)/\thick$.}

\begin{proof}[{Proof of Proposition~\ref{prop:fixed-mass-boundary-main}}]
Take independent $X\sim P_X$ and $Z\sim N(0,I_D)$ and set
$Y=X+\sigma Z$ using the same pair for all $n$.
By the proof of Theorem~\ref{thm:population-main}, $\pi_M$ is $C^1$
near $M$.  Its derivative at $X$ is the identity on $T_X$ and zero
on $N_X$.  Thus, almost surely as $\sigma\to0$,
\[
 \pi_M(Y)=X+\sigma P_{T_X}Z+o(\sigma),
 \qquad
 Y-\pi_M(Y)=\sigma P_{N_X}Z+o(\sigma).
\]
On $\{\|Z\|\le m\}$, $\dist(Y,M)\le\sigma\|Z\|\le m\tau$, so
\eqref{lr:eq:weak-density} applies for each fixed $m$.  Since
$\|Z\|<\infty$ almost surely, $\pi_M(Y)\to X$ and
$\sigma^2/\tau^2\to1/(1+r^2)$, continuity of $p_X$ gives
\begin{equation}
 {
 \frac{\fpop(Y)}{\thick}
 \longrightarrow p_X(X)\exp\!\left\{-\frac{\|P_{N_X}Z\|^2}{2(1+r^2)}\right\}
 =S_r \quad\text{almost surely under this coupling}.}
 \label{lr:eq:score-law}
\end{equation}
Given $X$, $W=\|P_{N_X}Z\|^2$ has the $\chi_q^2$ law, so $W$ is
independent of $X$.  On the population ridge,
$\sup_p\|b_\tau(p)\|=O(\tau^2)$ by \eqref{eq:weak-bias-main}.
Thus \eqref{lr:eq:weak-density} gives, uniformly in $p\in M$,
\begin{equation}
 \frac{\fpop(p+b_\tau(p))}{\thick}=p_X(p)+o(1),
 \qquad
 \inf_{x\in\Rpop}\frac{\fpop(x)}{\thick}=p_-+o(1).
 \label{lr:eq:graph-density-value}
\end{equation}

Since $W$ has a positive density on $(0,\infty)$, the conditional
law of $S_r$ given $X$ has a positive density on $(0,p_X(X))$ and
no atoms.  Hence $F_r$ is continuous.  If $0<s<t<p_+$, then $\mathbb P\{p_X(X)>t\}>0$
by continuity and positivity of $p_X$.  On this event,
$\mathbb P(s<S_r<t\mid X)>0$, so $F_r$ is strictly increasing on
$(0,p_+)$.

Fix $0<\alpha<1$.  For all sufficiently small $\varepsilon>0$,
$t_\pm=\vartheta_r(\alpha)\pm\varepsilon$ satisfy
$F_r(t_-)<\alpha<F_r(t_+)$.  By \eqref{lr:eq:score-law},
$F_n(t_\pm)\to F_r(t_\pm)$, so $F_n(t_-)<\alpha<F_n(t_+)$
for large $n$.  Thus $c_{h,\sigma,\alpha}/\thick$ lies
between $t_-$ and $t_+$, proving
\begin{equation}
 \frac{c_{h,\sigma,\alpha}}{\omega_{h,\sigma}}
 \longrightarrow\vartheta_r(\alpha).
 \label{eq:normalized-population-quantile}
\end{equation}
Finally, $F_r(p_-)=\mathbb P(S_r<p_-)=\alpha_*(r)$, which gives
$\vartheta_r(\alpha)<p_-$ if and only if $\alpha<\alpha_*(r)$.
Conditioning on $X$ and using
$\{S_r<p_-\}=\{W>2(1+r^2)\log(p_X(X)/p_-)\}$ gives
\eqref{eq:alpha-star-main}.
\end{proof}

\begin{proof}[Proof of Theorem~\ref{thm:fixed-hdr-main}]
Fix $0<\alpha<1$.  To handle the dependence among the values
$\fhat(Y_i)$, first consider the independent values $\fpop(Y_i)$.
Let $\widetilde c_{n,\alpha}$ be their order statistic of rank
$k_{n,\alpha}$ and let $G_n$ be the empirical distribution function
of $\fpop(Y_i)/\thick$, $1\le i\le n$.
Since $k_{n,\alpha}=\lfloor n\alpha\rfloor+1$, we have, even with ties,
\[
 \widetilde c_{n,\alpha}/\thick\le t
 \quad\Longleftrightarrow\quad
 G_n(t)>\alpha.
\]
These normalized values have common distribution function $F_n$.
The Dvoretzky--Kiefer--Wolfowitz inequality gives
$\sup_t|G_n(t)-F_n(t)|=\OP(n^{-1/2})$.
For $t_\pm$ as in the proof of Proposition~\ref{prop:fixed-mass-boundary-main},
$G_n(t_-)<\alpha<G_n(t_+)$ with probability tending to one.
Hence $\widetilde c_{n,\alpha}/\thick$ converges in probability to
$\vartheta_r(\alpha)$.

Replacing $\fpop(Y_i)$ by $\fhat(Y_i)$ changes each value by at
most $\sup_x|\fhat(x)-\fpop(x)|$.  Each order statistic changes by
at most the same amount, since it is nondecreasing in each entry
and shifts by a constant when that constant is added to every
entry.  This proves \eqref{eq:quantile-perturb-main}.  By
\eqref{audit:eq:event-global},
\[
 \frac{|\widehat c_{h,\alpha}-\widetilde c_{n,\alpha}|}{\thick}
 =\oP(1),\qquad
 \frac{\widehat c_{h,\alpha}}{\thick}
 \xrightarrow{\mathbb P}\vartheta_r(\alpha).
\]

Next, \eqref{eq:weak-bias-main} and \eqref{eq:section-rate-main} give
$\sup_p\|\bhat(p)\|=O(\tau^2)+\OP(h\delta_n)=\oP(\tau)$.
Thus the exponential factor in \eqref{lr:eq:weak-density} tends
to one uniformly in probability on the empirical graph.  Using
\eqref{audit:eq:event-global} once more gives
\[
 \sup_{p\in M}\left|
 \frac{\fhat(p+\bhat(p))}{\thick}-p_X(p)\right|=\oP(1).
\]
The minimum of the normalized KDE on the graph therefore converges
in probability to $p_-$.  Comparing this limit with $\vartheta_r(\alpha)$
as in Proposition~\ref{prop:fixed-mass-boundary-main}, we see that,
with probability tending to one, the rule retains the entire graph if
$\alpha<\alpha_*(r)$ and excludes part of it if $\alpha>\alpha_*(r)$.
If $\alpha=\alpha_*(r)<1$, both limits equal $p_-$, so this
comparison is inconclusive.

For $\alpha<\alpha_*(r)$, it remains to exclude all other empirical
ridge points.  With $C$ as in \eqref{audit:eq:global-envelope},
choose $C_\alpha>1$ so that $C\exp(-C_\alpha^2/4)<\vartheta_r(\alpha)/4$.
This is possible since $\vartheta_r(\alpha)>0$.
By \eqref{audit:eq:global-envelope}, \eqref{audit:eq:event-global}
and convergence of the normalized cutoff, with probability tending to one,
\[
 \sup_{x\notin\mathcal T_{C_\alpha\tau}(M)}
 \frac{\fhat(x)}{\thick}
 <\frac{\vartheta_r(\alpha)}{2}
 <\frac{\widehat c_{h,\alpha}}{\thick}.
\]
Consequently, $\widehat{\mathcal H}_{h,\alpha}\subseteq
\mathcal T_{C_\alpha\tau}(M)$ on this event.  Apply
Theorem~\ref{thm:empirical-graph-main} with $\varrho=1$ and
$\varrho=C_\alpha$.  Uniqueness on the larger normal disks implies
that the two graphs coincide.  Thus with probability tending to one,
\[
 \Rhat\subseteq\widehat M_\alpha^{{\mathrm F}}
 \subseteq\ridge(\ellhat)\cap\mathcal T_{C_\alpha\tau}(M)=\Rhat.
\]
The rate in \eqref{eq:HDR-rate-main} follows from
\eqref{eq:one-sided-rate-main}.
\end{proof}

\paragraph{Measurability of the fixed-mass estimator.}
For fixed $n\ge2$, $h>0$ and $0<\alpha<1$, the cutoff
$\widehat c_{h,\alpha}$ is continuous in the sample as an order
statistic of continuous functions.  Since $\fhat(Y_i)\ge K_h(0)/n$
for each $i$, every $x\in\widehat{\mathcal H}_{h,\alpha}$ satisfies
$\max_i K_h(x-Y_i)\ge\fhat(x)\ge\widehat c_{h,\alpha}\ge K_h(0)/n$.
Hence
\[
 \widehat{\mathcal H}_{h,\alpha}\subseteq
 \bigcup_{i=1}^n\overline B(Y_i,h\sqrt{2\log n}).
\]
In the definition of $C_k$ in Appendix~\ref{app:empirical-proof},
replace $x\in\mathcal T$ by $\fhat(x)\ge\widehat c_{h,\alpha}$.
This condition is closed in the sample and $x$, so $C_k$ still
has a closed graph.  As before, the event that
$\widehat M_\alpha^{{\mathrm F}}=\bigcup_{k\ge1} C_k$ meets a given open set is
measurable.  When nonempty, $\widehat M_\alpha^{{\mathrm F}}$ has a measurable
compact closure with the same Hausdorff loss.  Thus the loss is
measurable, with value $+\infty$ when $\widehat M_\alpha^{{\mathrm F}}=\varnothing$.

{Exact set equality is also measurable.  In the joint space of the
sample and $x$, the two strict inequalities in \eqref{eq:ridge-main}
define an open set.  The projected gradient is continuous there,
so its zero set is relatively closed.  Since every open set in a
Euclidean space is a countable union of closed sets, the ridge condition and
its complement are each countable unions of closed sets.  The same
holds for membership in the closed tube or in a superlevel set with
a continuous cutoff, and for their complements.

If the selected set differs from $\Rhat$, some point belongs to
exactly one of the two sets.  By the preceding observations, such
pairs of samples and points form a countable union of closed sets.
Intersect each with $\|x\|\le k$ and project onto the sample space.
The projections are closed by compactness of the ball.  Taking the
union over these sets and integers $k\ge1$ proves the claim.
On $\mathcal E_n$, $\Rhat$ already equals the graph in
Theorem~\ref{thm:empirical-graph-main}.  On $\mathcal E_n^c$, the
prescribed section is $b_\tau$, so the same argument applies to
equality with its fixed compact graph.}

\section[Limitations of fixed-mass selection]{Limitations of fixed-mass selection}
We examine how the critical quantile level $\alpha_*(r)$ in
\eqref{eq:alpha-star-main} depends on the sampling density and on
the bandwidth-to-noise ratio.  We first fix $r$ and vary the density.

\begin{lemma}[{No universal choice of $\alpha$}]
\label{bw:lem:fixed-mass-no-universal}
Fix $r\in(0,\infty)$ and a manifold $M$ as in
Section~\ref{subsec:standing-model}.  Let $\alpha_*(r;p)$ denote the
critical level in \eqref{eq:alpha-star-main} for sampling density $p$ on $M$.  Then
\[
 \inf_{\substack{p\in C^0(M),\ p>0\\\int_M p\,d\VolM=1}}
 \alpha_*(r;p)=0.
\]
\end{lemma}

\begin{proof}
Fix $x_0\in M$.  For $\varepsilon>0$, let
\[
 p_\varepsilon(x)=
 \frac{\varepsilon+\|x-x_0\|^2}
 {\int_M(\varepsilon+\|z-x_0\|^2)\,d\VolM(z)}.
\]
The denominator has a positive limit as $\varepsilon\downarrow0$,
so the densities are uniformly bounded for small $\varepsilon$.
For every $x\ne x_0$,
\[
 \frac{p_\varepsilon(x)}{\min_M p_\varepsilon}
 =1+\frac{\|x-x_0\|^2}{\varepsilon}\longrightarrow\infty.
\]
By \eqref{eq:alpha-star-main},
\[
 \alpha_*(r;p_\varepsilon)
 =\int_M p_\varepsilon(x)\,\overline F_{\chi_q^2}\!\left\{
 2(1+r^2)\log\frac{p_\varepsilon(x)}{\min_M p_\varepsilon}\right\}
 \,d\VolM(x).
\]
The integrand is uniformly bounded and tends to zero for $x\ne x_0$.
Since $\VolM(\{x_0\})=0$, dominated convergence gives
$\alpha_*(r;p_\varepsilon)\to0$.
\end{proof}

{Now fix $p_X$.  The probability that $X$ belongs to the set
of minimizers of $p_X$ is}
\[
 \pi_-:=\Pp\{p_X(X)=p_-\}
 {=p_-\,\VolM\{x\in M:p_X(x)=p_-\}.}
\]
{For example, $\pi_-=0$ if the minimum is attained at
only finitely many points, and $\pi_-=1$ under uniform sampling.}

\begin{proposition}[{Large bandwidth-to-noise ratios}]
\label{bw:prop:HDR-degenerate}
Fix $0<\alpha<1$ and let $w_{q,\alpha}$ be the upper $\alpha$-quantile
of the $\chi_q^2$ distribution, so that
\mbox{$\Pp(\chi_q^2\ge w_{q,\alpha})=\alpha$}.

\emph{(i)} For $S_r$ in \eqref{eq:Sa-main}, as $r\to\infty$,
\begin{equation}
 S_r\longrightarrow p_X(X)\quad\text{a.s.},
 \qquad
 \alpha_*(r)\longrightarrow\pi_-.
\label{bw:eq:alpha-limit}
\end{equation}
If $\alpha\le\pi_-$, the quantile $\vartheta_r(\alpha)$ in
\eqref{eq:limiting-quantile-appendix} tends to $p_-$.  Under uniform sampling,
\begin{equation}
 p_- - \vartheta_r(\alpha)
 =\frac{p_-\,w_{q,\alpha}}{2r^2}\{1+o(1)\}{.}
\label{bw:eq:uniform-HDR-margin}
\end{equation}

{\emph{(ii)} Suppose $h,\sigma\to0$ with $h/\sigma\to\infty$.
If $\alpha>\pi_-$, then for all sufficiently large $n$ the population
superlevel set $\HDR$ excludes part of the nearby population ridge
$\Rpop$.  In particular, if $\pi_-=0$, this holds for every fixed
$\alpha\in(0,1)$.}
\end{proposition}

\begin{proof}
\emph{(i)} Use the same pair $(X,W)$ in \eqref{eq:Sa-main} for all $r$.
Then $S_r\uparrow p_X(X)$ almost surely.  Since $W>0$ almost surely,
$S_r<p_-$ for every finite $r$ on $\{p_X(X)=p_-\}$, whereas
$S_r>p_-$ eventually on $\{p_X(X)>p_-\}$.  Dominated convergence
applied to $\mathbf 1_{\{S_r<p_-\}}$ gives \eqref{bw:eq:alpha-limit}.

For $\alpha\le\pi_-$, we have $F_r(p_-)\ge\pi_-\ge\alpha$.
Also, $S_r\ge p_-\exp\{-W/[2(1+r^2)]\}$.  Since the exponential
decreases in $W$, the definition of $w_{q,\alpha}$ gives
\[
 p_-\exp\{-w_{q,\alpha}/[2(1+r^2)]\}
 \le\vartheta_r(\alpha)\le p_-.
\]
Both bounds tend to $p_-$.  Under uniform sampling the lower bound
is exact, and Taylor expansion gives \eqref{bw:eq:uniform-HDR-margin}.

\emph{(ii)} Equation~\eqref{bw:eq:uniform-HDR-margin} concerns the
quantile of $S_r$.  Since \eqref{eq:normalized-population-quantile}
assumes a finite limit for $h/\sigma$, we study the population cutoff
directly here.  Take $Y=X+\sigma Z$ with the same $X$ and $Z$ for all
$n$.  Almost surely,
\[
 \frac{\dist(Y,M)}{\tau}\le\frac{\sigma}{\tau}\|Z\|\longrightarrow0,
 \qquad \pi_M(Y)\longrightarrow X.
\]
Thus \eqref{lr:eq:weak-density} and continuity of $p_X$ give
$\fpop(Y)/\thick\to p_X(X)$ almost surely.

Since $\alpha>\pi_-$, right continuity of the distribution function
of $p_X(X)$ gives $\varepsilon>0$ such that
$\Pp\{p_X(X)\le p_-+2\varepsilon\}<\alpha$.  For large $n$,
\[
 \Pp\!\left\{\frac{\fpop(Y)}{\thick}\le p_-+\varepsilon\right\}
 \le \Pp\{p_X(X)\le p_-+2\varepsilon\}
   +\Pp\!\left\{\left|\frac{\fpop(Y)}{\thick}-p_X(X)\right|>\varepsilon\right\}
 <\alpha.
\]
Consequently, $c_{h,\sigma,\alpha}/\thick\ge p_-+\varepsilon$.
By Lemma~\ref{audit:lem:global-envelope},
$\min_{x\in\Rpop}\fpop(x)/\thick=p_-+o(1)$.
Thus $\min_{x\in\Rpop}\fpop(x)<c_{h,\sigma,\alpha}$ for all
sufficiently large $n$, as claimed.
\end{proof}

\section[Proofs for relative-density selection]{Proofs for relative-density selection}
\label{app:relative-proof}

Fix $u>0$ and write $e_n=\delta_n+\delta_n^2$.
We work on the event $\mathcal E_n(u)$ of Lemma~\ref{audit:lem:common-event},
which has probability at least $1-B_un^{-u}$ for all large $n$.
{For this $u$, take $\mathcal E_n=\mathcal E_n(u)$ in
Theorem~\ref{thm:empirical-graph-main} for each fixed tube radius used
below.  The same ball $B$ contains all these tubes for large $n$.}

\begin{proof}[Proof of Corollary~\ref{cor:fixed-relative-main}]
On $\mathcal E_n(u)$, the proof of Theorem~\ref{thm:empirical-graph-main}
gives $\Rhat=\{p+\bhat(p):p\in M\}$ with
$\sup_p\|\bhat(p)\|\le C(\tau^2+he_n)=o(\tau)$.
Thus \eqref{lr:eq:weak-density} gives
$\fpop(p+\bhat(p))/\thick=p_X(p)+o(1)$ uniformly in $p$.
By \eqref{audit:eq:event-global} and Lemma~\ref{audit:lem:global-envelope},
\[
 \min_{x\in\Rhat}\frac{\fhat(x)}{\thick}=p_-+o(1),
 \qquad
 \sup_{x\in\mathbb R^D}\frac{\fhat(x)}{\thick}=p_++o(1).
\]
Since $\gamma p_+<p_-$, every point of $\Rhat$ lies in
$\widehat{\mathcal L}_{h,\gamma}$ for large $n$.

For every $x\in\widehat{\mathcal L}_{h,\gamma}$, \eqref{audit:eq:event-global}
gives $\fpop(x)/\thick\ge\gamma p_+/2$ for large $n$.
Thus \eqref{audit:eq:global-envelope} confines the superlevel set to
$\mathcal T_{C_\gamma\tau}(M)$ for some fixed $C_\gamma>1$.
By Theorem~\ref{thm:empirical-graph-main}, each larger normal disk
contains only the ridge point already in $\Rhat$.
Hence $\widehat M_\gamma=\Rhat$, and \eqref{eq:one-sided-rate-main}
gives the rate.
\end{proof}

When $\gamma_n\to0$, the superlevel set can extend beyond any tube
of radius $C\tau$ with $C$ fixed.  We must therefore rule out
additional ridge points farther from $M$.

\begin{lemma}[{Admissibility of the proposed relative level}]
\label{bw:def:auto-level}
Under \eqref{eq:one-sided-main}, the sequence $\gamma_n(C_1,C_2)$
in \eqref{eq:auto-gamma-main} satisfies \eqref{eq:auto-properties-main}
for every fixed $C_1,C_2>0$.
\end{lemma}

\begin{proof}
Both terms in the maximum in \eqref{eq:auto-gamma-main} tend to zero.
Thus $\gamma_n\to0$ and the cap at $1/2$ is eventually inactive.
By \eqref{eq:zeta-L-main}, the first term gives
\[
 \zeta_n\le C_1^{-1}\sqrt{e_n},\qquad
 L_n^2\le |\log C_1|+\tfrac12\log(1/e_n).
\]
{Hence $\zeta_n(1+L_n^3)=O(\sqrt{e_n}\{\log(1/e_n)\}^{3/2})\to0$.
The second term gives $L_n^2\le h^{-1/2}+|\log C_2|$.
Since $\tau\asymp h$, we have $\tau L_n=O(h^{3/4})\to0$.}
\end{proof}

\begin{lemma}[{Log-density derivatives and the projected gradient}]
\label{bw:lem:relative-logjet}
Assume \eqref{eq:one-sided-main}.  Let $0<\gamma_n<1$ be deterministic
and define $L_n,\zeta_n$ by \eqref{eq:zeta-L-main}.  Suppose $L_n\ge1$
eventually, $\tau L_n\to0$ and $\zeta_n(1+L_n^2)\to0$.
Fix $a,c>0$.  On $\mathcal E_n(u)$, for all sufficiently large $n$,
every $x\in\mathcal T_{a\tau L_n}(M)$ with $\fpop(x)\ge c\thick\gamma_n$
satisfies
\[
 \lambda_d^{\ellhat}(x)-\lambda_{d+1}^{\ellhat}(x)\ge c'\tau^{-2},
 \qquad \lambda_{d+1}^{\ellhat}(x)\le-c'\tau^{-2}
\]
for some $c'>0$.  Uniformly over these points, we have
\begin{align}
 h\|\nabla\ellhat(x)-\nabla\ellpop(x)\|
 &\le C\zeta_n(1+L_n),
 \label{bw:eq:relative-gradient}\\
 h^2\|\nabla^2\ellhat(x)-\nabla^2\ellpop(x)\|
 &\le C\zeta_n(1+L_n^2),
 \label{bw:eq:relative-hessian}\\
 \|\Phat(x)-\Pperp(x)\|
 &\le C\zeta_n(1+L_n^2),
 \label{bw:eq:relative-projector}\\
 \|\widehat{\mathcal G}_{h,\tau}(x)-\mathcal G_\tau(x)\|
 &\le Ch\zeta_n(1+L_n^3).
 \label{bw:eq:relative-field}
\end{align}
\end{lemma}

\begin{proof}
Write $f=\fpop$ and $\widehat f=\fhat$.  Since $a\tau L_n\to0$,
Lemma~\ref{bw:lem:expanding-pop} applies throughout the tube.
For $x=p+\nu$ in tubular coordinates, $m_\tau(x)-p=o(\tau)$ and
$\Sigma_\tau(x)=\tau^2P_{T_p}+o(\tau^2)$.
Thus \eqref{eq:posterior-gradient-main}--\eqref{eq:posterior-hessian-main}
and $\|\nu\|\le a\tau L_n$ give
\[
 h\|\nabla\ellpop(x)\|\le C(1+L_n),\qquad
 \tau^2\nabla^2\ellpop(x)=-P_{N_p}+o(1).
\]
Since $\nabla^2 f/f=\nabla^2\ellpop+(\nabla\ellpop)(\nabla\ellpop)^{\mathsf T}$,
we obtain $h^j\|D^jf\|/f\le C(1+L_n^j)$ for $j=1,2$.

Now restrict attention to points where $f\ge c\thick\gamma_n$.
For large $n$ the tube lies in the fixed ball of
Lemma~\ref{audit:lem:common-event}.  By \eqref{audit:eq:event-bounded},
$h^j\|D^j\widehat f-D^jf\|/f\le (A_u/c)\zeta_n$ for $j=0,1,2$.
In particular, $\widehat f\ge f/2$ for large $n$.  For $j=1,2$,
\[
 h^j\left\|\frac{D^j\widehat f}{\widehat f}-\frac{D^jf}{f}\right\|
 \le\frac{h^j\|D^j\widehat f-D^jf\|}{\widehat f}
 +\frac{|\widehat f-f|}{\widehat f}\frac{h^j\|D^jf\|}{f}
 \le C\zeta_n(1+L_n^j).
\]
The case $j=1$ gives \eqref{bw:eq:relative-gradient}.  For the Hessians,
the difference of the gradient outer products, scaled by $h^2$,
has norm at most
\[
 h\|\nabla\ellhat-\nabla\ellpop\|\,
 h(\|\nabla\ellhat\|+\|\nabla\ellpop\|)
 \le C\zeta_n(1+L_n)^2.
\]
Combining this with the case $j=2$ gives \eqref{bw:eq:relative-hessian}.

Put $A=\tau^2\nabla^2\ellpop$ and $\widehat A=\tau^2\nabla^2\ellhat$.
Since $\tau\asymp h$, \eqref{bw:eq:relative-hessian} gives
$\|\widehat A-A\|\le C\zeta_n(1+L_n^2)=o(1)$.
Thus $\widehat A=-P_{N_p}+o(1)$, and Weyl's inequality gives the
two eigenvalue bounds.  The circle $|z+1|=1/3$ separates the $q$
smallest eigenvalues from the others for both matrices.
The resolvent identity used in Lemma~\ref{bw:lem:field-perturbation}
gives $\|\Phat-\Pperp\|\le C\|\widehat A-A\|$, proving
\eqref{bw:eq:relative-projector}.  Finally,
\[
 \widehat{\mathcal G}_{h,\tau}-\mathcal G_\tau
 =\tau^2(\Phat-\Pperp)\nabla\ellpop
   +\tau^2\Phat(\nabla\ellhat-\nabla\ellpop).
\]
By \eqref{bw:eq:relative-projector}, the first term has norm at most
$Ch\zeta_n(1+L_n^2)(1+L_n)$.  By \eqref{bw:eq:relative-gradient},
the second has norm at most $Ch\zeta_n(1+L_n)$.
This proves \eqref{bw:eq:relative-field}.
\end{proof}

\begin{proof}[Proof of Theorem~\ref{thm:auto-main}]
Fix $0<\gamma_0<p_-/p_+$.  On $\mathcal E_n(u)$, the proof of
Corollary~\ref{cor:fixed-relative-main} gives
$\widehat M_{\gamma_0}=\Rhat$ for large $n$.
Since $\gamma_n\to0$, eventually $\gamma_n<\gamma_0$, so
$\Rhat\subseteq\widehat M_{\gamma_n}$.

For the reverse inclusion, recall that
$\sup_y\fhat(y)/\thick=p_++o(1)$ on $\mathcal E_n(u)$.
Since \eqref{eq:auto-properties-main} implies $e_n=o(\gamma_n)$,
\eqref{audit:eq:event-global} gives, for every
$x\in\widehat{\mathcal L}_{h,\gamma_n}$,
\[
 \frac{\fpop(x)}{\thick}\ge
 \gamma_n\frac{\sup_y\fhat(y)}{\thick}-A_u e_n
 \ge \tfrac12 p_+\gamma_n
\]
for large $n$.  By \eqref{audit:eq:global-envelope},
$\dist(x,M)^2/(4\tau^2)\le L_n^2+\log(2C/p_+)$.
Since $L_n\to\infty$, for some fixed $a>0$ we have
\begin{equation}
 {
 \widehat{\mathcal L}_{h,\gamma_n}\subseteq\mathcal T_{a\tau L_n}(M).}
 \label{bw:eq:auto-outer}
\end{equation}
Thus Lemma~\ref{bw:lem:relative-logjet} applies throughout the
superlevel set with $c=p_+/2$.  By \eqref{bw:eq:relative-field} and
\eqref{eq:auto-properties-main}, uniformly on this set,
\[
 \|\Ghat(x)-\Gpop(x)\|\le Ch\zeta_n(1+L_n^3)=o(\tau).
\]
Since $a\tau L_n\to0$, Lemma~\ref{bw:lem:expanding-pop} applies on the
tube in \eqref{bw:eq:auto-outer}.  If $x=p+\nu$ is in the superlevel
set and $\|\nu\|\ge\tau$, then \eqref{bw:eq:exp-F} gives
\[
 \|\Gpop(x)\|\ge\|F_\tau(p,\nu)\|
 \ge\|\nu\|-C\tau^2\ge\tau/2.
\]
Hence $\Ghat(x)\ne0$, so $x$ cannot be an empirical ridge point.
This proves $\widehat M_{\gamma_n}\subseteq\Rhat$.
Thus \eqref{eq:auto-equality-main} holds with probability at least
$1-B_un^{-u}$ for large $n$, and \eqref{eq:one-sided-rate-main}
gives \eqref{eq:auto-rate-main}.
\end{proof}

\emph{Measurability.}  For fixed $n$ and $h$, the Gaussian kernel is
Lipschitz, so $\fhat$ varies continuously with the sample in the
supremum norm.  Thus the cutoff in \eqref{eq:relative-estimator-main}
is continuous in the sample for either choice of level.  The argument
in Appendix~\ref{lr:sec:fixed-hdr} gives measurability of {the exact
selection events and of} the Hausdorff loss, with value $+\infty$ if
the selected ridge is empty.

\section[Bandwidth choice by intrinsic dimension]{Bandwidth choice by intrinsic dimension}
\label{app:sec:bandwidth-consequences}

Let $s_n=(\log n)/n$ and $t_n=s_n^{1/(d+2)}$ as in Section~\ref{sec:bandwidth-choice}.
Writing $v=h/t_n$, we express the upper bound in
\eqref{eq:rate-envelope-main} as
\begin{equation}
 B_n(h,\sigma)=\sigma^2+h^2+s_n^{1/2}h^{1-d/2}
 {=\sigma^2+t_n^2\bigl(v^2+v^{1-d/2}\bigr).}
 \label{bw:eq:rate-envelope}
\end{equation}

\begin{proof}[Proof of Corollary~\ref{cor:optimized-main}]
By \eqref{eq:h-opt-main}, $v$ is bounded away from zero.
Since $s_n=t_n^{d+2}$,
\begin{equation}
 {\delta_n=(s_n/h^d)^{1/2}=t_n v^{-d/2}=O(t_n)\to0.}
 \label{bw:eq:t-def}
\end{equation}
Thus $h\delta_n=O(h^2)$ and $h^2\asymp\sigma^2+t_n^2$.
Theorem~\ref{thm:auto-main} and Corollary~\ref{cor:fixed-relative-main}
give \eqref{eq:optimized-rate-main} for the vanishing and fixed relative
levels, respectively.
\end{proof}

\begin{proposition}
\label{bw:prop:dimension-opt}
Under the assumptions of Section~\ref{subsec:standing-model},
consider deterministic bandwidths $h\to0$ satisfying
\eqref{eq:one-sided-main} for a fixed $r_0>0$.
\begin{enumerate}[label=(\roman*),itemsep=3pt,parsep=0pt,topsep=4pt]
\item If $d\ge3$, let $c_d=\{(d-2)/4\}^{2/(d+2)}$.
The unique minimizer of $B_n$ over $h\ge r_0\sigma$ is
$h=(r_0\sigma)\vee c_dt_n$.  It satisfies \eqref{eq:one-sided-main} and \eqref{eq:h-opt-main}.
Any $h$ of this order gives $B_n(h,\sigma)\asymp\sigma^2+t_n^2$.

\item If $d=2$, $B_n(h,\sigma)$ is strictly increasing in $h$.
Any $h$ satisfying \eqref{eq:one-sided-main} and
$h=O(\sigma\vee t_n)$ gives $B_n(h,\sigma)\asymp\sigma^2+t_n^2$.

\item If $d=1$, $B_n(h,\sigma)$ is also strictly increasing in $h$.
Let $\ell_n\to\infty$ with $s_n\ell_n^{3/2}\to0$ and take
$h=(r_0\sigma)\vee(s_n\ell_n)$.  For every deterministic sequence
$(\gamma_n)$ satisfying \eqref{eq:auto-properties-main} with this bandwidth,
\begin{equation}
 d_{\mathrm H}(\widehat M_{\gamma_n},M)
 =\OP\!\left(\sigma^2+\sqrt{s_n\sigma}+s_n\sqrt{\ell_n}\right).
\label{bw:eq:d1-rate}
\end{equation}
If $\sigma=o(t_n)$, the error is $\oP(t_n^2)$.
If $\sigma=o(s_n\ell_n)$, it is $\OP(s_n\sqrt{\ell_n})$.
\end{enumerate}
\end{proposition}

\begin{proof}
For $d\ge3$, the derivative of $v^2+v^{1-d/2}$ is
$2v-\frac{d-2}{2}v^{-d/2}$, which changes sign from negative to positive
at $v=c_d$.  Imposing $v\ge r_0\sigma/t_n$ gives
the stated minimizer, and the proof of Corollary~\ref{cor:optimized-main}
gives the order of $B_n$.  For $d=2$, $B_n=\sigma^2+h^2+t_n^2$.

For $d=1$, both $h^2$ and $\sqrt{s_nh}$ increase with $h$.
For the choice in (iii), $\delta_n^2=s_n/h\le1/\ell_n\to0$ and
\[
 B_n(h,\sigma)\asymp\sigma^2+s_n^2\ell_n^2+\sqrt{s_n\sigma}+s_n\sqrt{\ell_n}.
\]
Since $s_n^2\ell_n^2=o(s_n\sqrt{\ell_n})$, Theorem~\ref{thm:auto-main}
gives \eqref{bw:eq:d1-rate}.  If $\sigma=o(t_n)$, then $v\to0$
because $s_n\ell_n/t_n=(s_n\ell_n^{3/2})^{2/3}\to0$.
Thus \eqref{bw:eq:rate-envelope} gives $B_n=o(t_n^2)$.  If $\sigma=o(s_n\ell_n)$,
then $h=s_n\ell_n$ eventually, giving the last bound.
\end{proof}

For $d=1$, $\delta_n\to0$ requires $h/s_n\to\infty$.
If $\sigma=O(s_n)$, this ratio may diverge arbitrarily slowly.
If $s_n=o(\sigma)$, even $h=r_0\sigma$ satisfies \eqref{eq:one-sided-main}.

\FloatBarrier

\section{Proof of the critical-noise minimax theorem}
\label{app:minimax-reconstructed}
Sections~\ref{sec:geometry}--\ref{sec:O-selection} bound the Hausdorff
error of the selected ridge with high probability, uniformly over the
class $\F$ in \eqref{eq:class}.  In Section~\ref{sec:meas} we bound the
contribution to the expected loss from samples for which this error
bound fails.  This proves the upper bound in Theorem~\ref{thm:minimax}.
Section~\ref{sec:lower} proves the matching lower bound.
Throughout this appendix, $p$ denotes the sampling density $p_X$
and $p_0$ denotes a point of $M$.  {The bounds $p_*\le p\le p^*$ in
\eqref{eq:class} hold uniformly over $\F$.}  We write $\widehat S_n=\widehat M_{\gamma_n}$
for the intersection in \eqref{eq:relative-estimator-main}.  The estimator
$\widehat M_n$ in \eqref{eq:completion} agrees with $\widehat S_n$
whenever it is nonempty and equals $\{0\}$ otherwise.

\subsection{Uniform geometry and posterior moments}
\label{sec:geometry}
{The covariance expansion \eqref{eq:posterior-blocks-main} holds
for each fixed $(M,p)$, but the remainder need not be uniform
over $\F$.}  {To establish the eigengap in
Section~\ref{sec:pop}, we use \eqref{eq:posterior-hessian-main} and
the min--max principle.  It suffices to bound the posterior variance
below by $c\tau^2$ in each unit tangent direction and above by
$C\tau^4$ in each unit normal direction.  We prove these bounds
throughout $\tube{\kappa/4}$ using only \eqref{eq:class}.}

Fix $p_0\in M$ and write $T=T_{p_0}M$ and $N=N_{p_0}M$.
The constants in this subsection depend only on the parameters
of $\F$ and, where applicable, on the moment orders.

\begin{lemma}[{Local graphs and volume bounds}]
\label{lem:reachgeom}
{There are $r_g,c_g,C_g>0$ depending only on $d,\kappa$
such that $M$ has a local graph $z=p_0+v+g_{p_0}(v)$ over
$\{v\in T:\|v\|<r_g\}$.  The function $g_{p_0}$ and the volume Jacobian
$J_{p_0}$ satisfy}
\begin{equation}
 g_{p_0}(v)\in N,\quad
 \|g_{p_0}(v)\|\le C_g\|v\|^2,\quad
 \|Dg_{p_0}(v)\|\le C_g\|v\|,\quad 1\le J_{p_0}(v)\le C_g.    \label{eq:graphbounds}
\end{equation}
For all $p_0,z\in M$,
\begin{equation}
 \|P_N(z-p_0)\|\le\frac{\|z-p_0\|^2}{2\kappa}.               \label{eq:chord}
\end{equation}
For $0<r\le\kappa/4$,
$c_g r^d\le\vol_M(M\cap B(p_0,r))\le C_g r^d$.
Consequently, for every $y\in\R^D$ and $r>0$,
\begin{equation}
 \vol_M(M\cap B(y,r))\le C r^d.                               \label{eq:volgrowth}
\end{equation}
\end{lemma}
\begin{proof}
{By the proof of Lemma~\ref{audit:lem:reach-domination},
the component containing $p_0$ has reach at least $\kappa$ and contains
$M\cap B(p_0,\kappa/4)$.}  By \citet[Lemma~1]{aamari2019nonasymptotic}, $M$ admits a local
parametrization $v\mapsto p_0+v+R(v)$ on $\{v\in T:\|v\|\le r\}$,
where $r=\kappa/5$, $R(0)=0$ and $\|DR(v)\|\le5\|v\|/(4\kappa)\le1/4$.
The remainder $R(v)$ may have a tangent component, so we use
the tangent projection $w=H(v):=v+P_TR(v)$ as the coordinate.
For $\|w\|\le r/2$, the map $v\mapsto w-P_TR(v)$ has Lipschitz
constant at most $1/4$ and maps the closed ball of radius $r$ in $T$
into itself.  Its unique fixed point $v=H^{-1}(w)$ satisfies
\[
 \|v\|\le\|w\|+\tfrac14\|v\|,\qquad
 \|DH^{-1}(w)\|=\|(I_T+P_TDR(v))^{-1}\|\le4/3.
\]
Thus $g_{p_0}(w)=P_NR(H^{-1}(w))$ defines the desired graph with
$r_g=r/2$.  Since $\|v\|\le4\|w\|/3$, the chain rule gives
\[
 \|Dg_{p_0}(w)\|\le\|DR(v)\|\,\|DH^{-1}(w)\|
 \le C\|w\|/\kappa.
\]
Integration along the segment from $0$ to $w$ gives the bound on
$g_{p_0}$, and the Jacobian formula \eqref{lr:eq:c2-J} completes
\eqref{eq:graphbounds}.

Equation~\eqref{eq:chord} restates \eqref{audit:eq:reach-chord}.
\citet{aamari2019nonasymptotic} give the volume bounds for the entire
intersection $M\cap B(p_0,r)$ for $0<r\le\kappa/4$ in the proof of
their supplementary Lemma~B.7.
To obtain \eqref{eq:volgrowth} for an arbitrary center $y$, suppose
$M\cap B(y,r)\ne\varnothing$ and choose $p_0$ in this intersection.
If $r\le\kappa/8$, then $M\cap B(y,r)\subset M\cap B(p_0,2r)$,
so the upper bound applies.  If $r>\kappa/8$, the density lower
bound gives $\vol_M(M)\le1/p_*\le(8/\kappa)^d r^d/p_*$.
\end{proof}

Set $a_0=\kappa/4$.  For $x=p_0+\nu$, $\nu\in N$, $s=\|\nu\|\le a_0$,
the distance comparison \eqref{audit:eq:factored-distance} gives, for every $z\in M$,
\begin{equation}
 s^2+(1-s/\kappa)\|z-p_0\|^2
 \le\|x-z\|^2
 \le s^2+(1+s/\kappa)\|z-p_0\|^2.                             \label{eq:distance}
\end{equation}
Write $I_\tau(x)$ for the normalizing constant in \eqref{eq:posterior-main}, so that
\begin{equation}
 I_\tau(x)=\int_M e^{-\|x-z\|^2/(2\tau^2)}p(z)\,d\vol_M(z),\quad
 {\Pi_{\tau,x}(dz)=
 \frac{e^{-\|x-z\|^2/(2\tau^2)}p(z)}{I_\tau(x)}\,d\vol_M(z).}
 \label{eq:posterior}
\end{equation}
{Let $U\sim\Pi_{\tau,x}$, with mean $m_\tau=m_\tau(x)$
and covariance $\Sigma_\tau=\Sigma_\tau(x)$ as in \eqref{eq:posterior-moments-main}.
Write
\[
 m_T=P_T(m_\tau-p_0),\qquad m_N=P_N(m_\tau-p_0),\qquad
 \Sigma_\tau=\begin{pmatrix}
 \Sigma_{TT}&\Sigma_{TN}\\ \Sigma_{NT}&\Sigma_{NN}
 \end{pmatrix}
 \quad\text{on }T\oplus N.
\]}

\begin{lemma}[{Uniform posterior moment bounds}]
\label{lem:moments}
{For all sufficiently small $\tau>0$, uniformly over
$(M,p)\in\F$, $p_0\in M$ and $\nu\in N$ with $\|\nu\|\le a_0$,}
\begin{align}
 c\tau^d e^{-s^2/(2\tau^2)}&\le I_\tau(p_0+\nu)
                       \le C\tau^d e^{-s^2/(2\tau^2)},           \label{eq:normalizer}\\
 \E_{\Pi_{\tau,p_0+\nu}}\|U-p_0\|^k&\le C_k\tau^k
                      \quad(k\ge0\text{ fixed}),              \label{eq:postmom}\\
 \|m_T\|&\le C\tau,\qquad \|m_N\|\le C\tau^2,                 \label{eq:means}\\
 c\tau^2 I_T\preceq\Sigma_{TT}&\preceq C\tau^2 I_T,
 \quad \|\Sigma_{TN}\|\le C\tau^3,
 \quad \|\Sigma_{NN}\|\le C\tau^4.                            \label{eq:covbounds}
\end{align}
For all fixed nonnegative integers $j,k$,
\begin{equation}
 \E\bigl[\|P_T(U-m_\tau)\|^j\|P_N(U-m_\tau)\|^k\bigr]
 \le C_{j,k}\tau^{j+2k}.                                       \label{eq:mixedmom}
\end{equation}
\end{lemma}
\begin{proof}
We first check that the argument of Lemma~\ref{audit:lem:reach-domination}
gives constants uniform over $\F$.  On the shell
$j\tau\le\|z-p_0\|<(j+1)\tau$, \eqref{eq:distance} gives
$\|x-z\|^2\ge s^2+3j^2\tau^2/4$.  By $p\le p^*$ and \eqref{eq:volgrowth},
\[
 \int_M \|z-p_0\|^k e^{-\|x-z\|^2/(2\tau^2)}p(z)\,d\vol_M(z)
 \le C\tau^{d+k}e^{-s^2/(2\tau^2)}
       \sum_{j=0}^\infty(j+1)^{d+k}e^{-3j^2/8}.
\]
The series converges for each fixed $k\ge0$.  Taking $k=0$ gives the
upper bound in \eqref{eq:normalizer}.  On $M\cap B(p_0,\tau)$,
$\|x-z\|^2\le s^2+5\tau^2/4$, so $p\ge p_*$ and the lower volume
bound in Lemma~\ref{lem:reachgeom} give the lower bound in \eqref{eq:normalizer}.
Dividing by $I_\tau(x)$ cancels $e^{-s^2/(2\tau^2)}$, proving
\eqref{eq:postmom} even when $s/\tau$ diverges.

Put $A_T=P_T(U-p_0)$ and $A_N=P_N(U-p_0)$.  By
\eqref{eq:chord}, $\|A_N\|\le\|U-p_0\|^2/(2\kappa)$.  Hence for $m\ge1$,
\[
  \E\|A_T\|^m\le C_m\tau^m,\qquad
  \E\|A_N\|^m\le C_m\tau^{2m}.
\]
Taking $m=1$ gives \eqref{eq:means}.  Since
$\E\|A-\E A\|^m\le 2^m\E\|A\|^m$, the same orders hold after
centering.  Cauchy--Schwarz with moments of orders $2j$ and $2k$
gives \eqref{eq:mixedmom}, with zero exponents interpreted as factors
equal to one.  Taking $(j,k)=(2,0),(1,1),(0,2)$ yields the upper
bounds in \eqref{eq:covbounds}.

It remains to bound the variance in each tangent direction from below.
Let $V=P_T(U-p_0)/\tau$.  For $\tau<r_g$ and $v$ in the unit ball $B_T(0,1)$ of $T$, set
$z(v)=p_0+\tau v+g_{p_0}(\tau v)$.  Since $P_T(z(v)-p_0)=\tau v$,
for any Borel set $A\subseteq B_T(0,1)$ we can restrict the integral
in \eqref{eq:posterior} to $z(A)$ to obtain
\[
 \Prob(V\in A)\ge
 \frac{\tau^d}{I_\tau(x)}
 \int_A e^{-\|x-z(v)\|^2/(2\tau^2)}
             p(z(v))J_{p_0}(\tau v)\,dv .
\]
By \eqref{eq:graphbounds}, $\|z(v)-p_0\|\le C\tau$, so
\eqref{eq:distance} gives $\|x-z(v)\|^2\le s^2+C\tau^2$.
Since $p\ge p_*$ and $J_{p_0}\ge1$,
the upper bound in \eqref{eq:normalizer} yields
$\Prob(V\in A)\ge c\int_A dv$ uniformly over $\F$.
For any unit $w\in T$ and any $a\in\R$, symmetry and radial integration give
\[
 {\E\bigl[(\langle w,V\rangle-a)^2\bigr]}
 \ge c\int_{B_T(0,1)}(\langle w,v\rangle-a)^2\,dv
 \ge c\frac{\vol_d(B_d(0,1))}{d+2}.
\]
With $a=\E\langle w,V\rangle$, the left side is
$\tau^{-2}\langle w,\Sigma_{TT}w\rangle$.  This proves the lower bound
in \eqref{eq:covbounds}.
\end{proof}

To relate the posterior moments to the ridge, recall the expected KDE.
By \eqref{eq:convolution-main} and \eqref{eq:posterior},
\begin{equation}
 \fpop=\E\fhat=\ome(2\pi\tau^2)^{-d/2}I_\tau,
 \qquad \ome=(h/\tau)^q.                                      \label{eq:popdensity}
\end{equation}
{Differentiating the Gaussian kernel with respect to $x$ as in
Proposition~\ref{prop:posterior-main} and
Lemma~\ref{lr:lem:vertical-identities} gives}
\begin{align}
 \nabla\ellpop&=(m_\tau-x)/\tau^2,\qquad
 \nabla^2\ellpop=-I_D/\tau^2+\Sigma_\tau/\tau^4,                \label{eq:tilt}\\
 D_u m_\tau&=\tau^{-2}\Sigma_\tau u,\qquad
 D_u\Sigma_\tau=\tau^{-2}\E[(U-m_\tau)(U-m_\tau)^*
                                     \langle U-m_\tau,u\rangle].\label{eq:tiltderiv}
\end{align}
{Here $D_u$ differentiates in $x$ along $u$ with $p_0,T,N$
fixed.  For each unit $u\in N$, uniformly over $\F$ and $x\in\tube{a_0}$,}
\begin{equation}
 \|D_u\Sigma_{TT}\|\le C\tau^2,\quad
 \|D_u\Sigma_{TN}\|\le C\tau^3,\quad
 \|D_u\Sigma_{NN}\|\le C\tau^4.                               \label{eq:covderiv}
\end{equation}
Indeed, $|\langle U-m_\tau,u\rangle|\le\|P_N(U-m_\tau)\|$.
Applying \eqref{eq:mixedmom} with $(j,k)=(2,1),(1,2),(0,3)$ in
\eqref{eq:tiltderiv} gives the respective bounds after division by
$\tau^2$.

\subsection[The population ridge in a fixed tube]{The population ridge in a fixed tube}
\label{sec:pop}
Theorem~\ref{thm:population-main} treats a fixed model in a tube
of radius $\varrho\tau$.  In Section~\ref{sec:O-selection} we need
to control the projected gradient at distances from $M$ that may
exceed any fixed multiple of $\tau$.  We work on the fixed tube
$\tube{a_0}$, $a_0=\kappa/4$, uniformly over $\F$.

Write $x=p_0+\nu$ in tubular coordinates, with $T=T_{p_0}M$ and
$N=N_{p_0}M$.  As in Appendix~\ref{app:sec:spectral-geometry},
$D_\nu$ denotes differentiation in $\nu\in N$ with $p_0$ fixed.

\begin{lemma}[{Uniform eigengap and projector bounds}]
\label{lem:block}
{For all sufficiently small $\tau>0$, uniformly over
$(M,p)\in\F$ and $x\in\tube{a_0}$, the eigenvalues of
$\mathsf A=\tau^2\nabla^2\ellpop(x)$ satisfy
\[
 -1\le\lambda_D(\mathsf A)\le\lambda_{d+1}(\mathsf A)
 \le-1+C\tau^2,\qquad \lambda_d(\mathsf A)\ge-1+c_T
\]
for some $c_T>0$.  The range of $\Ppop(x)$ is the graph
$\{(L_\tau v,v):v\in N\}$ of a linear map
$L_\tau=L_\tau(p_0,\nu)$ from $N$ to $T$, with}
\begin{equation}
 {\|L_\tau\|+\|D_\nu L_\tau\|\le C\tau,\qquad
 \|\Ppop(x)-P_N\|\le C\tau.}
 \label{eq:Lderiv}
\end{equation}
\end{lemma}
\begin{proof}
By \eqref{eq:tilt}, on $T\oplus N$ we have
\[
 \mathsf A=-I_D+\tau^{-2}\Sigma_\tau
 =\begin{pmatrix}B&E\\ E^*&D_0\end{pmatrix}.
\]
Choose $c_T\in(0,1/4]$ so that $\Sigma_{TT}\succeq c_T\tau^2 I_T$
in \eqref{eq:covbounds}.  Since $\Sigma_\tau$ is positive semidefinite,
$\lambda_D(\mathsf A)\ge-1$.  The min--max principle on $N$ and $T$ gives
\[
 \lambda_{d+1}(\mathsf A)\le\lambda_{\max}(D_0)\le-1+C\tau^2,
 \qquad
 \lambda_d(\mathsf A)\ge\lambda_{\min}(B)\ge-1+c_T.
\]
Thus $\lambda_{\min}(B)-\lambda_{\max}(D_0)\ge g:=c_T/2$
for small $\tau$.  Also $\|E\|=\tau^{-2}\|\Sigma_{TN}\|\le C\tau\le g/8$.
Lemma~\ref{lr:lem:block-graph} gives the graph representation and
$\|L_\tau\|\le2\|E\|/g\le C\tau$.

For a unit $u\in N$, \eqref{eq:covderiv} gives
$\|D_u B\|\le C$, $\|D_u E\|\le C\tau$ and $\|D_u D_0\|\le C\tau^2$.
Substituting in \eqref{lr:eq:block-derivative} yields
\[
 \|D_uL_\tau\|\le C\{(1+\|L_\tau\|^2)\tau+
                         \|L_\tau\|(1+\tau^2)\}\le C\tau.
\]
Writing $Jv=(L_\tau v,v)$, we have $\Ppop(x)=J(J^*J)^{-1}J^*$.
This function of $L_\tau$ equals $P_N$ at zero and has bounded
derivative nearby, proving the last bound in \eqref{eq:Lderiv}.
\end{proof}

\begin{proposition}[{Normal graph and displacement bound}]
\label{prop:popgraph}
For all sufficiently small $\tau>0$, uniformly over $\F$ and
$x\in\tube{a_0}$, the eigenvalues of $\nabla^2\ellpop(x)$ satisfy
$\lambda_d(x)-\lambda_{d+1}(x)\ge c\tau^{-2}$ and
$\lambda_{d+1}(x)\le-c\tau^{-2}$.  For the fields
\begin{equation}
 \Gpop(x)=\tau^2\Ppop(x)\nabla\ellpop(x),\quad
 F_\tau(p_0,\nu)=P_N\Gpop(p_0+\nu),                            \label{eq:field}
\end{equation}
{we have, for every $p_0\in M$ and $\nu\in N$ with $\|\nu\|\le a_0$,}
\begin{equation}
 \|F_\tau(p_0,\nu)+\nu\|\le C\tau^2,
 \qquad \|D_\nu F_\tau(p_0,\nu)+I_N\|\le C\tau^2.             \label{eq:Fbounds}
\end{equation}
{Each disk $\{p_0+\nu:\nu\in N,\ \|\nu\|\le a_0\}$
contains exactly one ridge point $p_0+b_\tau(p_0)$.  Thus}
\[
 \ridge(\ell_{h,\sigma})\cap\mathcal T_{a_0}(M)
 =\{p_0+b_\tau(p_0):p_0\in M\},
\]
{where $b_\tau$ is a $C^1$ normal section with
$\sup_{p_0\in M}\|b_\tau(p_0)\|\le C\tau^2$.}
\end{proposition}
\begin{proof}
The gap of $\mathsf A$ in Lemma~\ref{lem:block} is at least
$c_T-C\tau^2$.  Rescaling by $\tau^{-2}$ gives both eigenvalue bounds.  Since $\Gpop(x)$ lies in the
graph of $L_\tau$ and $P_N(L_\tau v,v)=v$, we have
$F_\tau(p_0,\nu)=0$ if and only if $\Gpop(x)=0$.
By \eqref{eq:ridge-main}, this is equivalent to $x$ being a ridge point.

Write $L=L_\tau(p_0,\nu)$, $Q=(I_N+L^*L)^{-1}$ and
$F=F_\tau(p_0,\nu)$.  By \eqref{eq:tilt},
$\tau^2\nabla\ellpop(x)=m_\tau(x)-x=(m_T,m_N-\nu)$.
The projection formula \eqref{lr:eq:projector-graph-formula} gives
\[
 F=Q(m_N-\nu+L^*m_T),\qquad
 F+\nu=(I_N-Q)\nu+Q(m_N+L^*m_T).
\]
Here $\|Q\|\le1$ and $I_N-Q=QL^*L=O(\tau^2)$ by \eqref{eq:Lderiv}.
Since $\|\nu\|\le a_0$, the first term in $F+\nu$ is $O(\tau^2)$.
The second has the same order by \eqref{eq:means} and \eqref{eq:Lderiv}.

For a unit $u\in N$, write a dot for $D_u$.  By
\eqref{eq:tiltderiv} and \eqref{eq:covbounds},
\[
 \dot m_T=\tau^{-2}\Sigma_{TN}u=O(\tau),\qquad
 \dot m_N=\tau^{-2}\Sigma_{NN}u=O(\tau^2).
\]
By \eqref{eq:Lderiv}, $\|\dot L\|\le C\tau$, so
$\dot Q=-Q(\dot L^*L+L^*\dot L)Q=O(\tau^2)$.
Differentiating the formula for $F$ gives
\[
 \dot F+u=\dot Q(m_N-\nu+L^*m_T)+(I_N-Q)u
           +Q(\dot m_N+\dot L^*m_T+L^*\dot m_T).
\]
Each term is $O(\tau^2)$ uniformly over unit $u\in N$, proving
the second bound in \eqref{eq:Fbounds}.

On the closed disk $\{\nu\in N:\|\nu\|\le a_0\}$, put
$\Psi_{\tau,p_0}(\nu)=\nu+F_\tau(p_0,\nu)$.  By \eqref{eq:Fbounds},
\[
 \|\Psi_{\tau,p_0}(\nu)\|\le C\tau^2,\qquad
 \|D_\nu\Psi_{\tau,p_0}(\nu)\|\le C\tau^2.
\]
For $C\tau^2<\min\{a_0,1\}$ this is a contraction of the entire disk
into its interior.  Its unique fixed point $b_\tau(p_0)$ is the unique
zero of $F_\tau(p_0,\cdot)$ and satisfies $\|b_\tau(p_0)\|\le C\tau^2$.
By \eqref{eq:distance}, $\pi_M(p_0+\nu)=p_0$ throughout the disk.
This proves the graph identity.

The eigengap makes $\Ppop$ smooth in $x$, even when eigenvalues
within either group coincide.  In local $C^1$ normal frames,
$F_\tau$ is $C^1$ and $D_\nu F_\tau$ is invertible by \eqref{eq:Fbounds}.
The implicit function theorem and uniqueness give a $C^1$ section.
To see that $\iota_\tau(p_0)=p_0+b_\tau(p_0)$ is an embedding, apply
\eqref{eq:chord} at both $p_0,p_1\in M$ to obtain
\[
 \langle\iota_\tau(p_0)-\iota_\tau(p_1),p_0-p_1\rangle
 \ge (1-a_0/\kappa)\|p_0-p_1\|^2.
\]
Thus $\|\iota_\tau(p_0)-\iota_\tau(p_1)\|\ge(3/4)\|p_0-p_1\|$.
Taking difference quotients along curves in $M$ shows that
$D\iota_\tau$ is injective.  Compactness gives a $C^1$ embedding with inverse $\pi_M$.
\end{proof}

\begin{remark}[{Relation to the mean curvature expansion}]
At $\nu=b_\tau(p_0)$, the equation $F_\tau(p_0,\nu)=0$ gives
$b_\tau(p_0)=m_N+L_\tau^*m_T$.  Both terms on the right are
$O(\tau^2)$ uniformly over $\F$ by \eqref{eq:means} and \eqref{eq:Lderiv}.
{In particular, $\|m_T\|=O(\tau)$ suffices because $\|L_\tau\|=O(\tau)$.
}{For each fixed $(M,p)$,} the graph lies in
$\tube{\tau}$ {for small $\tau$} and hence agrees with that in Theorem~\ref{thm:population-main}
for $\varrho=1$.  Now \eqref{lr:eq:weak-meanT}--\eqref{lr:eq:weak-meanN}
give $L_\tau^*m_T=o(\tau^2)$ and $m_N=\tau^2\Hh(p_0)/2+o(\tau^2)$,
recovering \eqref{eq:weak-bias-main}.
\end{remark}

\subsection[The empirical ridge in a shrinking tube]{The empirical ridge in a shrinking tube}
\label{sec:emp}
We prove the normal graph conclusion of Theorem~\ref{thm:empirical-graph-main}
uniformly over $\F$.  To locate the empirical ridge in $\tube{\varrho\tau}$
for fixed $\varrho>0$, we control the KDE and its first three derivatives
on this tube.  The selection argument in Section~\ref{sec:O-selection}
also requires a bound on the KDE itself throughout $\R^D$.

Assume $h\to0$, $\sigma\to0$ and \eqref{eq:one-sided-main} with
$r_0>0$ fixed.  Set $e_n=\delta_n+\delta_n^2$.  Then
$\tau\asymp h$, $\ome\ge(1+r_0^{-2})^{-q/2}$ and $e_n\to0$.
For the given bandwidth and noise sequences, the constants and
sample-size thresholds below are uniform over $(M,p)\in\F$.

\begin{lemma}[{Uniform concentration over the model class}]
\label{lem:concentration}
{Fix $u>0$ and a ball $B$ containing
$\overline B(0,R_*+a_0+1)$.  There exist $A_u,B_u>0$ such that,
for all sufficiently large $n$ and every $(M,p)\in\F$, the event
$\mathcal E_n(u;M,p)$ defined by the following inequalities has
probability at least $1-B_un^{-u}$.}
\begin{align}
 \sup_{x\in\R^D}|\fhat(x)-\fpop(x)|&\le A_u\ome e_n,           \label{eq:event0}\\
 \max_{0\le j\le3}\sup_{x\in B}
       h^j\|D^j\fhat(x)-D^j\fpop(x)\|&\le A_u\ome e_n.        \label{eq:eventj}
\end{align}
{The event depends on the model through $\fpop$.
The constants $A_u,B_u$ depend only on the parameters of $\F$,
$r_0$, $u$ and $B$.}
\end{lemma}
\begin{proof}
We check uniformity in the proof of
Lemma~\ref{audit:lem:common-event}.  For each multi-index $\beta$ with $j=|\beta|\le4$,
\begin{equation}
 \|D^\beta K_h\|_\infty\le C h^{-d-j},\qquad
 \sup_x\E|D^\beta K_h(x-Y)|^2\le C h^{-d-2j}\ome.             \label{eq:kernelmom}
\end{equation}
The first bound follows by differentiating the Gaussian kernel.
As in Lemma~\ref{bw:lem:second-moment},
$|D^\beta K_h(v)|^2\le Ch^{-d-2j}K_h(v)$.  Taking expectations at
$v=x-Y$ gives the second bound once we verify that, for all $x\in\R^D$,
\begin{equation}
 \fpop(x)/\ome\le C_0e^{-\dist(x,M)^2/(4\tau^2)}.              \label{eq:envelope}
\end{equation}
Split the exponential in \eqref{eq:posterior} into two equal factors.
Bound one by the exponential in \eqref{eq:envelope}.  For the other,
sum over shells $k\tau\le\|x-z\|<(k+1)\tau$.
By $p\le p^*$ and \eqref{eq:volgrowth},
\[
 \int_M e^{-\|x-z\|^2/(4\tau^2)}p(z)\,d\vol_M(z)
 \le Cp^*\tau^d\sum_{k=0}^\infty(k+1)^d e^{-k^2/4}
 \le C'\tau^d.
\]
Substitution in \eqref{eq:popdensity} proves \eqref{eq:envelope}, and hence \eqref{eq:kernelmom}, uniformly over $\F$.

Take $R$ with $B\subset B(0,R)$, $K_u=2\sqrt{u+1}$ and
$R_n=R+(K_u+4)\tau\sqrt{\log n}$.  By the Gaussian tail bound in
Lemma~\ref{audit:lem:common-event}, $\max_i\|Z_i\|\le K_u\sqrt{\log n}$
with probability at least $1-2^{D/2}n^{-u}$.  On this event,
every $x$ outside $B(0,R_n)$ is at least $4\tau\sqrt{\log n}$
from $M$ and every $Y_i$.  Hence $\fhat(x)\le Ch^{-d}n^{-8}$ and
$\fpop(x)\le C_0\ome n^{-4}$.  Both are $o(e_n)$ since
$h^{-d}\le n$ and $e_n\ge n^{-1/2}$ eventually.

On $B(0,R_n)$ use the grid in Lemma~\ref{audit:lem:common-event},
with mesh $\xi_n=h^{d+1}e_n$ and $N_n\le C(1+R_n/\xi_n)^D$ points.
Since $R_n=O(\sqrt{\log n})$ and $\xi_n^{-1}\le n^{3/2+1/d}$,
$\log N_n=O(\log n)$ uniformly.  For $j=|\beta|\le3$ and
$g_x(y)=h^jD^\beta K_h(x-y)$, \eqref{eq:kernelmom} gives
\[
 \|g_x\|_\infty+\operatorname{Var}\{g_x(Y)\}\le Ch^{-d},\qquad
 \|g_x-g_{x'}\|_\infty\le Ch^{-d-1}\|x-x'\|.
\]
Bernstein's inequality with $t=u\log n+\log N_n$ and a union bound
over the grid and $|\beta|\le3$ give
$h^j|D^\beta(\fhat-\fpop)(x)|\le C_u e_n$ at every grid point
with failure probability $O(n^{-u})$.  Interpolation adds at most
$Ch^{-d-1}\xi_n=Ce_n$.  Since $\ome\asymp1$, the grid and tail
bounds give \eqref{eq:event0}--\eqref{eq:eventj}.  The event is Borel
since continuity {in $x$} reduces both suprema to countable dense sets.
\end{proof}

\begin{lemma}[{Uniform perturbation of the projected gradient}]
\label{lem:perturb}
Fix $u,\varrho>0$.  On $\mathcal E_n(u;M,p)$ of
Lemma~\ref{lem:concentration}, for all sufficiently large $n$ and
all $x\in\tube{\varrho\tau}$,
\begin{align}
 h^j\|D^j\ellhat-D^j\ellpop\|&\le C_u e_n\quad(1\le j\le3),   \label{eq:logjets}\\
 \|\Phat-\Ppop\|&\le C_u e_n,\qquad
 \|D\Phat-D\Ppop\|\le C_u h^{-1}e_n,                         \label{eq:projpert}\\
 \|\Ghat-\Gpop\|&\le C_u h e_n,\qquad
 \|D\Ghat-D\Gpop\|\le C_u e_n{.}                  \label{eq:fieldpert}
\end{align}
Here $D$ denotes the ambient derivative and
$\Ghat=\tau^2\Phat\nabla\ellhat$ as in \eqref{eq:scaled-fields-appendix}.
The constants $C_u$ in this lemma and Proposition~\ref{prop:empgraph}
may also depend on $\varrho$.  Throughout the tube,
\[
 {\lambda_d^{\ellhat}(x)-\lambda_{d+1}^{\ellhat}(x)\ge c\tau^{-2},
 \qquad \lambda_{d+1}^{\ellhat}(x)\le-c\tau^{-2}.}
\]
\end{lemma}
\begin{proof}
To apply the argument of Lemma~\ref{bw:lem:field-perturbation} uniformly over $\F$,
we use the posterior bounds of Lemma~\ref{lem:moments} and the eigengap
of Lemma~\ref{lem:block}.

For large $n$, $\varrho\tau\le a_0$ and $\tube{\varrho\tau}\subset B$.
Write $f=\fpop$ and $\widehat f=\fhat$.
Equations~\eqref{eq:normalizer} and \eqref{eq:popdensity} give
$c_\varrho\le f\le C$ on the tube since $\ome\asymp1$.
For $x=p_0+\nu$, $\|\nu\|\le\varrho\tau$, differentiating the Gaussian
kernel and using \eqref{eq:postmom} give, for $1\le j\le3$,
\[
 \frac{\tau^j\|D^jf(x)\|}{f(x)}
 \le C_j\left(1+\E_{\Pi_{\tau,x}}\left\|
             \frac{U-x}{\tau}\right\|^j\right)\le C_{j,\varrho}.
\]
On $\mathcal E_n(u;M,p)$, \eqref{eq:eventj} gives
$\widehat f\ge c_\varrho/2$ for large $n$.  The scaled derivatives of $f$ and $\widehat f$
through order three are uniformly bounded and differ by at most $C_u e_n$.
By the chain rule, $h^jD^j\log f$ is a smooth function of
$(f,hDf,\ldots,h^jD^jf)$ for $f>0$.  Its derivative with respect to
these arguments is bounded on the segment joining the population
and empirical values since the first coordinate is at least
$c_\varrho/2$.  The mean value theorem gives \eqref{eq:logjets},
and the same bounds give $h^j\|D^j\ellpop\|\le C_\varrho$.

Set $\mathsf A=\tau^2\nabla^2\ellpop$ and
$\widehat{\mathsf A}=\tau^2\nabla^2\ellhat$.  Since $\tau\asymp h$,
\[
 \|\widehat{\mathsf A}-\mathsf A\|\le C_u e_n,\quad
 \|D(\widehat{\mathsf A}-\mathsf A)\|\le C_u h^{-1}e_n,\quad
 \|D\mathsf A\|\le Ch^{-1}.
\]
By Lemma~\ref{lem:block}, the $q$ smallest eigenvalues of $\mathsf A$
lie in $[-1,-1+C\tau^2]$ and the others are at least $-1+c_T$,
where $0<c_T\le1/4$.
Take $n$ large enough that $C\tau^2$ and
$\|\widehat{\mathsf A}-\mathsf A\|$ are both at most $c_T/8$.
By Weyl's inequality, the $q$ smallest eigenvalues of
$\widehat{\mathsf A}$ are within $c_T/4$ of $-1$ and the others
are at least $-1+7c_T/8$.  This proves the asserted eigenvalue
bounds for $\nabla^2\ellhat$.

Thus the positively oriented circle $\Gamma=\{z:|z+1|=c_T/2\}$ encloses exactly the
$q$ smallest eigenvalues of each matrix.  On $\Gamma$ the resolvents
$R=(zI_D-\mathsf A)^{-1}$ and $\widehat R=(zI_D-\widehat{\mathsf A})^{-1}$
have norm at most $4/c_T$.  Hence
$\widehat R-R=\widehat R(\widehat{\mathsf A}-\mathsf A)R=O(e_n)$.
Write a dot for differentiation along a unit vector in $\R^D$.
As in the proof of Lemma~\ref{bw:lem:field-perturbation},
\[
 \Ppop=\frac{1}{2\pi i}\oint_\Gamma R\,dz,\qquad
 \dot P_\perp^\tau=\frac{1}{2\pi i}\oint_\Gamma R\dot{\mathsf A}R\,dz,
\]
and the same formulas hold for $\Phat$ with $\widehat R$ and
$\widehat{\mathsf A}$.  The difference of the derivative integrands is
\[
 \widehat R(\dot{\widehat{\mathsf A}}-\dot{\mathsf A})\widehat R
 +(\widehat R-R)\dot{\mathsf A}\widehat R
 +R\dot{\mathsf A}(\widehat R-R)=O(h^{-1}e_n).
\]
Integration gives \eqref{eq:projpert}.  Since
$\|D\widehat{\mathsf A}\|\le Ch^{-1}$, we also have
$\|D\Phat\|\le Ch^{-1}$.

Finally, write
\[
 \Ghat-\Gpop=\tau^2\{(\Phat-\Ppop)\nabla\ellpop
                       +\Phat\nabla(\ellhat-\ellpop)\}.
\]
Since $\|\nabla\ellpop\|\le C/h$ and $\|\nabla^2\ellpop\|\le C/h^2$,
\eqref{eq:logjets}--\eqref{eq:projpert} bound each term in braces by
$C_u e_n/h$.  The product rule bounds its derivative by $C_u e_n/h^2$.
Multiplying by $\tau^2\asymp h^2$ proves \eqref{eq:fieldpert}.
\end{proof}

\begin{proposition}[{The empirical ridge as a normal graph}]
\label{prop:empgraph}
Fix $u,\varrho>0$.  On $\mathcal E_n(u;M,p)$, for all sufficiently
large $n$, each disk $\{p_0+\nu:\nu\in N_{p_0}M,\ \|\nu\|\le\varrho\tau\}$,
$p_0\in M$, contains exactly one empirical ridge point $p_0+\bhat(p_0)$.
These points form the entire empirical ridge in $\tube{\varrho\tau}$.
The normal section $\bhat$ is $C^1$ and satisfies
\begin{equation}
 \sup_{p_0\in M}\|\bhat(p_0)-b_\tau(p_0)\|\le C_u h e_n,
 \qquad \sup_{p_0\in M}\|\bhat(p_0)\|\le C_u(\tau^2+h e_n).   \label{eq:grapherror}
\end{equation}
\end{proposition}
\begin{proof}
Fix $p_0\in M$, put $N=N_{p_0}M$ and write
$\widehat F_n(p_0,\nu)=P_N\Ghat(p_0+\nu)$.
By \eqref{eq:Lderiv} and \eqref{eq:projpert},
$\|\Phat-P_N\|\le C\tau+C_u e_n<1$ throughout the disk.
Thus $P_N$ is injective on the range of $\Phat$.  By the eigenvalue
bounds in Lemma~\ref{lem:perturb}, $p_0+\nu$ is an empirical ridge
point if and only if $\widehat F_n(p_0,\nu)=0$.

Set $\Psi_{n,p_0}(\nu)=\nu+\widehat F_n(p_0,\nu)$.  Since $P_N$ is
fixed as $\nu$ varies, \eqref{eq:Fbounds} and \eqref{eq:fieldpert} give
\[
 \|\Psi_{n,p_0}(\nu)\|\le C_u(\tau^2+h e_n)=o(\tau),\qquad
 \|D_\nu\Psi_{n,p_0}(\nu)\|\le C_u(\tau^2+e_n)=:\eta_n\to0.
\]
For large $n$, this map takes the entire closed disk of radius
$\varrho\tau$ into its interior and has Lipschitz constant at most
$1/2$.  Its unique fixed point $\bhat(p_0)$ satisfies the second
bound in \eqref{eq:grapherror}.  By Proposition~\ref{prop:popgraph},
$b_\tau(p_0)$ lies in the same disk and $F_\tau(p_0,b_\tau(p_0))=0$.
The contraction inequality and \eqref{eq:fieldpert} give
\[
 (1-\eta_n)\|\bhat(p_0)-b_\tau(p_0)\|
 \le \|\widehat F_n(p_0,b_\tau(p_0))-F_\tau(p_0,b_\tau(p_0))\|
 \le C_u h e_n,
\]
proving the first bound.  Since $\varrho\tau\le a_0$, \eqref{eq:distance}
shows that the disks partition the tube.  The eigengap makes $\Phat$ smooth and
$\eta_n<1$ implies that $D_\nu\widehat F_n$ is invertible.
As in Proposition~\ref{prop:popgraph}, the implicit function theorem
in local normal frames gives a $C^1$ graph with inverse $\pi_M$.
\end{proof}

\subsection[Relative-density selection over the model class]{Relative-density selection over the model class}
\label{sec:O-selection}
By Proposition~\ref{prop:empgraph}, the empirical ridge in
$\tube{\tau}$ is a normal graph with high probability.  The KDE
superlevel set in \eqref{eq:relative-estimator-main} can extend beyond
this tube.  We show that $\widehat S_n=\widehat M_{\gamma_n}$ retains
the entire graph and excludes all ridge points outside the tube.

Fix a deterministic sequence $0<\gamma_n<1$ common to all models.
With $L_n=\sqrt{\log(1/\gamma_n)}$ and $\zeta_n=e_n/\gamma_n$
as in \eqref{eq:zeta-L-main}, assume the conditions in \eqref{eq:auto-properties-main},
\begin{equation}
 \gamma_n\to0,\qquad\zeta_n(1+L_n^3)\to0,\qquad\tau L_n\to0.   \label{eq:admissible}
\end{equation}

\begin{theorem}[{Selection of the empirical normal graph}]
\label{thm:uniform}
Assume the conditions of Section~\ref{sec:emp} and \eqref{eq:admissible}.
For each $u>0$ there exist $C_u,B_u>0$ and $n_0$ such that, for all
$n\ge n_0$ and $(M,p)\in\F$, the event $\mathcal E_n(u;M,p)$ of
Lemma~\ref{lem:concentration} has probability at least $1-B_un^{-u}$.
On this event,
\begin{equation}
 \widehat S_n{=\ridge(\ellhat)\cap\tube{\tau}}
 =\{p_0+\bhat(p_0):p_0\in M\},\qquad
 \dH(\widehat S_n,M)\le C_u(\tau^2+h e_n).                    \label{eq:uniformgraph}
\end{equation}
\end{theorem}

\begin{proof}
Fix $(M,p)\in\F$ and work on $\mathcal E_n(u;M,p)$.
Write $f=\fpop$ and $\widehat f=\fhat$.
By \eqref{eq:normalizer} and \eqref{eq:popdensity},
$f/\ome\ge c e^{-1/2}$ throughout $\tube{\tau}$.
Increasing $C_0$ in \eqref{eq:envelope} if necessary, we obtain
from \eqref{eq:event0}, for some $c_0>0$ and all large $n$,
\begin{equation}
 {c_0\le\inf_{x\in\tube{\tau}}\frac{\widehat f(x)}{\ome}
 \le\sup_{x\in\R^D}\frac{\widehat f(x)}{\ome}\le C_0.}
 \label{eq:maxbounds}
\end{equation}
Since $\gamma_n C_0<c_0$ eventually, $\tube{\tau}$ lies in
$\widehat{\mathcal L}_{h,\gamma_n}$.  Thus every empirical ridge point
in this tube belongs to $\widehat S_n$.

For the reverse inclusion, consider any $x\in\widehat{\mathcal L}_{h,\gamma_n}$.
By \eqref{eq:event0}, \eqref{eq:maxbounds} and $\zeta_n\to0$,
\begin{equation}
 {\frac{f(x)}{\ome}\ge
 \gamma_n\frac{\sup_y\widehat f(y)}{\ome}-A_ue_n
 \ge c_0\gamma_n-A_ue_n\ge(c_0/2)\gamma_n.}
 \label{eq:retainedfloor}
\end{equation}
Combining \eqref{eq:retainedfloor} with the Gaussian bound
\eqref{eq:envelope} and using $L_n\to\infty$ gives
\begin{equation}
 \dist(x,M)\le2\tau\sqrt{L_n^2+\log(2C_0/c_0)}
                   {{}\le C\tau L_n.}                          \label{eq:outertube}
\end{equation}
Since $\tau L_n\to0$, the entire superlevel set lies in
$\tube{a_0}\subset B$ for large $n$, where $B$ is the ball in
Lemma~\ref{lem:concentration}.  Thus the derivative bounds in
\eqref{eq:eventj} apply simultaneously at all these points.

Write $x=p_0+\nu$ in tubular coordinates.  By \eqref{eq:means},
$\|m_\tau(x)-x\|\le C\tau+\|\nu\|\le C\tau(1+L_n)$.
Also $\|\Sigma_\tau(x)\|\le C\tau^2$ by \eqref{eq:covbounds}.
The identities in \eqref{eq:tilt} therefore give
$h\|\nabla\ellpop\|\le C(1+L_n)$ and $h^2\|\nabla^2\ellpop\|\le C$.
Since $\nabla^2f/f=\nabla^2\ellpop+
(\nabla\ellpop)(\nabla\ellpop)^{\mathsf T}$, we obtain
\begin{equation}
 {\frac{h^j\|D^jf(x)\|}{f(x)}
 \le C(1+L_n^j),\qquad j=1,2.}
 \label{eq:relative-density-derivatives}
\end{equation}

Equations~\eqref{eq:eventj} and \eqref{eq:retainedfloor} give
$h^j\|D^j\widehat f-D^jf\|/f\le C_u\zeta_n$ for $j=0,1,2$.
In particular $\widehat f\ge f/2$ for large $n$.
As in the proof of Lemma~\ref{bw:lem:relative-logjet}, for $j=1,2$,
\[
 h^j\left\|\frac{D^j\widehat f}{\widehat f}-\frac{D^jf}{f}\right\|
 \le\frac{h^j\|D^j\widehat f-D^jf\|}{\widehat f}
 +\frac{|\widehat f-f|}{\widehat f}\frac{h^j\|D^jf\|}{f}
 \le C_u\zeta_n(1+L_n^j)
\]
by \eqref{eq:relative-density-derivatives}.  The case $j=1$ bounds
the difference of the two log gradients.  To compare the log Hessians,
we also bound the difference of the gradient outer products.
After scaling by $h^2$, its norm is at most
\[
 h\|\nabla\ellhat-\nabla\ellpop\|\,
 h(\|\nabla\ellhat\|+\|\nabla\ellpop\|)
 \le C_u\zeta_n(1+L_n)^2.
\]
Together with the case $j=2$, this gives the following bounds
throughout $\widehat{\mathcal L}_{h,\gamma_n}$.
\begin{align}
 h\|\nabla\ellhat-\nabla\ellpop\|&\le C_u\zeta_n(1+L_n),     \label{eq:relgrad}\\
 h^2\|\nabla^2\ellhat-\nabla^2\ellpop\|
                              &\le C_u\zeta_n(1+L_n^2).      \label{eq:relhess}
\end{align}

Lemma~\ref{lem:block} gives a uniform eigengap for
$\tau^2\nabla^2\ellpop$ throughout $\tube{a_0}$.
Since $\tau\asymp h$, \eqref{eq:relhess} bounds the perturbation of
this matrix by $C_u\zeta_n(1+L_n^2)=o(1)$.
By Weyl's inequality, the circle $|z+1|=c_T/2$ in the proof
of Lemma~\ref{lem:perturb} separates the $q$ smallest eigenvalues
from the others for both matrices.  The resolvent identity gives
$\|\Phat-\Ppop\|\le C_u\zeta_n(1+L_n^2)$.
Combining this with \eqref{eq:relgrad} and \eqref{eq:admissible} yields
\[
 \|\Ghat-\Gpop\|
 \le\tau^2\bigl(\|\Phat-\Ppop\|\,\|\nabla\ellpop\|
                +\|\nabla\ellhat-\nabla\ellpop\|\bigr)
 \le C_u h\zeta_n(1+L_n^3)=o(\tau).
\]

If $x\in\widehat S_n$, then $\Ghat(x)=0$.  By
\eqref{eq:field}--\eqref{eq:Fbounds},
\[
 \dist(x,M)=\|\nu\|\le C\tau^2+\|F_\tau(p_0,\nu)\|
 \le C\tau^2+\|\Gpop(x)-\Ghat(x)\|=o(\tau).
\]
This bound is uniform over all selected points and all $(M,p)\in\F$.
Thus $\widehat S_n\subseteq\tube{\tau}$ for all large $n$.
Proposition~\ref{prop:empgraph} with $\varrho=1$ identifies the
ridge in this tube.  Pairing each $p_0$ with $p_0+\bhat(p_0)$
and applying \eqref{eq:grapherror} proves \eqref{eq:uniformgraph}.
\end{proof}

\subsection[Measurability and expected Hausdorff loss]{Measurability and expected Hausdorff loss}
\label{sec:meas}
Theorem~\ref{thm:uniform} bounds the loss $H_n=\dH(\widehat M_n,M)$
of the estimator in \eqref{eq:completion} with high probability.
To bound $\E H_n$, we also need to control the loss on the exceptional
event.  We do so by bounding the distance from each selected point
to the nearest observation.

\begin{lemma}[{Measurability and the second moment of the loss}]
\label{lem:meas}
Fix $n\ge2$, $h>0$ and $0<\gamma_n<1$.
For every open $U\subset\R^D$, the event
$\{\widehat M_n\cap U\ne\varnothing\}$ is Borel.
The closure $C_n=\overline{\widehat M_n}$ is a Borel measurable map
into the space of nonempty compact sets in \eqref{eq:minimax}.
For each $(M,p)\in\F$, the loss $H_n$ is measurable and equals
$\dH(C_n,M)$ on every sample.

With $r_n=h\sqrt{2\log(n/\gamma_n)}$, we have
\[
 \begin{aligned}
 H_n&\le 2R_*+\sigma\max_{1\le i\le n}\|Z_i\|+r_n,\\
 \sup_{(M,p)\in\F}\E_{M,p,\sigma}H_n^2
 &\le 12R_*^2+3\sigma^2(4\log n+2D\log 2)+6h^2\log(n/\gamma_n).
 \end{aligned}
\]
In particular, if $h+\sigma=O(t_n)$ and $\tau L_n\to0$,
then $\sup_{(M,p)\in\F}\E_{M,p,\sigma}H_n^2=O(1)$.
\end{lemma}

\begin{proof}
For $x\in\widehat{\mathcal L}_{h,\gamma_n}$, \eqref{eq:kde-main}
and \eqref{eq:relative-estimator-main} give
\[
 \max_i K_h(x-Y_i)\ge\fhat(x)\ge\gamma_n\sup_y\fhat(y)
 \ge\gamma_n\fhat(Y_1)\ge\frac{\gamma_n}{n}K_h(0).
\]
By the Gaussian kernel formula, $\min_i\|x-Y_i\|\le r_n$.  Hence
\[
 \widehat S_n\subseteq\widehat{\mathcal L}_{h,\gamma_n}
 \subseteq\bigcup_{i=1}^n\overline B(Y_i,r_n).
\]
Even when $\widehat S_n$ is empty, \eqref{eq:completion} ensures that
$\widehat M_n$ is nonempty and contained in
$\overline B(0,\max_i\|Y_i\|+r_n)$.  Thus $C_n$ is compact.
Since $M\subset\overline B(0,R_*)$, both directed distances are
at most $R_*+\max_i\|Y_i\|+r_n$.  The bound on $H_n$ follows from
$\|Y_i\|\le R_*+\sigma\|Z_i\|$.

As shown in Appendix~\ref{app:relative-proof}, the cutoff
$\gamma_n\sup_y\fhat(y)$ is continuous in the sample.
For $k\ge1$, let $A_k$ consist of the points in
$\widehat{\mathcal L}_{h,\gamma_n}$ satisfying \eqref{eq:ridge-main}
for $g=\ellhat$ with the strict inequalities replaced by
\[
 \lambda_d^g(x)-\lambda_{d+1}^g(x)\ge1/k,\qquad
 \lambda_{d+1}^g(x)\le-1/k.
\]
Then $\widehat S_n=\bigcup_{k\ge1} A_k$.  Each $A_k$ has a closed
graph in the sample and $x$, since the KDE and its derivatives are
continuous and the eigengap ensures continuity of $P_\perp^g$.
For compact $K$, the event $\{A_k\cap K\ne\varnothing\}$ is therefore
closed.  Indeed, along any convergent sequence of samples in this event,
the corresponding points in $K$ have a convergent subsequence.
Every open set $U$ is a countable union of compact sets, so
$\{\widehat S_n\cap U\ne\varnothing\}$ is Borel.  Taking $U=\R^D$
also gives measurability of $\{\widehat S_n=\varnothing\}$.
By \eqref{eq:completion}, $\{\widehat M_n\cap U\ne\varnothing\}$ is Borel.

The closure $C_n$ meets exactly the same open sets as $\widehat M_n$.
For any fixed nonempty compact $K$, we have $d(C_n\mid K)>r$
exactly when $C_n$ meets the open set $\{x:\dist(x,K)>r\}$.
For each $x$ and $r>0$, $\dist(x,C_n)<r$ exactly when $C_n$ meets
$B(x,r)$.  Thus $\dist(x,C_n)$ is measurable for each $x$.
By continuity in $x$, $d(K\mid C_n)$ is the supremum of these
distances over a countable dense subset of $K$.  Hence $\dH(C_n,K)$
is measurable.  The nonempty finite subsets of $\mathbb Q^D$ form a
countable dense family in the Hausdorff metric, so $C_n$ is Borel
measurable.  Finally, $\dist(x,\widehat M_n)=\dist(x,C_n)$ and
$x\mapsto\dist(x,M)$ is continuous.  Taking the closure therefore
preserves both directed distances, giving $H_n=\dH(C_n,M)$.

Jensen's inequality and the Gaussian exponential moment give
\[
 \exp\!\left(\tfrac14\E\max_i\|Z_i\|^2\right)
 \le \E\max_i e^{\|Z_i\|^2/4}
 \le \sum_{i=1}^n\E e^{\|Z_i\|^2/4}=n2^{D/2}.
\]
Hence $\E\max_i\|Z_i\|^2\le4\log n+2D\log 2$.
Squaring the bound on $H_n$ and using
$(a+b+c)^2\le3(a^2+b^2+c^2)$ proves the second moment bound.
The last assertion follows from $t_n^2\log n\to0$ and
$h^2\log(1/\gamma_n)\le\tau^2 L_n^2\to0$.
\end{proof}

We now verify \eqref{eq:admissible} for both bandwidths in
Theorem~\ref{thm:minimax}.  Take $h=bt_n$ with $b>0$ fixed or
$h=\sigma$.  Under \eqref{eq:critical}, $h/\sigma\ge\min\{b/C_\sigma,1\}$
and $h/t_n$ is bounded above and away from zero.  Hence, uniformly in
$\sigma$,
\begin{equation}
 {\tau\asymp h\asymp t_n,\qquad \ome\asymp1,\qquad
 \delta_n=(h/t_n)^{-d/2}t_n,\qquad e_n\asymp t_n.}
 \label{eq:criticalscales}
\end{equation}
For any fixed $C_1,C_2>0$, we have
$C_2\exp(-h^{-1/2})=o(\sqrt{e_n})$ and $C_1\sqrt{e_n}\to0$.
Hence for all sufficiently large $n$, the level in
\eqref{eq:auto-gamma-main} satisfies
\begin{equation}
 {\gamma_n=C_1\sqrt{e_n},\qquad
 \zeta_n=C_1^{-1}\sqrt{e_n},\qquad
 L_n^2=\tfrac12\log(1/e_n)-\log C_1.}
 \label{eq:gammaprops}
\end{equation}
It follows that $\zeta_n(1+L_n^3)=O(t_n^{1/2}\{\log(1/t_n)\}^{3/2})\to0$
and $\tau L_n=O(t_n\sqrt{\log(1/t_n)})\to0$ uniformly.
Thus \eqref{eq:one-sided-main} and \eqref{eq:admissible} hold uniformly.
In particular, we can use the same $r_0$ in Lemma~\ref{lem:concentration}
and the same $n_0$ in Theorem~\ref{thm:uniform} for all $\sigma$
satisfying \eqref{eq:critical}.

\begin{corollary}[{Uniform bound on the expected Hausdorff loss}]
\label{cor:expected}
Let $\F$ be as in \eqref{eq:class}.  Consider the estimator
\eqref{eq:completion} with $h=bt_n$ or $h=\sigma$ and
$\gamma_n=\gamma_n(C_1,C_2)$, where $b,C_1,C_2>0$ are fixed.
There exist $C>0$ and $n_0$ such that for all $n\ge n_0$ and all
$\sigma$ satisfying \eqref{eq:critical},
\begin{equation}
 {\sup_{(M,p)\in\F}\E_{M,p,\sigma}\dH(\widehat M_n,M)
 \le C t_n^2.}
 \label{eq:expected}
\end{equation}
The constants depend only on the parameters of $\F$, $c_\sigma,C_\sigma$
and $b,C_1,C_2$.  Condition \eqref{eq:slack} is unnecessary for this bound.
\end{corollary}

\begin{proof}
Fix $(M,p)\in\F$ and write $\mathcal E_n=\mathcal E_n(2;M,p)$.
By Theorem~\ref{thm:uniform} and \eqref{eq:criticalscales}--\eqref{eq:gammaprops},
$\Prob(\mathcal E_n^c)\le B_2 n^{-2}$.  On $\mathcal E_n$,
$\widehat S_n$ is nonempty, so $\widehat M_n=\widehat S_n$ and
$H_n\le C(\tau^2+he_n)\le Ct_n^2$.  By Cauchy--Schwarz and
Lemma~\ref{lem:meas},
\[
 \E[H_n\mathbf 1_{\mathcal E_n^c}]
 \le (\E H_n^2)^{1/2}\Prob(\mathcal E_n^c)^{1/2}\le C'n^{-1}.
\]
Combining the two bounds gives $\E H_n\le Ct_n^2+C'n^{-1}$
uniformly in $(M,p)$ and $\sigma$.  Since $n^{-1}=o(t_n^2)$ for
$d\ge1$, this proves \eqref{eq:expected}.

For $C_1=C_2=1$, \eqref{eq:expected} gives the upper bound in
\eqref{eq:main}.  By Lemma~\ref{lem:meas}, $C_n$ belongs to the
decision class in \eqref{eq:minimax} and has the same loss as
$\widehat M_n$ on every sample.  Using $C_n$ in \eqref{eq:minimax}
gives the middle inequality in \eqref{eq:main}.
\end{proof}

\subsection[Minimax lower bound]{Minimax lower bound}
\label{sec:lower}
To prove the lower bound in \eqref{eq:main}, we place an outward bump of
height $\varepsilon t_n^2$ on one of $m$ disjoint caps of a sphere.
A Hausdorff error below half the bump height would identify the cap.
We use Fano's inequality to show that the average probability of
choosing the wrong cap is at least $1/2$ for all large $n$.

\subsubsection[Perturbations of a sphere and their reach]{Perturbations of a sphere and their reach}
Choose $R_s$ at the midpoint of the interval in \eqref{eq:slack} and let
$M_0=S^d_{R_s}\subset\R^{d+1}\subset\R^D$.  Write
$V_s=\vol_{M_0}(M_0)$ and $\mu_0=\vol_{M_0}/V_s$.
Since $\reach(M_0)=R_s$, we have $(M_0,1/V_s)\in\F$.

Set $a=t_n$ and choose a maximal set $u_1,\ldots,u_m$ on $M_0$ with
pairwise geodesic distances at least $4a$.  Geodesic distance on $M_0$
lies between the chord length and $\pi/2$ times that length.
Thus by Lemma~\ref{lem:reachgeom}, a geodesic cap of small radius $r$
has volume of order $r^d$.  The open caps centered at the $u_j$ with
radius $2a$ are disjoint, and those with radius $4a$ cover $M_0$.  Hence
\begin{equation}
 {m\asymp a^{-d}=t_n^{-d}.}
 \label{eq:packing}
\end{equation}

{Fix a radial function $\psi\in C_c^\infty(B_d(0,1))$ with
$0\le\psi\le1$ and $\psi(0)=1$.  Let $\Delta=\varepsilon a^2$, where
$\varepsilon>0$ will be chosen independently of $n$.  In geodesic
normal coordinates $v$ at $u_j$, define
$\phi_j(\exp_{u_j}v)=\Delta\psi(v/a)$ for $\|v\|<a$ and set $\phi_j=0$
outside this cap.  Radiality makes the choice of orthonormal frame
immaterial, and compact support makes the extension smooth.  Put}
\begin{equation}
 {T_j(u)=(1+\phi_j(u)/R_s)u,\qquad
 M_j=T_j(M_0),\qquad 1\le j\le m.}
 \label{eq:bumps}
\end{equation}
{The intrinsic gradient and Hessian on $M_0$ satisfy}
\begin{equation}
 \|\phi_j\|_\infty\le\varepsilon a^2,\quad
 \|\nabla\phi_j\|_\infty\le C\varepsilon a,\quad
 \|\nabla^2\phi_j\|_\infty\le C\varepsilon.                    \label{eq:bumpderivatives}
\end{equation}
{Indeed, each coordinate derivative of $\psi(v/a)$ contributes
a factor $a^{-1}$.  On caps of a fixed small radius, the metric coefficients,
their first derivatives and the inverse metric are uniformly bounded
in these coordinates by rotational symmetry.

For $u,v\in M_0$ and $s,t\ge0$, expanding the square gives}
\begin{equation}
 {\|(1+s/R_s)u-(1+t/R_s)v\|^2
 =(s-t)^2+(1+s/R_s)(1+t/R_s)\|u-v\|^2.}
 \label{eq:radialidentity}
\end{equation}
Taking $s=\phi_j(u)$ and $t=\phi_j(v)$ gives
$\|T_j(u)-T_j(v)\|\ge\|u-v\|$.  Thus $T_j$ is injective, and taking
limits along curves shows that its differential is injective as well.
Since $M_0$ is compact, $T_j$ is a smooth embedding.

Let $c:[0,\ell]\to M_0$ be a shortest great-circle arc from $u$ to $v$,
parametrized by arc length.
Since $c''=-c/R_s^2$ and $(\phi_j\circ c)''=\nabla^2\phi_j(c',c')$,
differentiating \eqref{eq:bumps} twice gives
\begin{equation}
 {\|(T_j\circ c)''\|
 \le R_s^{-1}+\Delta R_s^{-2}+2\|\nabla\phi_j\|_\infty/R_s
       +\|\nabla^2\phi_j\|_\infty\le 2/R_s.}
 \label{eq:curveaccel}
\end{equation}
The last bound holds for small fixed $\varepsilon$ and all large $n$
by \eqref{eq:bumpderivatives}.  Let $z=T_j(u)$ and $w=T_j(v)$.  Since
$(T_j\circ c)'(0)\in T_zM_j$ and $\ell\le(\pi/2)\|u-v\|$, Taylor's
formula and \eqref{eq:radialidentity} give
\[
 \|P_{N_zM_j}(w-z)\|
 \le\int_0^\ell(\ell-s)\|(T_j\circ c)''(s)\|\,ds
 \le\frac{\ell^2}{R_s}\le\frac{\pi^2}{4R_s}\|w-z\|^2.
\]
Put $r_c=2R_s/\pi^2$.  If $z$ is a nearest point on $M_j$ to
$x\in\R^D$ and $s=\|x-z\|<r_c$, then $x-z\in N_zM_j$.  For $w\in M_j$
distinct from $z$, the preceding bound gives
\[
 \|x-w\|^2=s^2+\|w-z\|^2-2\langle x-z,w-z\rangle
 \ge s^2+(1-s/r_c)\|w-z\|^2>s^2.
\]
Thus $z$ is unique and, by \eqref{eq:slack},
\begin{equation}
 \reach(M_j)\ge 2R_s/\pi^2>\kappa.                            \label{eq:bumpreach}
\end{equation}
{Each $M_j$ is compact, connected and without boundary, and
$M_j\subset B(0,R_*)$ for large $n$ since $R_s+\Delta<R_*$.}

\subsubsection[Sampling densities and Hausdorff separation]{Sampling densities and Hausdorff separation}
Let $U\sim\mu_0$ and set $X=T_j(U)$ under alternative $j$.
With $\rho_j=1+\phi_j/R_s$, the metric induced by $T_j$ in an
orthonormal frame is $\rho_j^2 I_d+\nabla\phi_j(\nabla\phi_j)^{\mathsf T}$.
Its determinant is the square of the volume Jacobian $J_j$.
By change of variables, the density $p_j$ of $X$ on $M_j$ satisfies
\begin{equation}
 {p_j(T_j(u))=\frac{1}{V_s J_j(u)},\qquad
 J_j(u)=\rho_j(u)^d
     \sqrt{1+\frac{\|\nabla\phi_j(u)\|^2}{\rho_j(u)^2}}.}
 \label{eq:jacobian}
\end{equation}
By \eqref{eq:bumpderivatives}, $J_j(u)=1+O(a^2)$ uniformly in $j,u$.
Since $p_*<1/V_s<p^*$ by \eqref{eq:slack}, the smooth densities $p_j$
satisfy $p_*\le p_j\le p^*$ for large $n$.  Hence $(M_j,p_j)\in\F$.

Fix $j\ne k$ and let $x_j=T_j(u_j)$.  Outside the cap of radius $a$
about $u_k$, $T_k(v)=v$ lies at distance at least $\Delta$ from $x_j$,
with equality at $v=u_j$.  Inside the cap the geodesic distance from
$u_j$ to $v$ is at least $3a$, so \eqref{eq:radialidentity} gives
$\|x_j-T_k(v)\|\ge\|u_j-v\|\ge6a/\pi>\Delta$ for large $n$.
Conversely, $\|T_j(u)-T_k(u)\|=|\phi_j(u)-\phi_k(u)|\le\Delta$
for every $u\in M_0$.  Thus
\begin{equation}
 {\dist(x_j,M_k)=\dH(M_j,M_k)=\Delta,\qquad j\ne k.}
 \label{eq:separation}
\end{equation}

\subsubsection[Identifying the location of the bump]{Identifying the location of the bump}
Fix $\sigma$ as in \eqref{eq:critical}.  Let $Q_j$ be the law of
$Y=T_j(U)+\sigma Z$ for $0\le j\le m$, where $T_0(u)=u$ and
$Z\sim N(0,I_D)$ is independent of $U$.  Since $U\sim\mu_0$ for every $j$, the chain
rule for Kullback--Leibler divergence applied to $(U,Y)$ and the
data processing inequality give, for $1\le j\le m$,
\begin{align}
 {\KL(Q_j^{\otimes n}\Vert Q_0^{\otimes n})}
 &{{}\le n\E_{\mu_0}\KL\{N(T_j(U),\sigma^2I_D)
                                  \Vert N(U,\sigma^2I_D)\}}\\
 &{{}=\frac{n}{2\sigma^2}\E_{\mu_0}\phi_j(U)^2
 \le C\frac{n\Delta^2 a^d}{\sigma^2}
 \le Cc_\sigma^{-2}\varepsilon^2\log n.}                       \label{eq:KL}
\end{align}
Here $\phi_j$ vanishes outside a cap of probability $O(a^d)$,
$\sigma\ge c_\sigma a$ and $na^{d+2}=\log n$.  By \eqref{eq:packing},
\begin{equation}
 {\log m=\frac{d}{d+2}(\log n-\log\log n)+O(1)
 \ge \frac{d}{2(d+2)}\log n}
 \label{eq:logpacking}
\end{equation}
for all large $n$.  Choose $\varepsilon>0$ small enough for
\eqref{eq:curveaccel} and $Cc_\sigma^{-2}\varepsilon^2\le d/[16(d+2)]$
in \eqref{eq:KL}.

Let $J$ be uniform on $\{1,\ldots,m\}$ and draw $\mathbf Y=(Y_1,\ldots,Y_n)$
from $Q_J^{\otimes n}$.  With $\overline Q=m^{-1}\sum_{j=1}^m Q_j^{\otimes n}$,
the mutual information satisfies, by the chain rule,
\[
 I(J;\mathbf Y)+\KL(\overline Q\Vert Q_0^{\otimes n})
 =\frac1m\sum_{j=1}^m\KL(Q_j^{\otimes n}\Vert Q_0^{\otimes n})
 \le \tfrac18\log m.
\]
By Fano's inequality, for all large $n$ and every estimator
$\widehat J=\widehat J(\mathbf Y)$,
\[
 \Prob(\widehat J\ne J)\ge 1-\frac{I(J;\mathbf Y)+\log 2}{\log m}
 \ge\tfrac12.
\]

For any $\widetilde M$ in \eqref{eq:minimax}, let $\widehat J$ be the
smallest index minimizing $\dH(\widetilde M,M_j)$.  This rule is
measurable by continuity of the Hausdorff distance.
If $\widehat J\ne J$, the triangle inequality and \eqref{eq:separation}
give $\Delta\le 2\dH(\widetilde M,M_J)$.  Averaging over $J$ gives
\begin{equation}
 {\sup_{(M,p)\in\F}\E_{M,p,\sigma}\dH(\widetilde M,M)
 \ge \E\dH(\widetilde M,M_J)
 \ge\frac{\Delta}{2}\Prob(\widehat J\ne J)
 \ge\frac{\varepsilon}{4}t_n^2.}
 \label{eq:lower}
\end{equation}
Taking the infimum over $\widetilde M$ proves the lower bound in
\eqref{eq:main} for every $\sigma$ in \eqref{eq:critical}, even when
$\sigma$ is known.  Together with Corollary~\ref{cor:expected}, this
completes the proof of Theorem~\ref{thm:minimax}.

{\color{black}
\begin{proof}[Proof of Remark~\ref{rem:uniform-sampling}]
Keep the manifolds $M_j$ in \eqref{eq:bumps}.  Under alternative $j$,
draw $U$ on $M_0$ from the probability measure $\mu_j$ given by
\[
 \frac{d\mu_j}{d\mu_0}=\frac{J_j}{\E_{\mu_0}J_j},
 \qquad 1\le j\le m.
\]
By change of variables, $T_j(U)$ has constant density
$1/(V_s\E_{\mu_0}J_j)=1/\vol_{M_j}(M_j)$ on $M_j$.
For $0<\varepsilon\le1$, \eqref{eq:bumpderivatives} and
\eqref{eq:jacobian} give $|J_j-1|\le C\varepsilon a^2$, and $J_j=1$
outside a cap of $\mu_0$-probability $O(a^d)$.  Thus the constant
densities converge uniformly in $j$ to $1/V_s$ and satisfy the bounds
in \eqref{eq:class} for large $n$ by \eqref{eq:slack}.  Using
$\log x\le x-1$ for $x>0$, we obtain
\[
 \KL(\mu_j\Vert\mu_0)
 \le \frac{\operatorname{Var}_{\mu_0}(J_j)}{(\E_{\mu_0}J_j)^2}
 \le C\varepsilon^2 a^{d+4}.
\]

Let $\widetilde Q_j$ be the law of $Y=T_j(U)+\sigma Z$ with
$U\sim\mu_j$ independent of $Z$.  Since $d\mu_j/d\mu_0$ is uniformly
bounded, $\E_{\mu_j}\phi_j(U)^2\le C\varepsilon^2 a^{d+4}$.
The chain rule for $(U,Y)$ and data processing give
\[
 \KL(\widetilde Q_j^{\otimes n}\Vert Q_0^{\otimes n})
 \le n\KL(\mu_j\Vert\mu_0)
      +\frac{n}{2\sigma^2}\E_{\mu_j}\phi_j(U)^2
 \le C\varepsilon^2 a^2\log n+C c_\sigma^{-2}\varepsilon^2\log n,
\]
where $na^{d+2}=\log n$ and $\sigma\ge c_\sigma a$.
The first term tends to zero.  By \eqref{eq:logpacking}, the sum is
at most $\tfrac18\log m$ for sufficiently small fixed $\varepsilon$
and all large $n$.  The separation in \eqref{eq:separation} is unchanged,
so the same Fano argument gives \eqref{eq:lower} with the supremum
restricted to uniform sampling.
\end{proof}
}

\bibliographystyle{plainnat}
\bibliography{references}

\end{document}